\documentclass[11pt,reqno]{amsart}
\usepackage[letterpaper,margin=1in]{geometry}
\usepackage[T1]{fontenc}
\usepackage{lmodern,amsmath,amssymb,amsthm,mathtools,mathrsfs}
\usepackage{enumitem,microtype}
\usepackage[hidelinks,bookmarksnumbered=true]{hyperref}
\hypersetup{pdftitle={Analytic unstable manifolds and energy rigidity for radial motions of Euler\textendash Poisson stars},
 pdfauthor={Gong Chen and Zhiwu Lin},
 pdfkeywords={Euler-Poisson equations, physical vacuum, unstable manifolds, Lane-Emden stars}}
\allowdisplaybreaks[2]
\setlist[enumerate,1]{label=\textup{(\roman*)},leftmargin=*,
  topsep=.33\baselineskip,itemsep=.35\baselineskip,parsep=0pt}
\numberwithin{equation}{section}
\newtheorem{theorem}{Theorem}[section]
\newtheorem{maintheorem}{Theorem}

\newtheorem{lemma}[theorem]{Lemma}
\newtheorem{proposition}[theorem]{Proposition}
\newcommand{\R}{\mathbb R}
\newcommand{\C}{\mathbb C}
\newcommand{\step}[1]{\par\addvspace{\smallskipamount}\noindent\emph{#1.}\enspace}
\newtheorem{corollary}[theorem]{Corollary}
\theoremstyle{definition}
\newtheorem*{definition}{Definition}
\theoremstyle{plain}
\title[Energy rigidity for Euler--Poisson stars]{Analytic unstable manifolds and energy rigidity\\
for radial motions of Euler--Poisson stars}
\author[G. Chen]{Gong Chen}
\address{School of Mathematics, Georgia Institute of Technology,
Atlanta, Georgia 30332, USA}
\email{gc@math.gatech.edu}
\author[Z. Lin]{Zhiwu Lin}
\address{School of Mathematical Sciences, Fudan University,
Shanghai 200433, China}
\email{zwlin@fudan.edu.cn}
\date{}
\begin{document}
\begin{abstract}
We study radial motions of Euler--Poisson stars with a physical vacuum
boundary. We assume $P(0)=0$ and
$P'(\rho)=\rho^{2/(d-2)}F(\rho^{1/(d-2)})$, where $d>4$ and $F$ is
positive and real analytic near the range of $\rho_*^{1/(d-2)}$
for the equilibrium density $\rho_*$. If the radial displacement
operator at fixed mass has $m\ge1$ negative eigenvalues and trivial
kernel, we construct an $m$-dimensional real analytic local strong
unstable manifold without nonresonance conditions on the growth rates.

Although the star is a saddle point of the energy, it minimizes
the energy among strong solutions whose relative changes in shell
radii and spacings stay sufficiently small throughout the past.
In this class the excess energy is comparable at each time to the
squared distance to the unstable manifold in the energy space.
Equality with the stellar energy characterizes trajectories on the
manifold. We impose no smallness or decay assumption on the velocity.

At or below the stellar energy, a solution with small deformation on
a finite interval is approximated by the sum of a stable and an
unstable trajectory matched at opposite endpoints. The uniform error
in the energy norm decays exponentially with the interval length.
Below the stellar energy we obtain a logarithmic bound on the
duration of small deformation.

For Lane--Emden stars with $6/5<\gamma<4/3$ the nonstationary
minimizers form two local orbits up to time translation. At
$\gamma=5/4$ every shell of positive radius on the expanding orbit
moves outward while the gas in an outer layer is compressed.
At $\gamma=4/3$ and critical mass, every nonstationary ancient strong
solution has a nonzero limiting velocity in $L^2$ of the mass variable
as $t\to-\infty$.
\end{abstract}

\maketitle
\vspace{-1.5\baselineskip}
\setcounter{tocdepth}{1}
\tableofcontents
\vspace{-2\baselineskip}

\setlength{\abovedisplayskip}{4.2pt plus 4pt minus 1.6pt}
\setlength{\belowdisplayskip}{\abovedisplayskip}

\section{Introduction}\label{sec:introduction}

Consider an Euler--Poisson star whose radial linearization at fixed
mass has a growing mode and no zero mode. Under the hypotheses of
Theorem~\ref{thm:unstable} we construct its local real analytic
strong unstable manifold. Every trajectory on this manifold converges
exponentially to the star as $t\to-\infty$ and hence has the energy
of the star. We prove a converse. A strong solution with the stellar
energy lies on the manifold if the relative changes in shell radii
and spacings remain sufficiently small throughout the past.

Label each spherical shell by the mass $\mu$ it encloses. In three
space dimensions the Euler--Poisson equations for its radius $R(t,\mu)$ read
\begin{equation}\label{intro-radius}
 R_{tt}+4\pi R^2\partial_\mu P(\rho_R)+\frac{G\mu}{R^2}=0,
 \qquad \rho_R=\frac{1}{4\pi R^2 R_\mu},\qquad 0<\mu<M .
\end{equation}
Here $M$ is the total mass, $\rho_R$ the density at the shell,
$P$ the pressure law and $G$ the gravitational constant. The center
is fixed and the free surface has radius $R(t,M)$. We derive
\eqref{intro-radius} and relate $\mu$ to other shell coordinates
in Subsection~\ref{sec:model}.

For Lane--Emden stars with $P(\rho)=\kappa\rho^\gamma$, $\kappa>0$,
$6/5<\gamma<4/3$, there is one growing radial mode $e^{\sigma t}\phi$,
$\sigma>0$ \cite[Section~3.6]{LinZeng2022}. Jang
\cite[Theorems~2.1 and~6.2]{Jang2014} constructed compatible
perturbations of size $O(\varepsilon)$ along this mode which drive
the solution out of a fixed neighborhood in time $O(\log(1/\varepsilon))$.
For the linearized equation, place the time origin at the instant
when the mode reaches a small amplitude $c>\varepsilon>0$. Then
\[
 \varepsilon e^{\sigma(T_\varepsilon+t)}\phi=ce^{\sigma t}\phi,\qquad
 -T_\varepsilon\le t\le0,\qquad
 T_\varepsilon=\sigma^{-1}\log(c/\varepsilon).
\]
As $\varepsilon\downarrow0$ these intervals exhaust $(-\infty,0]$.

Boundedness in the energy norm on this half-line does not single
out the growing mode. It excludes $e^{-\sigma t}\phi$ but allows
one to add any free oscillation of finite energy to $ce^{\sigma t}\phi$.
The growing mode has zero quadratic energy, so by spectral
orthogonality the sum has exactly the energy of the oscillation.
Since the radial operator has no zero mode
(Proposition~\ref{prop:polytropic-spectral}), the bounded solutions
of the linearized equation with zero quadratic energy are precisely
the multiples of $e^{\sigma t}\phi$.

Theorem~\ref{thm:unstable} gives a quantitative nonlinear counterpart
of this characterization for stars with one or more growing modes.

\subsection{The unstable manifold and energy rigidity}\label{sec:mainA}
Let $r_*$ be a regular equilibrium of mass $M$, radius $R_b=r_*(M)$
and density $\rho_*$. We consider pressure laws of the form
\begin{equation}\label{intro-pressure}
 P(0)=0,\qquad P'(\rho)=\rho^{2/(d-2)}F(\rho^{1/(d-2)}),\qquad d>4,
\end{equation}
where $F$ is positive and real analytic on a neighborhood of the
range of $\rho_*^{1/(d-2)}$, including zero. This allows polytropic
laws with $1<\gamma<2$. At the physical vacuum boundary the squared
sound speed $P'(\rho_*(r))$ vanishes to first order in the distance
$R_b-r$ to the surface.

Linearizing \eqref{intro-radius} about $r_*$ gives $q_{tt}+Hq=0$
for the radial displacement $q=R-r_*$ at fixed total mass.
The operator $H$ is self-adjoint on $\mathscr H=L^2((0,M),\mathrm{d}\mu)$
and has compact resolvent (Proposition~\ref{prop:linear-resolvent}).
We assume
\begin{equation}\label{eq:spectral}
 n^-(H)=m\ge1,\qquad \ker H=\{0\} .
\end{equation}
Infinitesimal translations of the star are nonradial. Along a smooth
family of stars of central density $\nu$ and mass $M(\nu)$, the
variation in $\nu$ is radial and preserves the mass to first order
precisely when $M'(\nu)=0$. For the distinction between these modes
see Lin and Zeng \cite[Theorem~1.2]{LinZeng2022}.

Choose real orthonormal eigenfunctions $\phi_j$ in $\mathscr H$ with
$H\phi_j=-\sigma_j^2\phi_j$, $\sigma_j>0$, $1\le j\le m$, and set
$\sigma_{\min}=\min_j\sigma_j$ and $\sigma_{\max}=\max_j\sigma_j$.

Writing $U=(q,v)=(R-r_*,R_t)$, we denote the conserved energy by
\begin{equation}\label{energy-definition}
 \mathscr E(R,v)=\int_0^M
  \left(\tfrac12 v^2+e(\rho_R)-\frac{G\mu}{R}\right)\mathrm{d}\mu,
 \qquad e(\rho)=\int_0^\rho\frac{P(s)}{s^2}\,\mathrm{d}s .
\end{equation}
We measure the excess energy and the deformation by
\begin{equation}\label{eq:strain-def}
 \Delta=\mathscr E(R,v)-\mathscr E(r_*,0),\qquad
 d_{\rm def}(q)=\|q/r_*\|_\infty+\|q_\mu/(r_*)_\mu\|_\infty .
\end{equation}
The ratios in \eqref{eq:strain-def} are the tangential and radial
strains. We construct the manifold in a weighted H\"older space
$E\times E$ and measure distances in the energy space
$X=V\times\mathscr H$, where $V$ is the form domain of $H$.
Strong solutions satisfy \eqref{strong-class} with positive stretches
and the density bound of Subsection~\ref{sec:equilibrium}.

\begin{maintheorem}\label{thm:unstable}
Under the hypotheses of Subsection~\ref{sec:equilibrium} and
\eqref{eq:spectral}, the radial Euler--Poisson equations admit an
$m$-dimensional real analytic local strong unstable manifold
$\mathcal W^u\subset E\times E$ tangent at the origin to the space
of growing modes. For some $\delta>0$ the following hold.

\begin{enumerate}
\item Each point of $\mathcal W^u$ gives rise to a strong solution
on $(-\infty,0]$ which stays on $\mathcal W^u$ and satisfies
\[
 \|U(t)\|_{E\times E}\le C e^{\sigma_{\min}t}\|U(0)\|_X,\qquad t\le0 .
\]

\item If $U$ is a strong solution on $(-\infty,0]$ and
$\sup_{t\le0}d_{\rm def}(q(t))\le\delta$, then
\begin{equation}\label{eq:ancient-distance}
 c\,\operatorname{dist}_X(U(t),\mathcal W^u)^2
 \le\Delta\le C\,\operatorname{dist}_X(U(t),\mathcal W^u)^2,
 \qquad t\le0 .
\end{equation}
For each solution with this deformation bound, the following are equivalent.
\[
 \Delta=0,\qquad U(t)\in\mathcal W^u\ \text{for all }t\le0,\qquad
 \lim_{t\to-\infty}\|U(t)\|_{E\times E}=0 .
\]
\end{enumerate}
\end{maintheorem}

The lower bound in \eqref{eq:ancient-distance} uses the entire past.
At a single time even arbitrarily small deformations allow negative
excess energy. For instance, the data $(\varepsilon\phi_j,0)$ give
$\Delta=-\tfrac12\sigma_j^2\varepsilon^2+O(|\varepsilon|^3)<0$
by \eqref{energy-expansion}. On the half-line we assume only that
the two strains stay small. The theorem then characterizes all energy
minimizers in this class without prescribing a rate of approach to the star.

\step{Comparison on a finite interval}
For a solution on $[s,T]$ we match the growing amplitudes at $T$
by a trajectory $P^u$ on $\mathcal W^u$ and the decaying amplitudes
at $s$ by a trajectory $P^s$ on the time-reversed
manifold $\mathcal W^s$. If $\sup_{[s,T]}d_{\rm def}(q)\le\delta$
and $\Delta\le0$, Proposition~\ref{prop:pair} gives
\begin{equation}\label{intro-pair}
 \begin{aligned}
 |\Delta|&+\|U(s)-P^s(s)\|_X^2+\|U(T)-P^u(T)\|_X^2\\
 &\quad+\sup_{s\le t\le T}\|U(t)-P^s(t)-P^u(t)\|_X^2
 \le C e^{-\sigma_{\min}(T-s)}
      \|q(s)\|_{\mathscr H}\|q(T)\|_{\mathscr H}.
 \end{aligned}
\end{equation}
At the stellar energy the terminal error satisfies
$\|U(T)-P^u(T)\|_X\lesssim\delta e^{-\sigma_{\min}(T-s)/2}$,
since $|q|\le\delta r_*$. The point $P^u(T)$ depends only on $U(T)$.
Thus if the deformation stays small on $(-\infty,T]$, letting
$s\to-\infty$ gives $U(T)=P^u(T)$.

For positive excess energy the signed estimate
\eqref{eq:pair-signed} also requires $\sqrt\Delta$ to be small.
If $d_{\rm def}(q(t))\le\delta$ for all $t\le0$,
Lemma~\ref{lem:deformation-energy} applied on each $[t-1,t]$ gives
$\sqrt{\Delta}+\sup_{t\le0}\|U(t)\|_X\lesssim\delta$.
This verifies \eqref{eq:pair-small} and allows us to pass to the
same limit in \eqref{eq:window}.

Below the stellar energy, \eqref{intro-pair} bounds the length of the
interval on which the deformation stays small.

\begin{corollary}\label{cor:low-energy-exit}
Under the hypotheses of Theorem~\ref{thm:unstable}, there exist
$C,\delta_0>0$ with the following property. Let $U$ be a strong solution
on an open interval $I$ containing zero, with $\Delta<0$ and
$d_{\rm def}(q(0))<\delta\le\delta_0$. If $(-\tau_-,\tau_+)$ is the
largest subinterval of $I$ containing zero on which
$d_{\rm def}(q(t))<\delta$, then
\begin{equation}\label{eq:exit-intro}
 \tau_-+\tau_+\le
 \frac{1}{\sigma_{\min}}\log\frac{C\delta^2}{|\Delta|}.
\end{equation}
At each endpoint of $(-\tau_-,\tau_+)$ that belongs to $I$ the
deformation equals $\delta$.
\end{corollary}

\begin{proof}
Take $\delta_0\le\varepsilon_0$ as in Proposition~\ref{prop:pair}. For every
$[s,T]\subset(-\tau_-,\tau_+)$, \eqref{intro-pair} gives
$|\Delta|e^{\sigma_{\min}(T-s)}\le C\delta^2\|r_*\|_{\mathscr H}^2$.
Take the supremum over $[s,T]$ and use continuity at each endpoint
in $I$.
\end{proof}

\step{Rigidity at critical mass}
For the global law $P(\rho)=\kappa\rho^{4/3}$ every $\lambda r_*$
with $\lambda>0$ is an equilibrium of the same mass and zero energy.
Now $H\ge0$ and $\ker H=\operatorname{span}\{r_*\}$.
Proposition~\ref{prop:mass-critical} characterizes the static dilations
as the ancient strong solutions of this mass with bounded second moment.
Every nonstationary ancient strong solution has a nonzero limit
$v_-\in\mathscr H$ satisfying
\[
 \|R_t(t)-v_-\|_{\mathscr H}
 +\|R(t)/t-v_-\|_{\mathscr H}=o(|t|^{-1/2})
 \qquad (t\to-\infty).
\]
The limit has a strictly decreasing representative on $0<\mu<M$
(Corollary~\ref{cor:critical-shells}). On each compact time interval, the
positive lower bounds on the two stretches in
Subsection~\ref{sec:mass-critical} imply a density bound. We assume
no uniform bound on density or deformation over the entire past.

\subsection{Surface observations and the expanding orbit}

The physical vacuum condition holds on $\mathcal W^u$
(Corollary~\ref{cor:reconstruction}). For solutions in
Theorem~\ref{thm:unstable}\textup{(ii)} with $\Delta=0$, the samples
$\big(R(-k\tau,M)-R_b\big)_{k=0}^{m-1}$ at fixed spacing $\tau>0$
determine $U(0)$ locally and analytically. At zero the derivative
with respect to the growing amplitudes is
$(\phi_j(M)e^{-k\sigma_j\tau})_{k,j}$, invertible since the traces
are nonzero and the nodes $e^{-\sigma_j\tau}$ are distinct
(Proposition~\ref{prop:samples}).

If we require small deformation only during the observation interval,
each sufficiently small nonzero sample vector occurs at the stellar
energy on both $\mathcal W^u$ and $\mathcal W^s$. When $m=1$ the two
states have identical shell positions and opposite velocities.

To describe the two branches of $\mathcal W^u$ in this case, choose
$\phi$ with $H\phi=-\sigma^2\phi$, $\|\phi\|_{\mathscr H}=1$ and
$\phi>0$ on $(0,M]$ (Lemma~\ref{lem:positive}). We identify solutions
on $(-\infty,0]$ if, after a time translation, they agree on their
common interval.

\begin{maintheorem}\label{thm:one-mode}
Assume the hypotheses of Theorem~\ref{thm:unstable} with $m=1$.
Up to time translation, the nonstationary solutions in
Theorem~\ref{thm:unstable}\textup{(ii)} with $\Delta=0$ form exactly
two local orbits.

\begin{enumerate}
\item There exist $b_*>0$ and a real analytic parameterization
$\widehat K$ of $\mathcal W^u$ near zero such that, for $|c|<b_*$,
the solution through $\widehat K(c)$ satisfies
\begin{equation}\label{scalar-ancient}
 \widehat U_c(t)=\widehat K(ce^{\sigma t}),\qquad
 \lim_{t\to-\infty}e^{-\sigma t}\widehat U_c(t)
       =c(\phi,\sigma\phi)\quad\text{in }E\times E .
\end{equation}

\item Two nonzero parameters $c,c'$ give the same local orbit if and
only if $cc'>0$.

\item Let $R_c$ and $\rho^{(c)}$ denote the shell radius and density
corresponding to $\widehat U_c$. For $0<c<b_*$, $t\le0$ and $0<\mu\le M$,
\[
 R_c(t,\mu)>r_*(\mu),\qquad \partial_t R_c(t,\mu)>0 .
\]
Both the mean density $3\mu/(4\pi R_c^3)$ inside each shell and the
central density $\rho^{(c)}(t,0)$ have strictly negative time derivatives.
For $-b_*<c<0$ all these inequalities are reversed.
\end{enumerate}
\end{maintheorem}

By \eqref{scalar-ancient} the coordinate $b(t)=ce^{\sigma t}$
passes from $\varepsilon$ to $c=b(0)$ in exactly
$T_\varepsilon=\sigma^{-1}\log(c/\varepsilon)$ for
$0<\varepsilon<c<b_*$. Corollary~\ref{cor:passage} expresses
this passage time in terms of the surface radii.

\step{Compression on the expanding orbit}
The mean density inside a shell has logarithmic derivative
$-3R_t/R<0$. The local density also depends on the spacing of the
shells. By \eqref{intro-radius}, for $0<\mu<M$,
\[
 \frac{\mathrm{d}}{\mathrm{d}t}\log\rho(t,R(t,\mu))
 =-2\frac{R_t}{R}-\frac{R_{t\mu}}{R_\mu}.
\]
Thus the gas on an expanding shell is compressed precisely when
$-R_{t\mu}/R_\mu>2R_t/R$. In Eulerian variables this means
$D_t\rho=(\partial_t+u\partial_x)\rho>0$, where $u(t,R(t,\mu))=R_t(t,\mu)$.
At a fixed radius transport alone may raise the density, since
$\partial_t\rho=D_t\rho-u\partial_x\rho$.

\begin{maintheorem}\label{thm:density}
On the orbits of Theorem~\ref{thm:one-mode} put $b=ce^{\sigma t}$ and
$\Theta=\sigma^2R_b^3/(GM)$. For sufficiently small $b>0$ the
following hold in the interior $0<x<R(t,M)$.
\begin{enumerate}
\item $\partial_t\rho$ has a unique simple zero $x_E$. It is negative
for $x<x_E$ and positive for $x>x_E$.
\item If $\Theta<4$, then $D_t\rho<0$ throughout the interior.
\item If $\Theta>4$, then $D_t\rho$ has a unique simple zero $x_L>x_E$.
It is negative for $x<x_L$ and positive for $x>x_L$.
\end{enumerate}
For sufficiently small $b<0$, the zero in \textup{(i)} remains
unique and simple, with the signs reversed. If $\Theta\ne4$,
\textup{(ii)--(iii)} also hold with the signs reversed and with
$x_E<x_L$ when $\Theta>4$.

For $\Theta=4$ evaluate $\alpha(b)$ in \eqref{density-surface-test}
separately on the two branches. For each sufficiently small $b\ne0$
with $\alpha(b)\le0$, $D_t\rho$ has sign $-\operatorname{sgn} b$
throughout the interior. If $\alpha(b)>0$, it changes from sign
$-\operatorname{sgn} b$ to sign $\operatorname{sgn} b$ at a unique
simple zero $x_L>x_E$.
\end{maintheorem}

To see why the threshold is $4$, put $r=r_*(\mu)$ and
$\phi_e(r)=\phi(\mu)$. Theorem~\ref{thm:one-mode} gives, uniformly
for $0<\mu<M$,
\[
 \frac{1}{\sigma b}\frac{\mathrm{d}}{\mathrm{d}t}
 \log\rho(t,R(t,\mu))
 =-\phi_e'(r)-\frac{2\phi_e(r)}r+O(b).
\]
By \eqref{density-mode-trace} the leading term at $R_b$ equals
$(\Theta-4)\phi(M)/(\gamma_0 R_b)$, where $\gamma_0=1+2/(d-2)$.
For $\Theta>4$ the outer shells therefore move closer together fast
enough to compress the gas. At $\Theta=4$ the leading term vanishes
at the surface. The next term depends on the quadratic coefficient
of the displacement on $\mathcal W^u$ (see \eqref{density-alpha-first}).

For Lane--Emden stars with $6/5<\gamma<4/3$, Proposition~\ref{prop:polytropic-spectral}
verifies the hypotheses of Theorems~\ref{thm:one-mode} and~\ref{thm:density}.
The bound \eqref{eq:moment-intro} gives $\Theta>4$ for
$6/5<\gamma\le\gamma_\dagger\simeq1.26438183$ and $\Theta>7$ at
$\gamma=5/4$. The set of exponents with $\Theta=4$ is finite,
nonempty and contained in $(\gamma_\dagger,4/3)$
(Proposition~\ref{prop:critical-index}). We do not know whether it
contains more than one exponent.

\subsection{Related work}
\step{Radial instability}
The linear equation for radial pulsations goes back to Eddington
\cite{Eddington}. Lin and Zeng
\cite[Theorems~1.1--1.3 and Remark~3.8]{LinZeng2022} related it to
the Hamiltonian formulation, proved the turning point principle and
obtained an exponential trichotomy.

For stars with a growing mode and $M'(\nu)\ne0$, Lin and Wu
\cite[Theorems~4.1 and~4.4]{LinWu2026} proved escape in the
$W^{1,\infty}$ deformation norm under an energy deficit or a cone
condition on the initial unstable projection, provided the solution
in their variational class exists up to the indicated time.
They allow $C^1$ pressure laws with $P'>0$ for $\rho>0$ and
$\rho^{1-\gamma_0}P'(\rho)$ tending to a positive limit at vacuum
for some $6/5<\gamma_0<2$. For $6/5<\gamma<4/3$ they also constructed
small compatible data leading to instability in a higher-order norm
\cite[Theorem~4.9]{LinWu2026}.

Under our hypotheses and for $\Delta<0$,
Proposition~\ref{prop:directed} gives a lower bound proportional to
$|\Delta|\cosh^2(\sigma_{\min}t)$ for the squared displacement norm
$\|q(t)\|_{\mathscr H}^2$ while the deformation stays small.
Write $\Pi_-$ for the negative spectral projection of $H$.
The bound holds forward in time if
$\langle\Pi_-q(0),\Pi_-v(0)\rangle>0$, backward in time if the
pairing is negative, and in both directions if it vanishes.
At $\Delta=0$ the three errors in \eqref{intro-pair} still quantify
the departure from the matched trajectories.

\step{Dynamics at the ground state energy}
For the focusing energy-critical wave equation in dimensions $3,4,5$,
Duyckaerts and Merle \cite[Theorem~1]{DuyckaertsMerle} constructed
two nonstationary threshold solutions converging exponentially to
the ground state. For the radial focusing cubic Klein--Gordon
equation in three dimensions, Nakanishi and Schlag
\cite[Theorem~1.4, (1.17)]{NakanishiSchlag2011} show under their
spectral hypothesis that, for a fixed ground state and a fixed
direction of trapping in time, the nonstationary trapped solutions
at threshold form two orbits up to time translation.
In that problem free radiation can carry excess energy to infinity.
In a star the oscillations remain confined. Estimate
\eqref{eq:ancient-distance} measures their contribution by the
squared distance to the nonlinear graph.

\step{Construction and characterization of the manifold}
In their work on capillary waves and quasilinear equations,
Shatah and Zeng \cite[Theorem~2.1, (2.9)]{ShatahZeng2026}
use the Lyapunov--Perron method. They prescribe the growing
amplitudes at time zero and recover the complementary component
by integration from $-\infty$ along exponentially decaying paths.
Their estimates for the linear evolution along these paths require
no differentiability of the ambient flow. For incompressible Euler
flows see Lin and Zeng \cite{LinZeng2013,LinZeng2014Corr}, and
for solitary waves see Nakanishi and Schlag \cite{NakanishiSchlag}.
Cheng and de la Llave \cite{CL} exploit smoothing estimates for
parts of the evolution.

Here we construct the graph directly from the invariance equation
on the fixed mass interval. Elliptic resolvent estimates recover
the two spatial derivatives lost in the pressure force. We then
solve a finite-dimensional equation for the trajectories on the
graph. The construction requires no solution map off the graph.
For local well-posedness with a physical vacuum
see \cite{CoutandShkoller2012,JangMasmoudi2015} for Euler and
\cite{GuLei2016,LuoXinZeng2014} for self-gravitating gases.

For fixed $0<\beta<\sigma_{\min}$, Lemma~\ref{lem:uniqueness}\textup{(ii)}
gives uniqueness for prescribed terminal growing amplitudes when
both solutions are sufficiently small in $E\times E$ and their
difference is $O(e^{\beta t})$ in $X$ as $t\to-\infty$.
At the stellar energy, Theorem~\ref{thm:unstable} requires only
small deformation throughout the past. It yields both membership
in $\mathcal W^u$ and exponential convergence in $E\times E$.

\step{Expansion}
For $6/5<\gamma<4/3$, Cheng, Cheng and Lin
\cite[Theorem~1.5 and Remark~1.8]{ChengChengLin2025} constructed
global radial weak solutions in an invariant set defined by a virial
inequality and a mass--energy constraint. For global strong solutions
in this class they obtained a quadratic lower bound in time for the
square of the support radius.

Chen and Lin \cite[Theorem~1.1]{ChenLinCollapse} constructed white
dwarfs collapsing in finite time at masses slightly above the
Chandrasekhar mass. For admissible profiles of arbitrary mass and
a class of pressure laws they proved global expansion for sufficiently
large velocities $u_0(r)=\Lambda r$ \cite[Theorem~1.1]{ChenLinExpansion}.
In their shell coordinate $a$, the bounds $r_t/a>0$ and $r_{ta}>0$
in \cite[(1.15)]{ChenLinExpansion} imply
$\partial_t\log\rho|_a=-2r_t/r-r_{ta}/r_a<0$.
On the local expanding orbit of Theorem~\ref{thm:one-mode} the
velocity can be arbitrarily small and the material derivative can
be positive in the outer layers. We make no assertion of global
expansion.

\subsection{Outline of the proofs}\label{intro-outline}
\step{Constructing the graph}
Suppose we prescribe linear dynamics for the parameters in a
Fourier--Taylor expansion, as in Reinhardt and Mireles James
\cite{RMJ}. If $a_j'=\sigma_j a_j$, the coefficient of $a^\alpha$ in
the displacement equation involves $H+\omega^2$, where
$\omega=\sum_i\alpha_i\sigma_i$ and $|\alpha|\ge2$. If
$\omega=\sigma_j$, then $(H+\omega^2)\phi_j=0$, so the forcing
at this order must be orthogonal to $\phi_j$.

Following the parameterization method
\cite{CabreFontichLlave2003,CabreFontichLlave2005}, we determine
the embedding and the vector field on the graph simultaneously.
For $q_{tt}+Hq+\mathcal N(q)=0$ we use the growing amplitudes
\[
 a_j=\tfrac12\langle q+\sigma_j^{-1}q_t,\phi_j\rangle,\qquad
 a_j'=\sigma_j a_j-\frac{1}{2\sigma_j}
                         \langle\mathcal N(q),\phi_j\rangle .
\]
This choice leaves resonant terms in the reduced vector field
and avoids division by $\omega-\sigma_j$. For the decaying
amplitudes the divisors are $\omega+\sigma_j$. On the positive spectral subspace
the inverse of $H+\omega^2$ recovers the two spatial derivatives
lost in the pressure force, up to the vacuum boundary. Acting on
the displacement space, the same inverse gains a factor
$|\alpha|^{-2}$, which compensates for two derivatives in the
parameters (see \eqref{degree-inverses}).

\step{Matching the forced oscillations}
In the nonlinear equation the growing modes can themselves excite
the oscillatory modes. To see how the graph accounts for this
response, consider $\dot g=\sigma g$ with $\sigma>0$. For $\nu>0$
the general solution of $\ddot\zeta+\nu^2\zeta=g^2$ is
\[
 \zeta(t)=\frac{g(t)^2}{4\sigma^2+\nu^2}+A\cos(\nu t)+B\sin(\nu t).
\]
Prescribing $g(T)$ fixes the first term, the unique solution
tending to zero in the past. Subtracting it leaves the free
oscillation. In the Euler--Poisson problem the graph supplies
the forced component at every order.
To resolve the scale $\delta^2e^{-\sigma_{\min}(T-s)}$ in
\eqref{intro-pair}, we compare with exact trajectories.
An expansion at the star alone leaves an $O(\delta^3)$ error
independent of the interval length.

\step{Expanding along an exact trajectory}
Write $\mathcal G(q)=Hq+\mathcal N(q)$ and let $\mathcal F$ denote
the energy relative to the star. For either trajectory $P=(Q,V_g)$
put $(w,z)=U-P$ and $L=D\mathcal F(P)[w,z]$. Even for $P=P^u$,
matching at $T$ need not give $L(T)=0$. By the equations of
motion and symmetry of the linearized force,
\[
 L'=-\langle\mathcal G(Q+w)-\mathcal G(Q)-D\mathcal G(Q)w,V_g\rangle,
 \qquad |L'|\lesssim d_{\rm def}(V_g)\|w\|_V^2 .
\]
Only the velocity of $P$ enters the deformation norm. For
$\sigma=\sigma_{\min}$ the weights $w_u(t)=e^{-\sigma(T-t)}$ and
$w_s(t)=e^{-\sigma(t-s)}$ in \eqref{eq:pair-weights} have constant
product $e^{-\sigma(T-s)}$. For $P=P^u$, $d_{\rm def}(V_g)$
contributes $w_u$ and the term in $\|w\|_V^2$ quadratic in the
displacement of $P^s$ contributes $w_s^2$. Thus
\[
 \int_s^T w_u(t)w_s(t)^2\,\mathrm{d}t
 =e^{-\sigma(T-s)}\frac{1-e^{-\sigma(T-s)}}{\sigma}
 \le \sigma^{-1}e^{-\sigma(T-s)} .
\]
Interchanging $w_u$ and $w_s$ gives the same bound. In particular,
integration costs no factor of $T-s$ in \eqref{eq:pair-signed}.

For any $\tau\in[s,T]$ we compare with the same $P^s$ on $[s,\tau]$
and $P^u$ on $[\tau,T]$. Their decay on the complementary intervals
bounds all three errors in \eqref{intro-pair} in norm by
$C\|U(\tau)\|_X$. When $\Delta\le0$, projection at $\tau$ gives
\[
 \|U(\tau)\|_X\lesssim
 w_s(\tau)\|\Pi_-q(s)\|_{\mathscr H}
 +w_u(\tau)\|\Pi_-q(T)\|_{\mathscr H}.
\]
If the terms agree, their product gives \eqref{intro-pair}. Otherwise
the smaller projection is at most $e^{-\sigma(T-s)}$ times the larger.
At that endpoint we use $\|U\|_X\lesssim\|\Pi_-q\|_{\mathscr H}$
by \eqref{eq:tube-cone}.

\subsection{Notation and conventions}\label{sec:notation}
Let $m_*(r)$ denote the mass enclosed within radius $r$ at equilibrium.
The shell enclosing mass $\mu$ has equilibrium radius
$r=r_*(\mu)=m_*^{-1}(\mu)$ and current radius $x=R(t,\mu)$.
Thus $\rho_R(t,\mu)=\rho(t,x)$. At the surface we write
$R_b=r_*(M)$ and $R_{\rm surf}(t)=R(t,M)$.
We use the same letter for a displacement in different coordinates.
The inner product in $\mathscr H$ is linear in the first argument and satisfies
\[
 \langle f,g\rangle=\int_0^M f\overline g\,\mathrm{d}\mu
 =4\pi\int_0^{R_b}f(m_*(r))\overline{g(m_*(r))}\,\rho_*(r)r^2\,\mathrm{d}r .
\]
The displacement and force spaces $E,Y$ are defined in \eqref{spaces-EY}.
For $U=(q,v)$ the energy norm is
$\|U\|_X^2=\|q\|_V^2+\|v\|_{\mathscr H}^2$, with $V$ as in \eqref{eq:V}.

For the eigenfunctions in Subsection~\ref{sec:mainA} we set
\[
 \Phi a=\sum_{j=1}^m a_j\phi_j,\qquad
 (\Phi^*f)_j=\langle f,\phi_j\rangle,\qquad
 S=\operatorname{diag}(\sigma_1,\ldots,\sigma_m).
\]
Under \eqref{eq:spectral}, $\Pi_-=\Phi\Phi^*$ and $\Pi_+=I-\Pi_-$
are the negative and positive spectral projections of $H$.
The maps $p_u,p_s$ in \eqref{modal-coordinates} give the growing
and decaying amplitudes of the full state $U$, respectively.

For a normed space $Z$ we write $B_r(Z)=\{z\in Z:\|z\|_Z<r\}$
and abbreviate $B_r=B_r(\R^m)$. Solutions are real unless otherwise
stated. The subscript $\C$ in the complexification $Z_{\C}$ of a
real space $Z$ is omitted in estimates. We write $D$ for the
Fr\'echet derivative and $\mathcal L^\ell(Z;W)$ for the space
of bounded $\ell$-linear maps $Z^\ell\to W$ equipped with the
operator norm. In particular, $\mathcal L(Z,W)=\mathcal L^1(Z;W)$.

For $A,B\ge0$ we write $A\lesssim B$ if $A\le CB$ and $A\sim B$
if $cB\le A\le CB$. An $O(B)$ term is bounded by $CB$ in absolute value
or in the indicated norm. The constants $c,C>0$ may vary from line to
line and depend on the equilibrium, $d,G$, the spectral gaps,
the domain and supremum norm of the holomorphic extension of $F$, and the
charts, weight and H\"older exponent in Subsection~\ref{sec:equilibrium}.
For admissible radii we allow dependence on the positive lower
bounds for $R/r_*$ and $R_\mu/(r_*)_\mu$. Once the graph is fixed,
the estimates in Subsection~\ref{sec:pair} are uniform in the
solution, the time interval and the smallness parameter.
The constants in the observation estimates may depend on the sampling interval.

\subsection{Organization of the paper}\label{sec:organization}
Section~\ref{sec:linearization} develops the linear and variational
estimates. Sections~\ref{sec:graph} and~\ref{sec:regularity} give the
construction and regularity of the graph trajectories.
Section~\ref{sec:energy-characterization} completes the proof of
Theorem~\ref{thm:unstable} and reconstructs the Eulerian flow.
Sections~\ref{sec:one-mode} and~\ref{sec:density} prove
Theorems~\ref{thm:one-mode} and~\ref{thm:density}, respectively.
Section~\ref{sec:polytropes} treats Lane--Emden stars, including
the asymptotic velocity at critical mass.
Appendix~\ref{app:eulerian} identifies the Eulerian linearization.
Appendix~\ref{app:comparison} compares the exit estimates with those
of Lin and Wu \cite{LinWu2026} and proves the directional growth bound.

\subsection{Acknowledgments}
G.~Chen received partial support from the National Science Foundation
(DMS-2350301 and CAREER-DMS-2540992), the Simons Foundation
(MP-TSM-00002258), and the AMS Stefan Bergman Fellowship.
Z.~Lin received partial support from the National Natural Science
Foundation of China (Grant No.~12494544).

\step{AI Use Disclosure}
The authors used OpenAI's ChatGPT to explore proof strategies, check
intermediate calculations and arguments, and help draft and revise
the manuscript. The authors take full responsibility for the
mathematical results, proofs, references, and exposition.

\section{Radial displacements and the linearized operator}\label{sec:linearization}

\subsection{The equations in Eulerian and mass coordinates}\label{sec:model}
The three-dimensional Euler--Poisson system reads
\begin{equation}\label{eulerian-mass}
\begin{cases}
 \partial_t\rho+\operatorname{div}(\rho\mathbf u)=0,\\
 \rho(\partial_t\mathbf u+\mathbf u\cdot\nabla\mathbf u)
       +\nabla P(\rho)=-\rho\nabla\Psi,\\
 \Delta\Psi=4\pi G\rho,\qquad \displaystyle\lim_{|x|\to\infty}\Psi(t,x)=0.
\end{cases}
\end{equation}
Here $\rho,\mathbf u,\Psi$ are the density, velocity and gravitational
potential. We extend $\rho$ by zero outside the ball occupied by the
gas. The boundary moves with the gas and satisfies
\[
 \rho=0,\qquad 0<-\partial_{\mathbf n}P'(\rho)<\infty
\]
with the derivative taken from the interior in the direction of
the outward unit normal $\mathbf n$.

For $r=|x|$ and $\mathbf u(t,x)=u_{\rm rad}(t,r)x/r$, the
continuity equation gives
\[
 \mu(t,r)=4\pi\int_0^r \rho(t,s)s^2\,\mathrm{d}s,\qquad
 \partial_t\mu=-4\pi r^2\rho u_{\rm rad}=-u_{\rm rad}\partial_r\mu.
\]
Since $\rho>0$ in the interior, the restriction of $\mu(t,\cdot)$
to $[0,R_{\rm surf}(t)]$ is strictly increasing with range $[0,M]$.
Denote its inverse by $R(t,\cdot)$. For $0<\mu<M$, differentiating
$\mu(t,R(t,\mu))=\mu$ and integrating Poisson's equation over the
ball of radius $R$ give
\[
 R_t=u_{\rm rad}(t,R),\qquad
 \rho(t,R)=\frac{1}{4\pi R^2R_\mu},\qquad
 \Psi_r(t,R)=\frac{G\mu}{R^2}.
\]
Since $\rho_R^{-1}\partial_r P(\rho)|_{r=R}=4\pi R^2\partial_\mu P(\rho_R)$,
the momentum equation gives \eqref{intro-radius}. The substitution
$\mathrm{d}\mu=4\pi r^2\rho\,\mathrm{d}r$ gives the kinetic and internal
energies in \eqref{energy-definition}. For the gravitational energy,
set $m(r)=\mu(t,r)$ at fixed time.
Integration by parts gives
\[
 \frac12\int_{\R^3}\rho\Psi\,\mathrm{d}x
 =-\frac{G}{2}\int_0^\infty\frac{m(r)^2}{r^2}\,\mathrm{d}r
 =-G\int_0^M\frac{\mu}{R(t,\mu)}\,\mathrm{d}\mu .
\]
Here $\Psi_r=Gm/r^2$, and $m\Psi$ and $m^2/r$ vanish at zero and at infinity.

\step{Choice of shell coordinate}
Makino \cite[(4)--(5)]{Makino2015} passes from enclosed mass to the
equilibrium radius. Chen and Lin use enclosed mass for collapse
\cite[(2.4)--(2.5)]{ChenLinCollapse} and a reference density $\bar\rho$
for expansion \cite[(1.9)--(1.10), (1.14)]{ChenLinExpansion}.
Their shell label $a$ in the latter problem is related to $\mu$ by
\[
 \mu=m(a)=4\pi\int_0^a\bar\rho(s)s^2\,\mathrm{d}s,\qquad
 r(t,a)=R(t,m(a)).
\]
Indeed, $r_a=4\pi a^2\bar\rho(a)R_\mu$ and $h'(\rho)=P'(\rho)/\rho$
for the specific enthalpy $h$, so in the interior
\[
 \rho(t,r(t,a))=\frac{a^2\bar\rho(a)}{r^2 r_a},\qquad
 4\pi R^2\partial_\mu P(\rho_R)
 =\frac{\partial_a h(\rho(t,r(t,a)))}{r_a}.
\]
For the corresponding Lagrangian formulation at $\gamma=4/3$ see
Had\v zi\'c and Jang \cite[(2.27)--(2.31)]{HadzicJang2018}.

\subsection{The equilibrium and the spaces of radial
displacements}\label{sec:equilibrium}
We assume \eqref{intro-pressure}. Thus $P(\rho)=O(\rho^{1+2/(d-2)})$
and $e(\rho)=O(\rho^{2/(d-2)})$ as $\rho\downarrow0$. For
$P(\rho)=\kappa\rho^\gamma$, $1<\gamma<2$, the parameters are
$d=2+2/(\gamma-1)$ and $F\equiv\kappa\gamma$.

Fix a regular equilibrium with central density $\rho_c>0$, radius
$R_b<\infty$ and mass $M$. Its density $\rho_*$ is positive on
$[0,R_b)$ and satisfies
\begin{equation}\label{eq:hydrostatic}
\begin{gathered}
 \frac{\mathrm{d}}{\mathrm{d}r}P(\rho_*)=-\frac{Gm_*\rho_*}{r^2},
 \qquad m_*'=4\pi r^2\rho_*,
\\
 \qquad m_*(0)=0,\quad m_*(R_b)=M,\quad \rho_*(R_b)=0.
\end{gathered}
\end{equation}
For some $Z_*>\rho_c^{1/(d-2)}$ and
$\delta_F>0$ we assume that $F$ is positive on $[0,Z_*]$ and
extends to a bounded holomorphic function on
\[
 \mathcal O_{2\delta_F}
 =\{z\in\C:\operatorname{dist}(z,[0,Z_*])<2\delta_F\}.
\]
We restrict $\rho_R^{1/(d-2)}$ to $[0,Z_0]$, where
$\rho_c^{1/(d-2)}<Z_0<Z_*$. This leaves a fixed complex
neighborhood of the entire range, including zero, on which to
expand $F$.

The specific enthalpy $h$ and its equilibrium profile $h_*$ satisfy
\[
 h(\rho)=\int_0^\rho\frac{P'(s)}{s}\,\mathrm{d}s,\qquad
 h_*(r)=h(\rho_*(r)),\qquad h_*'(r)=-\frac{Gm_*(r)}{r^2}.
\]
At the center $h_*'=O(r)$, whence $\rho_*=\rho_c+O(r^2)$ and
$m_*(r)=\frac{4\pi}{3}\rho_c r^3+O(r^5)$. At the surface,
$h_*'(R_b)=-\frac{GM}{R_b^2}<0$ and \eqref{intro-pressure} gives
\[
 h(\rho)=\rho^{\frac{2}{d-2}}
 \left(\frac{d-2}{2}F(0)+o(1)\right)\quad(\rho\downarrow0).
\]
Since $h_*(r)\sim R_b-r$, inversion of the enthalpy law followed
by integration of $m_*'=4\pi r^2\rho_*$ yields, as $r\uparrow R_b$,
\[
 \rho_*(r)\sim(R_b-r)^{\frac{d-2}{2}},\qquad
 M-m_*(r)\sim(R_b-r)^{\frac d2}.
\]

\step{Displacement and force}
In a coordinate $s$ the coefficient of $-\partial_s^2$ in the linearized
pressure force is $P'(\rho_*)/((r_*)_s)^2$ (see \eqref{eq:profile-operator}).
Since $P'(\rho_*)\sim R_b-r_*$ near the surface, we choose
$1-s\sim\sqrt{R_b-r_*}$ there. More precisely, let $\vartheta:[0,1]\to[0,1]$
be a strictly increasing homeomorphism, smooth on $(0,1)$ with
$\vartheta'>0$, and set $\mu=M\vartheta(s)$. We require
\[
 \vartheta(s)=z^3,\quad z=s\quad\text{near }s=0,\qquad
 \vartheta(s)=1-y^d,\quad y=1-s\quad\text{near }s=1.
\]
Thus $r_*\sim z$ near the center and $R_b-r_*\sim y^2$ near the surface. To
construct $\vartheta$, prescribe $\vartheta'=3s^2$ and
$\vartheta'=d(1-s)^{d-1}$ near the respective endpoints and interpolate
smoothly to a small positive constant in the interior. Taking the
neighborhoods sufficiently small keeps the integral below one. Adding a
nonnegative smooth function supported in the interior brings it to one.

Let $\varsigma$ be smooth on $[0,1]$, positive on $(0,1]$ and equal to $s$
near zero and to $1$ near one. We factor out the zero of the displacement at
the center by writing $q=R-r_*=\varsigma u$, where $u$ is the
displacement profile in $s$.

Fix $0<\eta<\frac{1}{4}$. For $j\in\mathbb N_0=\{0,1,\ldots\}$ denote by
$h^{j,\eta}$ the closure of smooth functions in $C^{j,\eta}([0,1])$. Put
$h^\eta=h^{0,\eta}$ and $[u]_\eta=\sup_{s\ne
s'}\frac{|u(s)-u(s')|}{|s-s'|^\eta}$. We measure the force in $Y$ and the
displacement in $E$, where
\begin{equation}\label{spaces-EY}
 \begin{aligned}
 Y&=\{\varsigma u:u\in h^\eta\},&
 \|\varsigma u\|_Y&=\|u\|_{h^\eta},\\
 E&=\{\varsigma u:u\in h^{2,\eta},\ u_s(0)=u_s(1)=0\},&
 \|\varsigma u\|_E&=\|u\|_{h^{2,\eta}}.
 \end{aligned}
\end{equation}
At the center the condition $u_s(0)=0$ is necessary for a smooth radial
profile. At the surface $u_s(1)=0$ implies $u_y=O(y)$ without restricting
$u(1)$. In the two endpoint charts,
\[
 \frac{q_\mu}{(r_*)_\mu}
 =\begin{cases}
 \dfrac{u+zu_z}{(r_*)_z}&\text{at the center},\\[5pt]
 \dfrac{y^{-1}u_y}{y^{-1}(r_*)_y}&\text{at the surface}.
 \end{cases}
\]
Lemma~\ref{lem:equilibrium} shows that both denominators are
bounded away from zero. Since
$\frac{u_y}{y}=\int_0^1u_{yy}(\theta y)\,\mathrm{d}\theta$,
\[
 \left\|\frac{q}{r_*}\right\|_{C^0}
 +\left\|\frac{q_\mu}{(r_*)_\mu}\right\|_{C^0}\le C\|q\|_E.
\]
Thus $R/r_*$ and $R_\mu/(r_*)_\mu$ are bounded away from zero for $q$ in a
sufficiently small ball in $E$.

For a radius $R$ and its displacement $q=R-r_*$ define
\[
 \mathfrak F[R]=4\pi R^2\partial_\mu P(\rho_R)+\frac{G\mu}{R^2},
 \qquad \mathcal G(q)=\mathfrak F[r_*+q].
\]
Since $\mathcal G(0)=0$, we set $H=D\mathcal G(0)$ and
$\mathcal N(q)=\mathcal G(q)-Hq$. The displacement solves
\begin{equation}\label{eq:perturbation}
 q_{tt}+\mathcal G(q)=q_{tt}+Hq+\mathcal N(q)=0 .
\end{equation}
By Lemma~\ref{lem:force}, $\mathcal N$ is analytic from a neighborhood
of zero in $E$ into $Y$ and vanishes to second order.

\step{Energy space and modal coordinates}
Since $\mathrm{d}\mu=M\vartheta'(s)\,\mathrm{d}s$, we have
$\|\varsigma u\|_{\mathscr H}=\|u\|_{L^2(w\,\mathrm{d}s)}$ with
$w=M\vartheta'\varsigma^2$.
Let $V$ be the completion of $\{\varsigma u:u\in C_c^\infty(0,1)\}$
in the norm
\begin{equation}\label{eq:V}
 \|\varsigma u\|_V^2=\int_0^1w(s)(|u|^2+|u_s|^2)\,\mathrm{d}s .
\end{equation}
We have $E\hookrightarrow V$ and $Y\hookrightarrow\mathscr H$.
Write $D(H)$ for the domain of the self-adjoint realization in
Proposition~\ref{prop:linear-resolvent}. Under \eqref{eq:spectral}
set $H_+=H|_{\Pi_+\mathscr H}$, $E_+=\Pi_+E$ and $Y_+=\Pi_+Y$.

For $U=(q,v)$ define the growing and decaying amplitudes by
\begin{equation}\label{modal-coordinates}
 (p_uU)_j=\tfrac12\langle q+\sigma_j^{-1}v,\phi_j\rangle,\qquad
 (p_sU)_j=\tfrac12\langle q-\sigma_j^{-1}v,\phi_j\rangle .
\end{equation}
For $q_{tt}+Hq=0$, $x_j=\langle q,\phi_j\rangle$ solves
$\ddot x_j=\sigma_j^2x_j$. Hence $\partial_t(p_uU)=S(p_uU)$
and $\partial_t(p_sU)=-S(p_sU)$. Conversely,
\[
 \Pi_-q=\Phi(p_uU+p_sU),\qquad \Pi_-v=\Phi S(p_uU-p_sU).
\]

\begin{definition}
Let $I$ be a time interval. We call $R=r_*+q$ \emph{admissible} on
$I$ if $\rho_R^{1/(d-2)}\in[0,Z_0]$ and the ratios $R/r_*$ and
$R_\mu/(r_*)_\mu$ are positive up to the endpoints, uniformly on
compact time intervals in $I$. A pair $U=(q,v)$ is a \emph{strong
solution} on $I$ if $R$ is admissible and
\begin{equation}\label{strong-class}
 U\in C(I;E\times E)\cap C^1(I;E\times Y),\qquad
 q_t=v,\qquad v_t=-\mathcal G(q),
\end{equation}
where the last identity holds in $Y$. We call a solution \emph{ancient}
if it is defined on $(-\infty,0]$.
\end{definition}

In \eqref{strong-class} the force is evaluated at the actual radius.
For the global law $P(\rho)=\kappa\rho^{4/3}$ in
Subsection~\ref{sec:mass-critical} only, we allow $Z_0$ and $Z_*$
to depend on the compact time interval.

The ratios in \eqref{eq:strain-def} are the tangential and radial eigenvalues
of the gradient of the displacement $x\mapsto q(m_*(|x|))x/|x|$. In the two
endpoint charts these ratios extend continuously to the boundary and agree at
the center. Hence $d_{\rm def}$ is equivalent to the $W^{1,\infty}$ norm of
the displacement on the reference ball and depends continuously on time for a
strong solution. If $d_{\rm def}(q)$ is small, the Lipschitz constant of the
displacement is less than one. Adding the displacement to the identity yields
an orientation-preserving bi-Lipschitz map with Jacobian close to one. Since
$\rho_R=\rho_*/[(R/r_*)^2 R_\mu/(r_*)_\mu]$ and $\rho_c^{1/(d-2)}<Z_0$, the
density remains in the prescribed range.

\subsection{The equilibrium near the center and the surface}
\label{sec:endpoints}
The graph construction uses $H$ in H\"older spaces and the energy
comparison uses its symmetric form. To identify the spectra of these
two realizations in Proposition~\ref{prop:linear-resolvent}, we first
determine the coefficients at the two singular endpoints.

We write $C^k_{\mathrm{even}}$ for the space of functions whose even
extension across zero belongs to $C^k$. We first factor out the leading
powers of $z$ and $y$.

\begin{lemma}\label{lem:equilibrium}
Assume the equilibrium and pressure hypotheses of
Subsection~\ref{sec:equilibrium}. The following representations
hold in fixed neighborhoods of the endpoints.

\begin{enumerate}
\item Near the center,
\begin{equation}\label{center-low}
 r_*(z)=zA_c(z),\qquad B_c=A_c+zA_c',\qquad
 \rho_*(z)=\frac{3M}{4\pi A_c(z)^2B_c(z)} .
\end{equation}
The functions $A_c,B_c,\rho_*$ extend evenly across $z=0$ and satisfy
\[
 \min\{A_c,B_c,\rho_*\}\ge c,\qquad
 \|A_c\|_{C^6}+\|B_c\|_{C^6}+\|\rho_*\|_{C^6}\le C .
\]

\item Near the surface,
\begin{equation}\label{background-endpoint}
 \begin{gathered}
 r_*(y)=R_b-y^2\widehat k(y),\qquad
 \rho_*(y)=y^{d-2}\varrho_*(y),\\
 \ell_*=-\frac{(r_*)_y}{y}=\frac{dM}{4\pi r_*^2\varrho_*}.
 \end{gathered}
\end{equation}
Here
\[
 \min\{\widehat k,\varrho_*,\ell_*\}\ge c,\qquad
 \|\widehat k\|_{C^4}+\|\varrho_*\|_{C^4}+\|\ell_*\|_{C^4}\le C .
\]
\end{enumerate}
For fixed $d,M,G$, the constants depend only on the geometric
bounds of the star, $(\min_{[0,Z_*]}F)^{-1}$ and
$\|F\|_{C^8([0,Z_*])}$.
\end{lemma}

\begin{proof}
Abbreviate $\rho=\rho_*(r)$, $m=m_*(r)$ and $h=h_*(r)$.
In both endpoint charts we use the averages
\begin{equation}\label{eq:average}
 J_bf(\tau)=\int_0^1\theta^{b-1}f(\theta\tau)\,\mathrm{d}\theta,\qquad b>0.
\end{equation}

\step{The center}
Choose $r_0>0$ so that $\rho\ge\rho_c/2$ on $[0,r_0]$. Since
$P'(\rho)/\rho$ is bounded away from zero there, the enthalpy law
has a smooth inverse $f$ on the corresponding range and $\rho=f(h)$.
Extend $h$ evenly to $[-r_0,r_0]$. The equations for $m$ and $h$ yield
\[
 m(r)=4\pi r^3 J_3(f\circ h)(r),\qquad
 h_r(r)=-4\pi G r J_3(f\circ h)(r).
\]
The second identity holds also at $0$ since $h(r)-h(0)=O(r^2)$.
As $J_3$ preserves parity,
\[
 \partial_r^j h_r
 =-4\pi G\left(r J_{3+j}\partial_r^j(f\circ h)
      +jJ_{2+j}\partial_r^{j-1}(f\circ h)\right),\qquad 0\le j\le5,
\]
where the second term is omitted for $j=0$. In particular, $\|h_r\|_{C^j}\le
C_j\|f\circ h\|_{C^j}$. Starting with $j=0$, we apply the chain rule
successively to obtain $h\in C^6_{\mathrm{even}}$ and $b_c=4\pi J_3(f\circ
h)\in C^6_{\mathrm{even}}$. To bound the derivatives of $f$ we differentiate
$f'(h)=f(h)/P'(f(h))$.

Writing $r=zA_c$ in $m=Mz^3$, we obtain
\[
 A_c^3 b_c(zA_c)=M,\qquad
 \left.\partial_A\bigl(A^3 b_c(zA)\bigr)\right|_{z=0,A=A_c(0)}
 =3A_c(0)^2b_c(0)>0 .
\]
The implicit function theorem gives a local $C^6$ solution, which is even by
uniqueness. Differentiating $m(zA_c(z))=Mz^3$ yields
\[
 B_c=A_c+zA_c'=\frac{3M}{4\pi A_c^2 f(h(zA_c))}.
\]
This identity gives the $C^6$ bound for $B_c$ without differentiating
$A_c$ a seventh time.

\step{The vacuum boundary}
Put $\tau=\sqrt h$ and $\zeta=\rho^{1/(d-2)}$.
Substitution in the enthalpy integral gives
\[
 h=\zeta^2H_0(\zeta),\qquad
 H_0(\zeta)=(d-2)\int_0^1\theta F(\theta\zeta)\,\mathrm{d}\theta .
\]
To invert this relation, write $\zeta=\tau L(\tau)$ and solve $L^2H_0(\tau
L)=1$. At $\tau=0$ the positive root is $L(0)=H_0(0)^{-\frac{1}{2}}$, where
$H_0(0)=\frac{d-2}{2}F(0)$. The derivative of $L^2H_0(\tau L)$ with respect
to $L$ at this root is $2\sqrt{H_0(0)}$. This derivative stays bounded away
from zero on a smaller interval. Implicit differentiation up to order eight
then bounds $\|L\|_{C^8}$ and $\|L^{-1}\|_{C^0}$. Hydrostatic balance becomes
\begin{equation}\label{fixed-star-vacuum-ode}
 r_\tau=-\frac{2\tau r^2}{Gm},\qquad
 m_\tau=-\frac{8\pi}{G}\tau^{d-1}L(\tau)^{d-2}\frac{r^4}{m},
 \qquad (r,m)(0)=(R_b,M).
\end{equation}
Since $d>4$, $\tau^{d-1}$ is $C^3$ up to $\tau=0$. On a small
interval with $r\ge R_b/2$ and $m\ge M/2$ the system therefore
gives $C^4$ bounds for $r,m$. Indeed, writing $X=(r,m)$ and
$X'=\mathcal B(\tau,X)$, we have
\[
 X^{(j+1)}=(\partial_\tau+\mathcal B\cdot\nabla_X)^j
                  \mathcal B(\tau,X),\qquad 0\le j\le3 .
\]

Integration of \eqref{fixed-star-vacuum-ode} gives
\[
 \begin{aligned}
 R_b-r=\tau^2k(\tau),&\qquad k=\frac2GJ_2\left(\frac{r^2}m\right),\\
 M-m=\tau^dc(\tau),&\qquad c=\frac{8\pi}{G}J_d\left(\frac{L^{d-2}r^4}m\right).
 \end{aligned}
\]
The functions $k$ and $c$ are positive and belong to $C^4$ since
$(J_bf)^{(j)}=J_{b+j}f^{(j)}$. To invert the relation $y=\tau\left(\frac
cM\right)^{\frac1d}$, we write
\[
 \tau=yA_v(y),\qquad A_v^dc(yA_v)=M.
\]
At $y=0$ the derivative of the second equation with respect to $A_v$ is
$dA_v(0)^{d-1}c(0)>0$. The implicit function theorem gives $A_v\in C^4$.
Hence the functions
\[
 \widehat k=A_v^2k(yA_v),\qquad
 \varrho_*=[A_vL(yA_v)]^{d-2},\qquad
 \ell_*=\frac{dM}{4\pi r_*^2\varrho_*}
\]
have the asserted bounds. The identity for $\ell_*$ follows from
$m_y=-dMy^{d-1}=4\pi r_*^2\rho_*(r_*)_y$.
\end{proof}

\subsection{Analyticity of the force}
In the interior, logarithmic differentiation of
$\rho_R=(4\pi R^2R_\mu)^{-1}$ gives
\begin{equation}\label{eq:interior-force}
 \mathfrak F[R]=-P'(\rho_R)
       \left(\frac2R+\frac{R_{\mu\mu}}{R_\mu^2}\right)
       +\frac{G\mu}{R^2}.
\end{equation}
Near the center set $R=zA$, $B=A+zA_z$ and
$D_n=\partial_z^2+\frac{n-1}{z}\partial_z$. Since $R_\mu=\frac{B}{3Mz^2}$,
the two apparently singular terms in \eqref{eq:interior-force} combine to
give
\[
 \frac2R+\frac{R_{\mu\mu}}{R_\mu^2}
 =\frac{2}{zA}-\frac{2}{zB}+\frac{B_z}{B^2}
 =\frac{z}{B^2}\left(D_5 A+\frac{2A_z^2}{A}\right).
\]
Hence
\begin{equation}\label{eq:center-force}
 \frac{\mathfrak F[zA]}{z}
 =-a_c(A,B)\left(D_5 A+\frac{2A_z^2}{A}\right)+\frac{GM}{A^2},
 \qquad
 a_c(A,B)=\frac{1}{B^2}P'\left(\frac{3M}{4\pi A^2B}\right).
\end{equation}
In the surface chart write
\[
 \ell=-\frac{R_y}{y},\qquad \varrho=\frac{dM}{4\pi R^2\ell},\qquad
 \rho_R=y^{d-2}\varrho,\qquad \mathcal D=y\partial_y.
\]
The normalized pressure is
\begin{equation}\label{normalized-pressure}
 P(y^{d-2}\varrho)=y^d\Pi_d(y,\varrho),\qquad
 \Pi_d(y,\varrho)=(d-2)\varrho^{\frac{d}{d-2}}
       \int_0^1\tau^{d-1}F(\tau y\varrho^{\frac{1}{d-2}})\,\mathrm{d}\tau.
\end{equation}
The identities
\[
 \mathcal D\ell=-R_{yy}-\ell,\qquad
 \frac{\mathcal D\varrho}{\varrho}
       =-\frac{2\mathcal DR}{R}-\frac{\mathcal D\ell}{\ell}
\]
show that the conormal derivatives are bounded in $h^\eta$ in terms of the
$E$ norm. Differentiating the pressure gives
\[
 (d+\mathcal D)\Pi_d(y,\varrho(y))
 =\varrho^{\frac{d}{d-2}}F(y\varrho^{\frac{1}{d-2}})
       \left(d-2+\frac{\mathcal D\varrho}{\varrho}\right).
\]
Since $\partial_\mu=-(dM y^{d-1})^{-1}\partial_y$, we conclude
\begin{equation}\label{force-smooth-formula}
 \mathfrak F[R]=-\frac{4\pi R^2}{dM}
 \varrho^{\frac{d}{d-2}}F(y\varrho^{\frac{1}{d-2}})
       \left(d-2+\frac{\mathcal D\varrho}{\varrho}\right)
       +\frac{GM(1-y^d)}{R^2}.
\end{equation}

\begin{lemma}\label{lem:force}
For some $r_0>0$ the map
$\mathcal G:B_{r_0}(E_{\C})\to Y_{\C}$ is holomorphic.
Its Taylor series
\begin{equation}\label{force-expansion}
 \mathcal G(q)=Hq+\sum_{\ell\ge2}N_\ell[q,\ldots,q]
\end{equation}
converges in $Y_{\C}$, uniformly on every smaller ball.
The coefficients are continuous symmetric $\ell$-linear maps
and satisfy
\[
 \|N_\ell\|_{\mathcal L^\ell(E_{\C};Y_{\C})}\le K_0 L_0^\ell
 \qquad(\ell\ge2)
\]
for constants $K_0,L_0>0$ independent of $\ell$.
\end{lemma}
\begin{proof}
Equations \eqref{eq:center-force} and \eqref{force-smooth-formula} express
the force in terms of bounded linear operations $E\to h^\eta$, products,
reciprocals, fractional powers, and composition with $F$. In particular, at
the surface we have
\[
 -\frac{q_y}y=-\int_0^1q_{yy}(\theta y)\,\mathrm{d}\theta,
 \qquad \|\frac{q_y}y\|_{h^\eta}\le C\|q\|_E.
\]
The same averaging formula applies to $\frac{u_z}{z}$ for
$q=zu$ at the center. For $J_\nu$ as in the proof of
Lemma~\ref{lem:equilibrium},
\[
 \|J_\nu f\|_{C^0}\le\frac{\|f\|_{C^0}}\nu,\qquad
 [J_\nu f]_\eta\le\frac{[f]_\eta}{\nu+\eta}.
\]
Since $J_\nu$ maps smooth functions to smooth functions, the bounds extend to
$h^\eta$ by density. The product estimate
$[fg]_\eta\le\|f\|_{C^0}[g]_\eta+\|g\|_{C^0}[f]_\eta$ makes $h^\eta$ a Banach
algebra. The series $(u_*+h)^\theta=u_*^\theta\sum_{j\ge0}\binom\theta
j\left(\frac{h}{u_*}\right)^j$ converges there for small $h$ if $\min u_*>0$.
At the surface we first factor out $y^{d-2}$ and take fractional powers only
of $\varrho$. On a sufficiently small complex ball, every factor that is
positive at equilibrium takes values in the right half-plane. We choose the
branch of each power that is positive on the positive real axis. We also
require each argument $u\in h^\eta$ of $F$ to take values in
$\mathcal O_{\delta_F}=\{z:\operatorname{dist}(z,[0,Z_*])<\delta_F\}$.
For fixed $j\ge0$, choose smooth $u_k\to u$ in $C^\eta$. For large
$k$ the segments from $u$ to $u_k$ lie in a common compact subset of
$\mathcal O_{\delta_F}$, and
\[
 F^{(j)}(u_k)-F^{(j)}(u)
 =(u_k-u)\int_0^1 F^{(j+1)}(u+\theta(u_k-u))\,\mathrm{d}\theta .
\]
The integral is uniformly bounded in $C^\eta$ since $F^{(j+1)}$ and
$F^{(j+2)}$ are bounded there and $\sup_k\|u_k\|_{C^\eta}<\infty$.
Thus $F^{(j)}(u)\in h^\eta$. Set
$C_F=\sup_{\mathcal O_{2\delta_F}}|F|$. Cauchy's formula and the
mean-value estimate on the convex set $\mathcal O_{\delta_F}$ give
\[
 \sup_{\mathcal O_{\delta_F}}|F^{(j)}|\le C_Fj!\delta_F^{-j},
 \qquad
 \|F^{(j)}(u)\|_{h^\eta}
 \le C C_Fj!\delta_F^{-j}
            \left(1+\frac{j+1}{\delta_F}[u]_\eta\right).
\]
Consequently
\[
 \sum_{j\ge0}\left\|\frac{F^{(j)}(u)}{j!}h^j\right\|_{h^\eta}
 \le C C_F\left(1+\frac{[u]_\eta}{\delta_F}\right)
       \sum_{j\ge0}(j+1)
          \left(\frac{C\|h\|_{h^\eta}}{\delta_F}\right)^j<\infty
\]
for $C\|h\|_{h^\eta}<\delta_F$. Hence the Taylor series converges
absolutely in $h^\eta$, and pointwise Taylor expansion gives
\[
 \sum_{j\ge0}\frac{F^{(j)}(u)}{j!}h^j=F(u+h).
\]
In \eqref{eq:interior-force} the
denominators are uniformly separated from zero on compact subintervals of
$(0,M)$. The formulas on overlapping charts agree for real displacements and
hence, by analytic continuation, on the complex ball. Thus $\mathcal G$ is
bounded and holomorphic on a complex $E$-ball of some radius $r_1>0$.

Let $M_0$ be a bound for $\mathcal G$ on this ball and write
$N_\ell[q^\ell]=N_\ell[q,\ldots,q]$. Since $\mathcal G(0)=0$ and $D\mathcal
G(0)=H$, Cauchy's formula and the complex polarization identity give, with
$N_\ell=\frac{D^\ell\mathcal G(0)}{\ell!}$,
\[
 \sup_{\|q\|_E\le1}\|N_\ell[q^\ell]\|_Y\le M_0r_1^{-\ell},
 \qquad
 \|N_\ell\|\le\frac{\ell^\ell}{\ell!}M_0r_1^{-\ell}
                 \le M_0\left(\frac{e}{r_1}\right)^\ell.
\]
The first estimate gives uniform convergence of the diagonal series
on each ball of radius $r_0<r_1$. In the multilinear estimate we
take $K_0=M_0$ and $L_0=\frac{e}{r_1}$.
\end{proof}

We will also use the force near a fixed real $q\in E$ satisfying the
admissibility conditions preceding \eqref{strong-class}. In the center chart $A,B$
range over compact subsets of $(0,\infty)$, as do $R,\ell,\varrho$ in the
surface chart. Since $Z_0<Z_*$, the arguments of $F$ remain in its domain
under small complex perturbations. The same proof therefore gives a
holomorphic extension near $q$, with a radius that may depend on its $E$
norm.

\subsection{The symmetric form and the radial operator}\label{linear-form-domain}
We linearize at an admissible radius $R=r_*+q$ with $q\in E$,
taking real variations in $E$. For complex forms we conjugate
the second argument. With $C_Rf=2f/R+f_\mu/R_\mu$, the identity
$D\rho_R[f]=-\rho_R C_R f$ gives
\[
 D\mathfrak F[R]f
 =8\pi Rf\,\partial_\mu P(\rho_R)
 -4\pi R^2\partial_\mu\{\rho_RP'(\rho_R)C_Rf\}
 -\frac{2G\mu}{R^3}f.
\]
Put $H_R=D\mathfrak F[R]$ and
$W_R=\frac{2\mathfrak F[R]}R-\frac{4G\mu}{R^3}$.
Substituting $4\pi R^2\partial_\mu P=\mathfrak F[R]-\frac{G\mu}{R^2}$
in the first term and integrating by parts, we obtain
\begin{align}
 H_R f&=-4\pi R^2\partial_\mu
          \{\rho_RP'(\rho_R)C_Rf\}+W_Rf,\notag\\
 \mathfrak q_R[f,k]&:=\langle H_Rf,k\rangle
 =\int_0^M\{P'(\rho_R)C_Rf\,C_Rk+W_Rfk\}\,\mathrm{d}\mu.
 \label{complete-form}
\end{align}
Indeed, $4\pi\rho_R\partial_\mu(R^2k)=C_Rk$. For $f,k\in E$
the boundary term $4\pi R^2k\rho_RP'(\rho_R)C_Rf$ is $O(z^3)$
at the center and $O(y^d)$ at the surface. Here $C_Rf$ is bounded
since $f=O(z)$ and $f_y=O(y)$ in the respective charts.
At equilibrium $\mathfrak F[r_*]=0$, so that
$W_{r_*}=-\frac{4G\mu}{r_*^3}$. We put
$\mathfrak q_*=\mathfrak q_{r_*}$.

In the profile representation $f=\varsigma u$, the weight $w$
in \eqref{eq:V} equals $3Mz^4$ near the center and $dMy^{d-1}$
near the surface. Using $E,Y,V$ also for the spaces of profiles,
we write
\begin{equation}\label{eq:profile-operator}
 Au:=\frac{H(\varsigma u)}{\varsigma}
   =-\frac1w(wa u_s)_s+V_0u,\qquad
 a=\frac{P'(\rho_*)}{((r_*)_s)^2}.
\end{equation}
Indeed, substitute $C_{r_*}(\varsigma u)=\frac{\varsigma}{(r_*)_s}u_s+
(C_{r_*}\varsigma)u$ into \eqref{complete-form}. For real test profiles $u,k$
supported in the interior, set $c=C_{r_*}\varsigma$. The mixed terms in the
pressure form sum to
\[
 \int_0^1 M\vartheta'P'(\rho_*)\frac{\varsigma c}{(r_*)_s}
                 (uk)_s\,\mathrm{d}s .
\]
Thus the coefficient of $u_sk_s$ is $wa$, and integration by parts
in the mixed terms gives \eqref{eq:profile-operator} with
\[
 V_0=\frac{H\varsigma}{\varsigma}
 =\frac{P'(\rho_*)c^2}{\varsigma^2}-\frac{4G\mu}{r_*^3}
 -\frac1w\partial_s\left(M\vartheta'P'(\rho_*)
               \frac{\varsigma c}{(r_*)_s}\right).
\]
The individual terms may be singular at the center. We show that $a$ is
uniformly positive, with $a\in C^4$ and $V_0\in C^3$ up to both endpoints.

At the center, $a=a_c(A_c,B_c)$. To compute $V_0$, replace $A_c$ by
$A_c+\epsilon$ in \eqref{eq:center-force}. Then $B_c$ changes by
$\epsilon$ as well. Since
$a(D_5A_c+\frac{2(A_c')^2}{A_c})=\frac{GM}{A_c^2}$, we find
\[
 V_0=2a\left(\frac{A_c'}{A_c}\right)^2
 -\frac{GM}{a A_c^2}(\partial_1+\partial_2)a_c(A_c,B_c)
 -\frac{2GM}{A_c^3}.
\]
At the surface put $p_0=\varrho_*^{\frac{2}{d-2}}
F(y\varrho_*^{\frac{1}{d-2}})$, so that $P'(\rho_*)=y^2p_0$.
In the pressure part of the form the two factors are
$\frac{2yu}{r_*}-\frac{u_y}{\ell_*}$ and
$\frac{2yk}{r_*}-\frac{k_y}{\ell_*}$, with weight $dMy^{d-1}p_0$.
Thus the coefficient of $(uk)_y$ relative to $dMy^{d-1}$ is
$-\frac{2yp_0}{r_*\ell_*}$, and
\begin{equation}\label{vacuum-principal}
 \begin{aligned}
 a&=\frac{p_0}{\ell_*^2},\\
 V_0&=\frac{4y^2p_0}{r_*^2}-\frac{4GM(1-y^d)}{r_*^3}
       +\frac{2dp_0}{r_*\ell_*}+2y\left(\frac{p_0}{r_*\ell_*}\right)'.
 \end{aligned}
\end{equation}
The formulas in the two charts and Lemma~\ref{lem:equilibrium} give $\inf
a>0$, $a\in C^4$ and $V_0\in C^3$.

\subsection{The resolvent in the energy and H\"older spaces}
The form on $\mathscr H$ determines the spectrum. To solve the
invariance equation we also need the resolvent to map the force
space $Y$ into $E$ uniformly in the spectral parameter.
\begin{proposition}\label{prop:linear-resolvent}
The linearized force $H:E\to Y$ is bounded.

\begin{enumerate}
\item On $\mathscr H$ it has a semibounded self-adjoint realization
with form domain $V$ and compact resolvent. Its operator domain satisfies
\begin{equation}\label{linear-domain-statement}
 E=\{f\in D(H)\cap Y:Hf\in Y\},\qquad
 \|f\|_E\sim\|f\|_Y+\|Hf\|_Y\quad(f\in E).
\end{equation}

\item The realization on $Y$ with domain $E$ has the same spectrum
as the one on $\mathscr H$. Every eigenfunction belongs to $E$.

\item Assume \eqref{eq:spectral}. Then $\Pi_\pm$ are bounded on
$Y,E,V$. For $R_+(\lambda)=(H_++\lambda)^{-1}$ and $\lambda\ge0$,
\begin{align}
 \|R_+(\lambda)f\|_E+(1+\lambda)\|R_+(\lambda)f\|_Y
 &\le C\|f\|_Y,&&f\in Y_+,\label{positive-YE}\\
 (1+\lambda)\|R_+(\lambda)f\|_E
 &\le C\|f\|_E,&&f\in E_+.\label{positive-EE}
\end{align}
The constant $C$ is independent of $\lambda$.
\end{enumerate}
\end{proposition}
\begin{proof}
\step{Step 1. Solvability for large shifts}
Let $\xi$ denote the distance from the endpoint under consideration,
so that $\xi=z$ at the center and $\xi=y$ at the surface. Then
$w=C\xi^{n-1}$ with $n=5$ and $n=d$, respectively. With primes
denoting differentiation in $\xi$, we have
\[
 Au=-a u''-\left(a'+\frac{n-1}{\xi}a\right)u'+V_0u.
\]
For $u'(0)=0$,
\[
 \frac{u'(\xi)}\xi=\int_0^1 u''(\theta \xi)\,\mathrm{d}\theta,\qquad
 \left\|\frac{u'}{\xi}\right\|_{h^\eta}\le\|u''\|_{h^\eta}.
\]
The averaging operator preserves $h^\eta$ by smooth approximation.
Thus $A:E\to Y$ is bounded.

Consider $(A+\lambda)u=f$ for $f\in C^0([0,1])$ and $\lambda\ge
1+2\|V_0\|_{C^0}$. We first construct a $C^2$ solution. Put
$F_\lambda=(\lambda+V_0)u-f$. The flux $wa\partial_\xi u$ vanishes
at $\xi=0$ for a regular solution. Integrating from $\xi=0$ and using
$J_n$ from \eqref{eq:average}, we obtain
\begin{equation}\label{eq:flux}
 \frac{u'(\xi)}\xi=\frac{J_nF_\lambda(\xi)}{a(\xi)},\qquad
 u(\xi)=u(0)+\int_0^\xi\frac{s}{a(s)}J_nF_\lambda(s)\,\mathrm{d}s.
\end{equation}
For prescribed $u(0)$ the integral equation on $[0,h]$ has Lipschitz
constant at most
$\frac{h^2(\lambda+\|V_0\|_{C^0})}{2n\min a}$ in $C^0$.
Choose $h$ so that this constant is less than $\frac{1}{2}$. The
fixed point satisfies $u'(0)=0$ and
\begin{equation}\label{eq:second-flux}
 u''=\frac{F_\lambda}{a}
       -\left(n-1+\frac{\xi a'}a\right)\frac{u'}\xi,\qquad
 u''(0)=\frac{F_\lambda(0)}{na(0)}.
\end{equation}
In particular, $u$ is $C^2$ up to the endpoint.

Continue each solution to $s_0=\frac12$ by the interior equation.
For $i=0,1$ let $u_i$ solve the inhomogeneous equation with value
zero at $i$, and let $v_i$ solve the homogeneous equation with value
one there. To match $u_0+c_0v_0$ to $u_1+c_1v_1$ we solve
\[
 \begin{pmatrix}v_0&-v_1\\ \partial_s v_0&-\partial_s v_1\end{pmatrix}_{s_0}
 \binom{c_0}{c_1}
 =\binom{u_1-u_0}{\partial_s(u_1-u_0)}_{s_0}.
\]
For a solution of this matching problem, choose $s_*$ and $\theta$ so that
$U=\operatorname{Re}(e^{i\theta}u)$ attains $\|u\|_{C^0}$ at $s_*$. At this
point $U_s=0$ and $U_{ss}\le0$. The Neumann condition ensures both assertions
even at an endpoint. Consequently
\[
 \|f\|_{C^0}\ge(\lambda+V_0(s_*))U(s_*)-\kappa a(s_*)U_{ss}(s_*)
 \ge \tfrac{\lambda}{2}\|u\|_{C^0},
\]
where $\kappa=1$ in the interior and $\kappa=n$ at an endpoint by
\eqref{eq:second-flux}. For $f=0$ this forces $u=0$, hence $c_0=c_1=0$. The
matching matrix is therefore invertible. We have proved existence, uniqueness
and the bound
\begin{equation}\label{eq:sup-res}
 \lambda\|u\|_{C^0}\le2\|f\|_{C^0}.
\end{equation}

\step{Step 2. An estimate uniform in the shift}
To bound $\lambda[u]_\eta$, we first take $f\in C^1([0,1])$.
Write $Au=-au_{ss}-bu_s+V_0u$, where
$b=a_s+a\frac{w_s}{w}$. At either endpoint, with $\xi$ the distance
to that endpoint,
\[
 b_s=a_{\xi\xi}+(n-1)\left(\frac{a_\xi}\xi-\frac{a}{\xi^2}\right).
\]
In these coordinates $a(\xi)=a(0)+a_\xi(0)\xi+O(\xi^2)$, so
\[
 b_s=-(n-1)\frac{a(0)}{\xi^2}+O(1).
\]
In particular, the $\xi^{-1}$ terms cancel even if $a_\xi(0)\ne0$.
Hence $\sup_{(0,1)} b_s<\infty$. Fix $\Lambda$ so large that
$\lambda+V_0-b_s\ge\frac{\lambda}{2}$ and \eqref{eq:sup-res}
holds for $\lambda\ge\Lambda$. The derivative $z=u_s$ solves
\[
 -az_{ss}-(a_s+b)z_s+(\lambda+V_0-b_s)z=f_s-(V_0)_su,
 \qquad z(0)=z(1)=0.
\]
If $z\not\equiv0$, its modulus attains its maximum in the interior.
The maximum principle and \eqref{eq:sup-res} give
\[
 \lambda\|u_s\|_{C^0}
 \le 2\bigl(\|f_s\|_{C^0}+\|(V_0)_s\|_{C^0}\|u\|_{C^0}\bigr)
 \le C\|f\|_{C^1}.
\]
For $f\in C^\eta$ extend $f$ by constants past the two endpoints
and average over an interval of length $h\in(0,1]$,
\[
 f_h(s)=\frac1h\int_s^{s+h}f(\tau)\,\mathrm{d}\tau,\qquad
 \|f-f_h\|_{C^0}\le h^\eta[f]_\eta,\qquad
 \|(f_h)_s\|_{C^0}\le h^{\eta-1}[f]_\eta.
\]
Let $u_h$ be the solution with source $f_h$. For $|s-s'|=h$,
\[
 \begin{aligned}
 \lambda|u(s)-u(s')|
 &\le2\lambda\|u-u_h\|_{C^0}+h\lambda\|(u_h)_s\|_{C^0}\\
 &\le4h^\eta[f]_\eta+Ch\bigl(\|f\|_{C^0}+h^{\eta-1}[f]_\eta\bigr)
 \le C h^\eta\|f\|_{C^\eta}.
 \end{aligned}
\]
It follows that $\lambda\|u\|_{C^\eta}+\|F_\lambda\|_{C^\eta}
\le C\|f\|_{C^\eta}$.

Since $[J_n F]_\eta\le\frac{1}{n+\eta}[F]_\eta$, the flux identities
\eqref{eq:flux}--\eqref{eq:second-flux} now give
\[
 \left\|\frac{u'}\xi\right\|_{C^\eta}+\|u''\|_{C^\eta}
 \le C\|F_\lambda\|_{C^\eta}
\]
in fixed neighborhoods of the endpoints, independently of the length of the
interval used to construct the solution. In the interior we use
\[
 u_s(s)=\frac{1}{w(s)a(s)}
       \int_0^s w(\tau)F_\lambda(\tau)\,\mathrm{d}\tau,
 \qquad u_{ss}=\frac{F_\lambda-bu_s}{a}.
\]
These formulas give the same bound for $u_s,u_{ss}$ on each
fixed compact subinterval of $(0,1)$. If $f\in h^\eta$, then
$F_\lambda\in h^\eta$ since $u\in C^2$. The flux formulas imply
$u_{ss}\in h^\eta$ in all three charts. To recover $u$ in
$h^{2,\eta}$, take smooth $g_j\to u_{ss}$ in $C^\eta$ and set
\[
 u_j(s)=u(0)+s u_s(0)+\int_0^s(s-t)g_j(t)\,\mathrm{d}t.
\]
Then $\|u_j-u\|_{C^{2,\eta}}\lesssim\|g_j-u_{ss}\|_{C^\eta}\to0$.
Together with the endpoint conditions this proves
\begin{equation}\label{large-low-inverse}
 \|(A+\lambda)^{-1}\|_{Y\to E}
 +\lambda\|(A+\lambda)^{-1}\|_{Y\to Y}\le C,\qquad \lambda\ge\Lambda.
\end{equation}

To see that $E$ is dense in $Y$, approximate a given profile in $Y$ by a
smooth function $u$. In each endpoint chart subtract
$\partial_\xi u(0)\,\xi\chi(\xi/\delta)$, where $\chi$ is smooth,
compactly supported and equal to one near zero. The correction has
$h^\eta$ norm at most $C|\partial_\xi u(0)|\delta^{1-\eta}$ and makes
the derivative vanish at that endpoint.
For a fixed $\lambda\ge\Lambda$, \eqref{large-low-inverse} and boundedness of
$A:E\to Y$ yield
\begin{equation}\label{low-graph}
 \|u\|_E\sim\|u\|_Y+\|Au\|_Y.
\end{equation}
Thus $A$ is closed on $Y$ with domain $E$ and has compact resolvent
since $E\Subset Y$.

\step{Step 3. The form domain and compactness}
Let $u\in H^1_{\rm loc}(0,1)$ have finite norm in \eqref{eq:V}.
At either endpoint set $v=\chi u$, with $\chi=1$ on $[0,\ell]$,
$\chi=0$ near $2\ell$ and $|\chi'|\le C/\ell$. For
$I_\varepsilon=\int_\varepsilon^{2\ell}\xi^{n-3}|v|^2\,\mathrm{d}\xi$,
integration by parts gives
\[
 \begin{aligned}
 (n-2)I_\varepsilon
 &=-\varepsilon^{n-2}|v(\varepsilon)|^2
   -2\operatorname{Re}\int_\varepsilon^{2\ell}
                          \xi^{n-2}\overline v v'\,\mathrm{d}\xi\\
 &\le2 I_\varepsilon^{1/2}
   \left(\int_0^{2\ell}\xi^{n-1}|v'|^2\,\mathrm{d}\xi\right)^{1/2}.
 \end{aligned}
\]
The boundary term is nonpositive and may be discarded without taking a trace
at zero. Since $n>2$, monotone convergence yields, for $0<\delta<\ell$,
\begin{equation}\label{eq:profile-hardy}
 \begin{aligned}
 \int_0^\ell \xi^{n-3}|u|^2\,\mathrm{d}\xi
 &\le\frac{4}{(n-2)^2}\int_0^{2\ell}\xi^{n-1}|(\chi u)'|^2\,\mathrm{d}\xi
 \le C_\ell\|u\|_V^2,\\
 \int_0^\delta \xi^{n-1}|u|^2\,\mathrm{d}\xi
 &\le\delta^2\int_0^\delta \xi^{n-3}|u|^2\,\mathrm{d}\xi
 \le C_\ell\delta^2\|u\|_V^2.
 \end{aligned}
\end{equation}
Here $\|u\|_V$ denotes the integral norm before taking the completion.
Choose $\chi_\delta=0$ on $[0,\delta]$, $\chi_\delta=1$ for
$\xi\ge2\delta$ and $|\chi_\delta'|\le C/\delta$. Then
\[
 \|(1-\chi_\delta)u\|_V^2
 \lesssim\int_0^{2\delta}\xi^{n-1}(|u|^2+|u'|^2)\,\mathrm{d}\xi
          +\int_\delta^{2\delta} \xi^{n-3}|u|^2\,\mathrm{d}\xi
 \longrightarrow0 .
\]
Cutting off near both endpoints and mollifying in the interior gives $u\in
V$. Conversely, every Cauchy sequence in \eqref{eq:V} converges in $H^1$ on
compact subintervals. The limit of its derivatives in $L^2(w\,\mathrm{d}s)$
is therefore the distributional derivative of the limit.

Given a bounded sequence in $V$, Rellich's theorem and a diagonal argument
yield a subsequence $u_j$ converging in $L^2$ on every compact subinterval.
By \eqref{eq:profile-hardy},
\[
 \limsup_{j,k\to\infty}\|u_j-u_k\|_{\mathscr H}^2
 \le C\delta^2\sup_j\|u_j\|_V^2\qquad(0<\delta<\ell).
\]
Letting $\delta\downarrow0$ proves $V\Subset\mathscr H$.
On the interior core,
\[
 \mathfrak q_*[\varsigma u,\varsigma u]
 =\int_0^1w(a|u_s|^2+V_0|u|^2)\,\mathrm{d}s.
\]
Since $\min a>0$ and $V_0$ is bounded, adding $\Lambda\|\varsigma
u\|_{\mathscr H}^2$ gives a form equivalent to the squared norm in
\eqref{eq:V}. The closed form on $V$ thus defines a semibounded self-adjoint
operator $H$ with compact resolvent. For a profile in $E$, $wa u_\xi=O(\xi^n)$ at
either endpoint and $Au\in Y$. Testing against compactly supported smooth
profiles and using density in $V$, we find that $E\subset D(H)$ and that $H$
acts as $A$ on the corresponding profiles.

\step{Step 4. Identification of the two spectra}
For $\lambda_0\ge\Lambda$ the inverses of $A+\lambda_0$ and
$H+\lambda_0$ agree on $Y$ by uniqueness in $\mathscr H$.
If $u\in D(H)\cap Y$ and $Hu\in Y$, then
\[
 u=(H+\lambda_0)^{-1}(H+\lambda_0)u
   =(A+\lambda_0)^{-1}(H+\lambda_0)u\in E.
\]
Together with \eqref{low-graph} this proves
\eqref{linear-domain-statement}.
Now let $\lambda$ be a spectral parameter. The domain inclusion gives
$\ker(A-\lambda)\subset\ker(H-\lambda)$.
Conversely, if $H\phi=\lambda\phi$, $\phi\ne0$, and $A-\lambda$
were invertible, then for every $f\in Y$,
\[
 u=(A-\lambda)^{-1}f\in D(H),\qquad
 \langle f,\phi\rangle
 =\langle(H-\lambda)u,\phi\rangle
 =\langle u,(H-\lambda)\phi\rangle=0.
\]
This contradicts the density of $Y$ in $\mathscr H$. Both operators have
compact resolvent, so their spectra consist entirely of eigenvalues and hence
coincide. For $\zeta$ outside this common spectrum the same uniqueness
argument gives $(\zeta-A)^{-1}=(\zeta-H)^{-1}|_Y$. For a positively oriented
circle $\Gamma_\lambda$ isolating $\lambda$,
\[
 P_\lambda^H f
 =\frac1{2\pi i}\int_{\Gamma_\lambda}(\zeta-A)^{-1}f\,\mathrm{d}\zeta
 =P_\lambda^A f\in E,\qquad f\in Y .
\]
Indeed, \eqref{low-graph} and
$A(\zeta-A)^{-1}=\zeta(\zeta-A)^{-1}-I$ bound the integrand in
$E$ on the circle. Since $P_\lambda^H Y$ is finite dimensional,
\[
 \ker(H-\lambda)=P_\lambda^H\mathscr H
 =\overline{P_\lambda^H Y}^{\,\mathscr H}=P_\lambda^H Y\subset E.
\]
Moreover, $\ker((A-\lambda)^2)\subset\ker((H-\lambda)^2)
=\ker(H-\lambda)=\ker(A-\lambda)$.

\step{Step 5. The positive spectral subspace}
The projection $\Pi_-f=\sum_j\langle f,\phi_j\rangle\phi_j$
is bounded on $Y,E,V$. Under \eqref{eq:spectral},
$H_+\ge\lambda_+ I$ on $\Pi_+\mathscr H$ for some $\lambda_+>0$.
Since the negative eigenfunctions are in $E$ and the associated
projections commute with the resolvent, the restriction to $Y_+$
has precisely the positive spectrum. For $\lambda,\mu\in[0,\Lambda]$
with $|\lambda-\mu|\|R_+(\mu)\|_{Y_+\to Y_+}\le\frac12$,
\[
 R_+(\lambda)=R_+(\mu)\sum_{j\ge0}((\mu-\lambda)R_+(\mu))^j,\qquad
 \|R_+(\lambda)\|_{Y_+\to Y_+}\le2\|R_+(\mu)\|_{Y_+\to Y_+}.
\]
A finite cover gives a uniform bound on $[0,\Lambda]$.
Using $H_+R_+(\lambda)=I-\lambda R_+(\lambda)$ in \eqref{low-graph}
gives the bound into $E_+$. Together with \eqref{large-low-inverse}
this proves \eqref{positive-YE}.
For $f\in E_+$, $H_+f\in Y_+$ and
$H_+(H_++\lambda)^{-1}f=(H_++\lambda)^{-1}H_+f$. Thus
\[
 \|(H_++\lambda)^{-1}f\|_E
 \le C\bigl(\|(H_++\lambda)^{-1}f\|_Y
      +\|(H_++\lambda)^{-1}H_+f\|_Y\bigr)
 \le\frac{C}{1+\lambda}\|f\|_E.
\]
This proves \eqref{positive-EE}.
\end{proof}

\begin{lemma}\label{lem:trace}
For every eigenfunction $\phi=\varsigma u\ne0$ of $H$, both $u(0)$
and $u(1)=\phi(M)$ are nonzero. Every eigenvalue is simple.
\end{lemma}
\begin{proof}
Let $H\phi=\lambda\phi$. By Proposition~\ref{prop:linear-resolvent}, $\phi\in
E$. In the local distance $\xi$ from either endpoint, \eqref{eq:profile-operator} gives $(wa
u')'=(V_0-\lambda)wu$, where $w=C \xi^{n-1}$ with $n=5$ at the center and $n=d$
at the surface. Since $u'=O(\xi)$, integration from $0$ yields
\[
 |u'(\xi)|\le\frac{\|V_0-\lambda\|_{C^0}}{n\min a}
                  \xi\sup_{[0,\xi]}|u|,\qquad
 \sup_{[0,\xi]}|u|\le |u(0)|+
 \frac{\|V_0-\lambda\|_{C^0}}{2n\min a}\xi^2\sup_{[0,\xi]}|u|.
\]
Choose $\xi>0$ so that the last coefficient is less than $\frac12$. If $u(0)=0$
in this coordinate, the estimate forces $u=0$ on $[0,\xi]$. Uniqueness for the
interior equation then gives $u\equiv0$. Evaluation at either endpoint is
therefore injective on the eigenspace. Thus each eigenspace is
one-dimensional, and self-adjointness gives simplicity.
\end{proof}

\subsection{Variations of the potential energy}\label{sec:form-dep}
Write $V^*$ for the dual of $V$ and set
\[
 \mathcal P(q)=\mathscr E(r_*+q,0),\qquad
 \mathcal S f=\left(\frac f{r_*},\frac{f_\mu}{(r_*)_\mu}\right),
 \qquad c_*^2=P'(\rho_*).
\]
For any admissible radius $R=r_*+q$ with $q\in E$ we have
\begin{equation}\label{eq:first-variation}
 D\mathcal P(q)[k]
 =\int_0^M\left(-P(\rho_R)\partial_\mu(4\pi R^2k)
           +\frac{G\mu k}{R^2}\right)\mathrm{d}\mu
 =\langle\mathcal G(q),k\rangle,\qquad k\in E .
\end{equation}
Indeed, $D(\rho_R^{-1})[k]=\partial_\mu(4\pi R^2k)$. On a small
$E$-neighborhood of $q$ the ratios $R/r_*,R_\mu/(r_*)_\mu$ stay
bounded above and away from zero. Thus $C_Rk$ is bounded by
$C\|k\|_E$ and $|De(\rho_R)[k]|=|P(\rho_R)C_Rk/\rho_R|
\lesssim \rho_R^{2/(d-2)}\|k\|_E$. Also $\mu/R^3$ is bounded.
These bounds justify differentiation under the integral. The boundary
term $4\pi R^2kP(\rho_R)$ is $O(z^3)$ at the center and $O(y^d)$ at
the surface, and $\mathcal G(q)\in Y\subset\mathscr H$.

By \eqref{complete-form} the Hessian equals $\mathfrak q_R$ on $E$.
The coefficient $W_R$ in that formula contains second derivatives of
$R$. To estimate the Hessian using only the deformation, we return
to the integrand of $\mathcal P$, which depends on $q$ through
$\mathcal S q$ alone.

\begin{lemma}\label{lem:forms}
There are $d_0>0$ and $\Lambda>0$ such that the following hold for
real $q\in E$ with $d_{\rm def}(q)\le d_0$. Put $R=r_*+q$.

\begin{enumerate}
\item The Hessian $D^2\mathcal P(q)=\mathfrak q_R$ extends to a
closed form on $V$, with
$\mathfrak q_R[f,f]+\Lambda\|f\|_{\mathscr H}^2\sim\|f\|_V^2$.
Its operator agrees with $D\mathcal G(q)$ on $E$.

\item The map $q\mapsto\mathfrak q_{r_*+q}$ is continuously
differentiable into $\mathcal L(V,V^*)$. For $h\in E$, $f,k\in V$,
\begin{equation}\label{eq:tube-forms}
 \begin{aligned}
 |D^3\mathcal P(q)[h,f,k]|&\le C d_{\rm def}(h)\|f\|_V\|k\|_V,\\
 |(\mathfrak q_R-\mathfrak q_*)[f,k]|
 &\le C d_{\rm def}(q)\|f\|_V\|k\|_V .
 \end{aligned}
\end{equation}
Here the third differential extends by continuity in its last two arguments.
\end{enumerate}
The constants are independent of $\|q\|_E$.
\end{lemma}

\begin{proof}
By Subsection~\ref{sec:equilibrium} we can choose $d_0>0$ so
small that $d_{\rm def}(q)\le2d_0$ implies
$R/r_*,R_\mu/(r_*)_\mu\in[1/2,2]$ and $\rho_R^{1/(d-2)}\le Z_0$.
For $f=\varsigma u$ we first claim
\begin{equation}\label{eq:weighted-strains}
 \left\|c_*\frac f{r_*}\right\|_{\mathscr H}
 +\left\|c_*\frac{f_\mu}{(r_*)_\mu}\right\|_{\mathscr H}
 \lesssim \|f\|_V .
\end{equation}
At the center, \eqref{center-low} and \eqref{eq:profile-hardy}
with $n=5$ give
\[
 \int_0^\ell z^2\left(\left|\frac u{A_c}\right|^2
                +\left|\frac{u+zu_z}{B_c}\right|^2\right)\,\mathrm{d}z
 \lesssim\int_0^\ell(z^2|u|^2+z^4|u_z|^2)\,\mathrm{d}z
 \lesssim\|f\|_V^2 .
\]
At the surface $c_*^2=y^2p_0$, $(r_*)_y=-y\ell_*$, so that
\[
 \int_0^\ell y^{d-1}p_0
 \left(\left|\frac{yu}{r_*}\right|^2+
       \left|\frac{u_y}{\ell_*}\right|^2\right)\,\mathrm{d}y
 \lesssim\|f\|_V^2 .
\]
Between these charts $r_*,(r_*)_s,\varsigma$ are bounded away
from zero, so $|\mathcal S f|\lesssim |u|+|u_s|$. Integration
against $\mathrm{d}\mu\sim w\,\mathrm{d}s$ there completes
\eqref{eq:weighted-strains}.

\step{Differentiation of the integrand}
Set $A=R/r_*$, $B=R_\mu/(r_*)_\mu$ and $J=A^2B$. We have
$1/2\le A,B\le 2$ and $\rho_R=\rho_*/J$. For fixed $\mu$ and
$g(J)=e(\rho_*/J)$, writing $\rho=\rho_*/J$ gives
\[
 g'=-\frac{P(\rho)}{\rho_*},\qquad
 g''=\frac{P'(\rho)}{J^2},\qquad
 g'''=-\frac{2P'(\rho)+\rho P''(\rho)}{J^3}.
\]
Each derivative is bounded by $Cc_*^2$. Indeed, with
$\zeta=\rho^{1/(d-2)}$, \eqref{intro-pressure} gives
\[
 P(\rho)\lesssim \rho P'(\rho),\qquad
 P'(\rho)\sim c_*^2,\qquad
 (d-2)\rho P''(\rho)=P'(\rho)
       \left(2+\zeta F'(\zeta)/F(\zeta)\right).
\]
The ratios $g^{(i)}(J)/c_*^2$ for $1\le i\le3$ extend continuously
to vacuum as functions of $(\rho_*^{1/(d-2)},J)$. For $i=1$ this follows from
$P(\rho)=\rho^{d/(d-2)}\Pi_d(\zeta,1)$ by
\eqref{normalized-pressure}. Since $J$ is a polynomial in $A,B$,
for $f_i\in E$ we obtain
\[
 \left|D^j\big(e(\rho_R)\big)[f_1,\ldots,f_j]\right|
 \lesssim c_*^2\prod_{i=1}^j|\mathcal S f_i|,\qquad 1\le j\le3 .
\]
The first three variations of $-G\mu/R$ are
\[
 \frac{G\mu f}{R^2},\qquad -\frac{2G\mu fk}{R^3},\qquad
 \frac{6G\mu hfk}{R^4}.
\]
Here $\mu/R^3$ is bounded and $|h/R|\le 2d_{\rm def}(h)$.

These estimates justify differentiation under the integral. In the third
variation we use $\|\mathcal S h\|_\infty\le d_{\rm def}(h)$ and apply
Cauchy--Schwarz to $c_*\mathcal S f$ and $c_*\mathcal S k$. Together with
\eqref{eq:weighted-strains} this proves the first bound in
\eqref{eq:tube-forms} on $E$ and gives the extension by density. Uniform
continuity on the compact range of $(A,B)$ gives continuous dependence of the
normalized coefficients on $(A,B)$ in $L^\infty$. Thus the Hessian is $C^1$
as a form on $V$, with differential $D^3\mathcal P(q)[h,\cdot,\cdot]$.

\step{Closedness of the form}
Integrating the third variation along the segment between two
radii and differentiating the Hessian along a $C^1$ path in $E$
give, respectively,
\begin{equation}\label{form-difference-derivative}
 \begin{aligned}
 \|\mathfrak q_{R_1}-\mathfrak q_{R_2}\|_{\mathcal L(V,V^*)}
       &\le C d_{\rm def}(R_1-R_2),\\
 \|\partial_t\mathfrak q_{R(t)}\|_{\mathcal L(V,V^*)}
       &\le C d_{\rm def}(R_t).
 \end{aligned}
\end{equation}
Taking $R_2=r_*$ gives the second estimate in \eqref{eq:tube-forms}.
By Proposition~\ref{prop:linear-resolvent} choose $\Lambda$ so that
$c_1\|f\|_V^2\le\mathfrak q_*[f,f]+\Lambda\|f\|_{\mathscr H}^2
\le C_1\|f\|_V^2$. For $Cd_0\le c_1/2$ the same inequalities hold
for $\mathfrak q_R$ with constants $c_1/2$ and $C_1+c_1/2$.
Since $V$ is complete, the form is closed. For $f\in E$ the identity
$\mathfrak q_R[f,k]=\langle D\mathcal G(q)f,k\rangle$ extends from $k\in E$
to $k\in V$ by density, which identifies the associated operator on $E$.
\end{proof}

\section{Construction of the analytic unstable manifold}\label{sec:graph}
Throughout Sections~\ref{sec:graph}--\ref{sec:energy-characterization}
we impose the hypotheses of Theorem~\ref{thm:unstable},
except that Lemma~\ref{lem:deformation-energy} is independent of
\eqref{eq:spectral}.

We complexify $E,Y$, extend $\Phi^*$ by complex linearity and set
$\Gamma=-\tfrac12 S^{-1}\Phi^*$. We denote the constants in
\eqref{positive-YE} and \eqref{positive-EE} by $C_Y$ and $C_E$,
respectively.

\subsection{The invariance equations in unstable coordinates}
For a solution of $q_t=v$, $v_t=-Hq-\mathcal N(q)$, the relation
$H\Phi=-\Phi S^2$ gives
\[
 \frac{\mathrm{d}}{\mathrm{d}t}\Phi^*q=\Phi^*v,\qquad
 \frac{\mathrm{d}}{\mathrm{d}t}\Phi^*v=S^2\Phi^*q-\Phi^*\mathcal N(q).
\]
Thus the coordinates in \eqref{modal-coordinates} satisfy
\begin{equation}\label{eq:modal-ode}
 p_u'=Sp_u+\Gamma\mathcal N(q),\qquad
 p_s'=-Sp_s-\Gamma\mathcal N(q).
\end{equation}
Let $K(a)=(Q(a),\mathcal V(a))$ parameterize the invariant graph
we seek. Prescribing $a'=Sa$ would give
$(Sa)\cdot\partial_a(p_uK)-S(p_uK)=\Gamma\mathcal N(Q)$.
Writing $[a^\alpha]$ for coefficient extraction and
$\omega_\alpha=\sum_i\alpha_i\sigma_i$, we would need
\[
 [a^\alpha](\Gamma\mathcal N(Q))_j
  =(\omega_\alpha-\sigma_j)[a^\alpha](p_uK)_j ,
\]
a compatibility condition at every resonance $\omega_\alpha=\sigma_j$,
$|\alpha|\ge2$.

We use the growing amplitudes $a=p_uK(a)$ as coordinates and solve
for $p=p_sK$ and $Z=\Pi_+Q$, both vanishing to second order.
Writing $a'=\mathfrak r(a)$ and
$D_{\mathfrak r}=\mathfrak r\cdot\partial_a$, we obtain from
\eqref{modal-coordinates}, \eqref{eq:modal-ode} and $q_t=v$
\begin{equation}\label{split}
 \begin{aligned}
 Q(a)&=\Phi(a+p(a))+Z(a),&
 g(a)&=\Gamma\mathcal N(Q(a)),\\
 \mathfrak r(a)&=Sa+g(a),&
 \mathcal V(a)&=\Phi S(a-p(a))+D_{\mathfrak r}Z(a).
 \end{aligned}
\end{equation}
Conversely, $\Phi^*Z=\Phi^*D_{\mathfrak r}Z=0$ gives
$p_uK=(a+p+a-p)/2=a$ and $p_sK=p$. The invariance equations
\begin{equation}\label{invariance}
 D_{\mathfrak r}Q=\mathcal V\quad\text{in }E,\qquad
 D_{\mathfrak r}\mathcal V=-\mathcal G(Q)\quad\text{in }Y
\end{equation}
are equivalent to
\begin{equation}\label{exact-equations}
 \begin{aligned}
 D_{\mathfrak r}p+Sp&=-g,\\
 D_{\mathfrak r}^2Z+H_+Z&=-\Pi_+\mathcal N(Q).
 \end{aligned}
\end{equation}
On the negative spectral subspace the first invariance equation reads
$Sa+g+D_{\mathfrak r}p=S(a-p)$. The second then follows from
\[
 D_{\mathfrak r}\{S(a-p)\}=S^2(a+p)+2Sg,
 \qquad 2\Phi Sg=-\Pi_-\mathcal N(Q).
\]
On the positive spectral subspace the two equations read
\[
 \Pi_+D_{\mathfrak r}Q=D_{\mathfrak r}Z=\Pi_+\mathcal V,
 \qquad
 \Pi_+D_{\mathfrak r}\mathcal V
       =D_{\mathfrak r}^2Z=-H_+Z-\Pi_+\mathcal N(Q).
\]

Write $L=(Sa)\cdot\partial_a$ and $T_g=g\cdot\partial_a$. Since
\[
 D_{\mathfrak r}=L+T_g,\qquad
 D_{\mathfrak r}^2=L^2+LT_g+T_gL+T_g^2,
\]
equation \eqref{exact-equations} becomes
\begin{align}
 (L+S)p&=-g-T_gp,\label{homological}\\
 (H_++L^2)Z&=-\Pi_+\mathcal N(Q)
                    -(LT_g+T_gL+T_g^2)Z.\notag
\end{align}
The transport terms are
\begin{align*}
 LT_gZ&=D^2Z[Sa,g]+DZ[Dg(Sa)],\\
 T_gLZ&=D^2Z[g,Sa]+DZ[Sg],\\
 T_g^2Z&=D^2Z[g,g]+DZ[Dg\,g].
\end{align*}
For $n=|\alpha|\ge2$, the inverses in \eqref{homological}
satisfy
\begin{equation}\label{degree-inverses}
 \begin{aligned}
 (\omega_\alpha+\sigma_j)^{-1}&\le\frac1{\sigma_{\min}(n+1)},\\
 \|R_+(\omega_\alpha^2)\|_{Y_+\to E_+}&\le C_Y,\\
 \|R_+(\omega_\alpha^2)\|_{E_+\to E_+}
       &\le\frac{C_E}{\sigma_{\min}^2n^2}.
 \end{aligned}
\end{equation}

\subsection{Estimates for the differentiated series}
In \eqref{homological} a parameter derivative costs a factor of the
degree. By \eqref{degree-inverses} the transport terms composed with
the inverses can be estimated at the original radius. We pass to a
smaller polydisc to differentiate the resulting graph.

In this section $\rho>0$ denotes the radius of the polydisc. For a complex
Banach space $\mathcal B$ let
\[
 \mathcal A_\rho(\mathcal B)=\left\{f(a)=\sum_\alpha a^\alpha f_\alpha:
       \|f\|_{\rho,\mathcal B}=\sum_\alpha\rho^{|\alpha|}\|f_\alpha\|_{\mathcal B}
                   <\infty\right\}.
\]
For coefficients $v\in\C^m$ we use the norm $|v|_1=\sum_j|v_j|$. Absolute
convergence on the closed polydisc $\max_i |a_i|\le\rho$ follows from
$|a^\alpha|\le\rho^{|\alpha|}$. When $\mathcal B=\mathbb C^m$, abbreviate
$\|f\|_\rho=\|f\|_{\rho,\mathbb C^m}$. Write $\mathcal A_\rho^{\ge2}$ for the
closed subspace with no constant or linear terms.
For $f\in\mathcal A_\rho^{\ge2}(\C^m)$ and
$h\in\mathcal A_\rho^{\ge2}(Y_+)$ set
\[
 (\mathfrak B f)_{\alpha,j}=\frac{f_{\alpha,j}}{\omega_\alpha+\sigma_j},
 \qquad (\mathfrak R h)_\alpha=R_+(\omega_\alpha^2)h_\alpha
 \quad (|\alpha|\ge2).
\]
Then \eqref{positive-YE} and $\omega_\alpha\ge2\sigma_{\min}$ give
\[
 \|\mathfrak B f\|_\rho\le\frac{\|f\|_\rho}{3\sigma_{\min}},\qquad
 \|\mathfrak R h\|_{\rho,E}\le C_Y\|h\|_{\rho,Y}.
\]
The transport terms already take values in $E_+$. For these terms
we use the factor $|\alpha|^{-2}$ from \eqref{positive-EE} to
compensate for two parameter derivatives.

On polynomials without constant or linear terms define
\[
 \begin{aligned}
 \mathcal T_p(p,g)&=\mathfrak B T_gp,\\
 \mathcal T_1(Z,g)&=\mathfrak R(LT_g+T_gL)Z,\\
 \mathcal T_2(Z,g,h)&=\mathfrak R T_gT_hZ .
 \end{aligned}
\]

\begin{lemma}\label{lem:transport}
The three maps extend continuously to $p,g,h\in\mathcal A_\rho^{\ge2}(\C^m)$
and $Z\in\mathcal A_\rho^{\ge2}(E_+)$. Each takes values in the space of its
first argument. Moreover,
\begin{equation}\label{transport-bounds}
 \begin{aligned}
 \|\mathcal T_p(p,g)\|_\rho
 &\le\frac{1}{\sigma_{\min}\rho}\|p\|_\rho\|g\|_\rho,\\
 \|\mathcal T_1(Z,g)\|_{\rho,E}
 &\le\frac{2\sigma_{\max}C_E}{\sigma_{\min}^2\rho}
                           \|Z\|_{\rho,E}\|g\|_\rho,\\
 \|\mathcal T_2(Z,g,h)\|_{\rho,E}
 &\le\frac{C_E}{\sigma_{\min}^2\rho^2}
                           \|Z\|_{\rho,E}\|g\|_\rho\|h\|_\rho .
 \end{aligned}
\end{equation}
\end{lemma}
\begin{proof}
Let $e_\ell$ be the $\ell$th coordinate vector. In the expansion
\[
 T_gf=\sum_{\alpha,\beta,\ell}
 \alpha_\ell f_\alpha g_{\beta,\ell}a^{\alpha+\beta-e_\ell}
\]
we sum only over $\alpha_\ell>0$. Put $i=|\alpha|$, $j=|\beta|$ and
$n=i+j-1$. We have $i\le n$ and $\rho^n=\rho^{-1}\rho^i\rho^j$. In
$LT_g+T_gL$ the coefficient of this monomial is multiplied by
$\omega_{\alpha+\beta-e_\ell}+\omega_\alpha\le2\sigma_{\max}n$. The first and
third inequalities in \eqref{degree-inverses} now give
\[
 \begin{aligned}
 \|\mathfrak BT_gp\|_\rho
 &\le\sum_{\alpha,\beta}\rho^{i+j-1}
       \frac{i}{\sigma_{\min}(i+j)}|p_\alpha|_1|g_\beta|_1
 \le\frac{\|p\|_\rho\|g\|_\rho}{\sigma_{\min}\rho},\\
 \|\mathfrak R(LT_g+T_gL)Z\|_{\rho,E}
 &\le\sum_{\alpha,\beta}\rho^{i+j-1}
       \frac{2\sigma_{\max}C_Eni}{\sigma_{\min}^2n^2}\|Z_\alpha\|_E|g_\beta|_1
 \le\frac{2\sigma_{\max}C_E}{\sigma_{\min}^2\rho}\|Z\|_{\rho,E}\|g\|_\rho.
 \end{aligned}
\]
In $T_gT_hZ$ the outer derivative may fall on $h$. With $\delta_{k\ell}$
the Kronecker delta, each nonzero summand has the form
\[
 \alpha_k(\alpha_\ell+\beta_\ell-\delta_{k\ell})
 Z_\alpha h_{\beta,k}g_{\gamma,\ell}
       a^{\alpha+\beta+\gamma-e_k-e_\ell}.
\]
Here $\alpha_k\ge1$ and $\alpha_\ell+\beta_\ell-\delta_{k\ell}\ge1$.
The term containing $\beta_\ell$ comes from differentiating $h$.
Summing over the two coordinate indices gives
\[
 \sum_{k,\ell}\alpha_k(\alpha_\ell+\beta_\ell-\delta_{k\ell})
       |h_{\beta,k}g_{\gamma,\ell}|
 \le i(i+j-1)|h_\beta|_1|g_\gamma|_1
 \le n^2|h_\beta|_1|g_\gamma|_1,
 \quad n=i+j+|\gamma|-2.
\]
Hence
\[
 \|\mathfrak RT_gT_hZ\|_{\rho,E}
 \le\sum_{\alpha,\beta,\gamma}\rho^{i+j+|\gamma|-2}
       \frac{C_Ei(i+j-1)}{\sigma_{\min}^2n^2}
       \|Z_\alpha\|_E|h_\beta|_1|g_\gamma|_1
 \le\frac{C_E}{\sigma_{\min}^2\rho^2}
       \|Z\|_{\rho,E}\|h\|_\rho\|g\|_\rho.
\]
For $f\in\mathcal A_\rho(\mathcal B)$,
\[
 \left\|f-\sum_{|\alpha|\le N}f_\alpha a^\alpha\right\|_{\rho,\mathcal B}
 =\sum_{|\alpha|>N}\rho^{|\alpha|}\|f_\alpha\|_{\mathcal B}\longrightarrow0,
 \qquad
 \|f_\alpha\|_{\mathcal B}\le\rho^{-|\alpha|}\|f\|_{\rho,\mathcal B}.
\]
Polynomials are dense in these spaces, so the multilinear bounds give
continuous extensions. The last inequality identifies the Taylor coefficients
of each limit.
\end{proof}

\subsection{The fixed point and uniqueness of the analytic graph}
\begin{theorem}\label{thm:graph}
There exist $K_*,\rho_0>0$, depending only on the fixed data, such that the
following holds for $0<\rho\le\rho_0$.

\begin{enumerate}
\item The system \eqref{homological} has a unique solution in the ball
\begin{equation}\label{ball}
 \begin{gathered}
 (p,Z)\in\mathcal A_\rho^{\ge2}(\C^m)\times\mathcal A_\rho^{\ge2}(E_+),\\
 \|p\|_\rho+\|Z\|_{\rho,E}\le K_*\rho^2.
 \end{gathered}
\end{equation}

\item On every smaller polydisc, \eqref{split} defines holomorphic maps
$K=(Q,\mathcal V)$ into $E_{\C}\times E_{\C}$ and $\mathfrak r$ into $\C^m$.
Both maps are real for real $a$ and satisfy \eqref{invariance} with
\[
 K(0)=0,\qquad DK(0)a=(\Phi a,\Phi Sa),\qquad p_uK(a)=a .
\]

\item The normalization in \textup{(ii)} uniquely determines the germ of
$(K,\mathfrak r)$ at zero among analytic solutions of \eqref{invariance}.
\end{enumerate}
\end{theorem}
\begin{proof}
Estimating the parameter derivatives before applying the inverse
would shrink the polydisc at each iteration. We use the bounded
compositions in Lemma~\ref{lem:transport} to keep its radius fixed.

\step{Step 1. The contraction estimates}
Fix $r_c=\min\{\frac{r_0}2,\frac1{2L_0}\}$ and $C_N=\max\{1,6K_0L_0^2\}$,
with $r_0,K_0,L_0$ as in Lemma~\ref{lem:force}. We first derive from
\eqref{force-expansion} the bounds
\begin{align}
 \|\mathcal N(u)\|_{\rho,Y}&\le C_N\|u\|_{\rho,E}^2,
          \label{composition-majorants}\\
 \|\mathcal N(u)-\mathcal N(\widehat u)\|_{\rho,Y}
 &\le C_N(\|u\|_{\rho,E}+\|\widehat u\|_{\rho,E})
                       \|u-\widehat u\|_{\rho,E},\notag
\end{align}
for $\|u\|_{\rho,E},\|\widehat u\|_{\rho,E}\le r_c$. Indeed,
\[
 \begin{aligned}
 \|N_\ell[u_1,\ldots,u_\ell]\|_{\rho,Y}
 &\le K_0L_0^\ell\!
 \sum_{\alpha_1,\ldots,\alpha_\ell}\prod_{i=1}^\ell
       \rho^{|\alpha_i|}\|(u_i)_{\alpha_i}\|_E
 = K_0L_0^\ell\prod_i\|u_i\|_{\rho,E},\\
 N_\ell[u^\ell]-N_\ell[\widehat u^\ell]
     &=\sum_{i=1}^\ell
          N_\ell[\widehat u^{i-1},u-\widehat u,u^{\ell-i}].
 \end{aligned}
\]
Since $r=\max(\|u\|_{\rho,E},\|\widehat u\|_{\rho,E})$ satisfies
$L_0r\le1/2$, we can sum the two series using
$\sum_{\ell\ge2}(L_0r)^{\ell-2}\le2$ and
$\sum_{\ell\ge2}\ell(L_0r)^{\ell-2}\le6$.

Put $A=\max\{1,\sum_j\|\phi_j\|_E\}$. Given $K_*\ge1$, to be chosen below,
take $0<\rho\le\min\{1,K_*^{-1},\frac{r_c}{2A}\}$. For
$\|p\|_\rho+\|Z\|_{\rho,E}\le K_*\rho^2$ we have
\[
 \|Q\|_{\rho,E}\le A\rho+AK_*\rho^2\le2A\rho\le r_c.
\]
For two pairs in this ball write
$\mathfrak d=\|p-\widetilde p\|_\rho+\|Z-\widetilde Z\|_{\rho,E}$.
Since $\|Q-\widetilde Q\|_{\rho,E}\le A\mathfrak d$,
\eqref{composition-majorants} gives
\[
 \begin{aligned}
 \|\mathcal N(Q)\|_{\rho,Y}+\|g\|_\rho&\le C_g\rho^2,\\
 \|\mathcal N(Q)-\mathcal N(\widetilde Q)\|_{\rho,Y}
             +\|g-\widetilde g\|_\rho&\le C_g\rho\mathfrak d.
 \end{aligned}
\]
We may take $C_g=4A^2 C_N(1+\|\Gamma\|_{Y\to\ell^1})$, independent
of $K_*$ and $\rho$.
Denote by $\mathcal T$ the map $(p,Z)\mapsto(p^{\rm new},Z^{\rm new})$
defined by
\[
 \begin{aligned}
 p^{\rm new}&=-\mathfrak Bg-\mathcal T_p(p,g),\\
 Z^{\rm new}&=-\mathfrak R\Pi_+\mathcal N(Q)
                -\mathcal T_1(Z,g)-\mathcal T_2(Z,g,g).
 \end{aligned}
\]
Applying Lemma~\ref{lem:transport} to the two components gives
\[
 \begin{aligned}
 \|p^{\rm new}\|_\rho
 &\le \frac{C_g\rho^2}{\sigma_{\min}}\left(\tfrac13+K_*\rho\right),\\
 \|Z^{\rm new}\|_{\rho,E}
 &\le C_Y\|\Pi_+\|_{Y\to Y}C_g\rho^2+
           \frac{C_E K_*\rho^2}{\sigma_{\min}^2}
          \big(2\sigma_{\max}C_g\rho+C_g^2\rho^2\big).
 \end{aligned}
\]
We estimate the differences of the bilinear terms by varying the displacement
and the vector field in turn. By \eqref{transport-bounds},
\[
 \begin{aligned}
 &\|\mathcal T_p(p,g)-\mathcal T_p(\widetilde p,\widetilde g)\|_\rho
  +\|\mathcal T_1(Z,g)-\mathcal T_1(\widetilde Z,\widetilde g)\|_{\rho,E}\\
 &\quad\le\frac{C}{\rho}
 \left(\mathfrak d\|g\|_\rho+
    (\|\widetilde p\|_\rho+\|\widetilde Z\|_{\rho,E})\|g-\widetilde g\|_\rho\right)
 \le C(\rho+K_*\rho^2)\mathfrak d .
 \end{aligned}
\]
For the trilinear term we write
\[
 \begin{aligned}
 \mathcal T_2(Z,g,g)-\mathcal T_2(\widetilde Z,\widetilde g,\widetilde g)
 &=\mathcal T_2(Z-\widetilde Z,g,g)
   +\mathcal T_2(\widetilde Z,g-\widetilde g,g)\\
 &\quad+\mathcal T_2(\widetilde Z,\widetilde g,g-\widetilde g).
 \end{aligned}
\]
By Lemma~\ref{lem:transport}, the norm of this difference is bounded by
\[
 C\rho^{-2}\bigl(\rho^4\mathfrak d+2K_*\rho^2\cdot\rho\mathfrak d\cdot\rho^2\bigr)
 =C(\rho^2+2K_*\rho^3)\mathfrak d.
\]
The remaining differences are bounded by
\[
 \|\mathfrak B(g-\widetilde g)\|_\rho+
 \|\mathfrak R\Pi_+(\mathcal N(Q)-\mathcal N(\widetilde Q))\|_{\rho,E}
 \le C\left(\frac1{3\sigma_{\min}}+ C_Y\|\Pi_+\|_{Y\to Y}\right)
             \rho\mathfrak d .
\]
Thus for some $C_*\ge1$ independent of $K_*,\rho$,
\begin{equation}\label{contraction-estimates}
 \begin{aligned}
 \|p^{\rm new}\|_\rho+\|Z^{\rm new}\|_{\rho,E}
       &\le C_*\rho^2+C_*K_*\rho^3+C_*K_*\rho^4,\\
 \operatorname{Lip}(\mathcal T)
       &\le C_*\rho+C_*(\rho+K_*\rho^2)
                    +C_*(\rho^2+2K_*\rho^3).
 \end{aligned}
\end{equation}
Choose the constants in the order
\[
 K_*=4C_*,\qquad
 \rho_0=\min\{1,(16C_*)^{-1},\frac{r_c}{2A}\}.
\]
For $0<\rho\le\rho_0$, $K_*\rho\le1$ and
\[
 \begin{aligned}
 \|p^{\rm new}\|_\rho+\|Z^{\rm new}\|_{\rho,E}
 &\le K_*\rho^2\left(\frac{1}{4}+C_*\rho+C_*\rho^2\right)
       \le\tfrac{3}{8}K_*\rho^2,\\
 \operatorname{Lip}(\mathcal T)&\le3C_*\rho+3C_*\rho^2
       \le6C_*\rho\le\tfrac{3}{8}.
 \end{aligned}
\]
All terms in the image have degree at least two. Since the ball \eqref{ball}
is closed in the product of the two weighted $\ell^1$ spaces, the contraction
mapping theorem gives a unique fixed point. Its complex conjugate is a fixed
point in the same ball, so all coefficients are real.

\step{Step 2. Summation of the coefficient equations}
For $0<\rho'<\rho$ and any parameter multi-index $\nu$,
\[
 \begin{aligned}
 \|\partial_a^\nu Z\|_{\rho',E}
 &\le(\rho')^{-|\nu|}
       \sup_{n\ge0}\{n^{|\nu|}\left(\frac{\rho'}\rho\right)^n\}\|Z\|_{\rho,E},\\
 \|HZ\|_{\rho',Y}&\le\|H\|_{E\to Y}\|Z\|_{\rho',E}.
 \end{aligned}
\]
The derivative estimate also holds for $p,g,Q$. For each $|\alpha|\ge2$ the
coefficients of the fixed point satisfy
\[
 \begin{aligned}
 (\omega_\alpha I+S)p_\alpha
 &=-[a^\alpha](g+T_gp),\\
 (H_++\omega_\alpha^2)Z_\alpha
 &=-[a^\alpha]\big(\Pi_+\mathcal N(Q)+(LT_g+T_gL+T_g^2)Z\big).
 \end{aligned}
\]
We multiply by $a^\alpha$ and sum in $\mathcal A_{\rho'}(\C^m)\times\mathcal
A_{\rho'}(Y_+)$. Absolute convergence follows from the two bounds above and
\eqref{composition-majorants}. Since $La^\alpha=\omega_\alpha a^\alpha$,
summing yields \eqref{homological}, hence \eqref{exact-equations}. In
particular $D_{\mathfrak r}Z=LZ+T_gZ\in\mathcal A_{\rho'}(E_+)$, so
\eqref{split} defines a holomorphic map $K$ into $E\times E$ satisfying
\eqref{invariance}. By construction, $Q=\Phi a+O(|a|^2)$, $\mathcal V=\Phi
Sa+O(|a|^2)$ and $p_uK=a$.

\step{Step 3. Uniqueness of the analytic germ}
Every normalized analytic solution satisfies \eqref{split}, since
applying $p_u$ to \eqref{invariance} gives
$\mathfrak r=Sa+\Gamma\mathcal N(Q)$, and applying $\Pi_+$ to
the first equation gives $\Pi_+\mathcal V=D_{\mathfrak r}Z$.
Thus its $p=p_sK$ and $Z=\Pi_+Q$ satisfy \eqref{exact-equations}.
In the two coefficient identities of Step~2, the nonlinear force contains at
least two factors of positive degree. The transport terms have degrees
$i+j-1$ or $i+j+\ell-2$ with every index at least two. The right-hand sides
at degree $n$ involve only lower-order coefficients. If two solutions agree
through degree $n-1$, we obtain
\[
 (\omega_\alpha I+S)(p_\alpha-\widetilde p_\alpha)=0,\qquad
 (H_++\omega_\alpha^2)(Z_\alpha-\widetilde Z_\alpha)=0
 \qquad (|\alpha|=n).
\]
Both differences vanish by \eqref{degree-inverses}. The prescribed tangent
thus determines $p,Z$ by induction and hence $K,\mathfrak r$ by
\eqref{split}.
\end{proof}

\section{Time and boundary regularity}
\label{sec:regularity}

The mapping property $\mathcal G:E\to Y$ gives $q_{tt}\in Y$. On the graph,
however, $\partial_t^2q=D\mathcal V(a)\mathfrak r(a)$ takes values in $E$.
Repeated differentiation along the reduced flow gives all time derivatives in
$E$. We recover spatial derivatives by integrating the pressure equation from
the moving surface and the radial equation from the center.

\subsection{Analytic dependence of the backward trajectories}

For a Banach space $Z$ and $\beta\ge0$, let $C_\beta(Z)$ consist
of the continuous functions $u:(-\infty,0]\to Z$ with
\[
 \|u\|_{\beta,Z}
 :=\sup_{t\le0}e^{-\beta t}\|u(t)\|_Z<\infty .
\]

\begin{proposition}\label{prop:trajectories}
There exists $\delta>0$ such that, for every $a_0\in B_\delta(\C^m)$,
the solution of $a'=\mathfrak r(a)$, $a(0)=a_0$, exists for all $t\le0$.
Put $U_{a_0}=(q,v)=K(a(\cdot;a_0))$.

\begin{enumerate}
\item For $0<\beta\le\sigma_{\min}$ the map
$a_0\mapsto U_{a_0}$ is holomorphic into
$C_\beta(E_{\C}\times E_{\C})$, with
\begin{equation}\label{eq:decay}
 p_uU_{a_0}(0)=a_0,\qquad
 \|U_{a_0}\|_{\beta,E\times E}\le C_{\beta,0}|a_0| .
\end{equation}
\item For the same $\beta$ and every integer $j\ge0$, the map
$a_0\mapsto\partial_t^j q$ is holomorphic into $C_\beta(E_{\C})$ and
\[
 \|\partial_t^j q\|_{\beta,E}\le C_{\beta,j}|a_0|.
\]
\item If $a_0$ is real, $U_{a_0}$ is a strong ancient solution.
The map $t\mapsto q(t)$ is locally real analytic in $E$.
\end{enumerate}
\end{proposition}
\begin{proof}
\step{Step 1. Decay at the slowest growth rate}
In this step we abbreviate $\|\cdot\|_{\beta,\C^m}$ to
$\|\cdot\|_\beta$. The linear solution for $t\le0$ is $e^{St}a_0$.
At the limiting weight $\sigma_{\min}$ the integral operator
\[
 (\mathcal T f)(t)=\int_t^0 e^{S(t-s)}f(s)\,\mathrm{d}s
\]
need not map $C_{\sigma_{\min}}(\C^m)$ to itself. For instance, if $S
h=\sigma_{\min}h$, then $\mathcal T(e^{\sigma_{\min}\cdot}h)(t)=-t
e^{\sigma_{\min}t}h$. Since $g$ vanishes to second order, we may estimate the
source with the weight $2\sigma_{\min}$. Indeed,
\[
 \begin{aligned}
 e^{-\sigma_{\min}t}|(\mathcal T f)(t)|
 &\le \|f\|_{2\sigma_{\min}}\int_t^0
          e^{-\sigma_{\min}t}e^{\sigma_{\min}(t-s)}e^{2\sigma_{\min}s}\,\mathrm{d}s\\
 &=\frac{1-e^{\sigma_{\min}t}}{\sigma_{\min}}\|f\|_{2\sigma_{\min}}.
 \end{aligned}
\]
Fix a complex ball $\overline B_b$ in the domain of $K,\mathfrak r$. Since
$g(0)=Dg(0)=0$, we have $|g(z)|\le c|z|^2$ and $\|Dg(z)\|\le c|z|$ on this
ball for some $c>0$. For $\|a\|_{\sigma_{\min}},\|\widetilde
a\|_{\sigma_{\min}}\le2\delta<b$ integration of $Dg$ along the segment from
$\widetilde a$ to $a$ gives
\[
 \|g\circ a\|_{2\sigma_{\min}}\le c\|a\|_{\sigma_{\min}}^2,\qquad
 \|g\circ a-g\circ\widetilde a\|_{2\sigma_{\min}}
 \le 2c\delta\|a-\widetilde a\|_{\sigma_{\min}}.
\]
Choose $\delta<\min\{b/(8e),\sigma_{\min}/(8c)\}$.
For $|a_0|<\delta$ we solve the integral equation
\[
 a(t)=e^{St}a_0-\mathcal T(g\circ a)(t).
\]
On the closed ball of radius $2\delta$ in $C_{\sigma_{\min}}(\C^m)$ the right
side has norm at most $\delta+\frac{4c\delta^2}{\sigma_{\min}}\le\frac32\delta$
and Lipschitz constant at most $\frac{2c\delta}{\sigma_{\min}}\le\frac14$.
At the fixed point,
\[
 \|a\|_{\sigma_{\min}}\le |a_0|+\tfrac14\|a\|_{\sigma_{\min}},
 \qquad |a(t)|\le\tfrac43 |a_0| e^{\sigma_{\min}t}.
\]
The identity $(\mathcal T f)'=-f+S\mathcal T f$ gives the differential
equation and $a(0)=a_0$.

\step{Step 2. Holomorphic dependence in the weighted space}
Let $Z$ be a complex Banach space and $F_0:B_b(\C^m)\to Z$ holomorphic.
Suppose $F_0$ vanishes to order at least $p$ at zero, where $p=1$ or $2$.
With $F_{0,j}=\frac{1}{j!}D^j F_0(0)$ and $M_{F_0}=\sup_{|z|\le \frac
b2}\|F_0(z)\|_Z$, Cauchy's formula and polarization give
\[
 \begin{aligned}
 \|F_{0,j}[a_1,\ldots,a_j]\|_{p \sigma_{\min},Z}
 &\le M_{F_0}\left(\frac{2e}{b}\right)^j
      \sup_{t\le0}e^{(j-p)\sigma_{\min}t}\prod_{i=1}^j\|a_i\|_{\sigma_{\min},\C^m}
       \qquad (j\ge p),\\
 \sum_{j\ge p}\|F_{0,j}[a^j]\|_{p \sigma_{\min},Z}
 &\le M_{F_0}\sum_{j\ge p}\left(\frac{4e\delta}{b}\right)^j
       \qquad(\|a\|_{\sigma_{\min},\C^m}\le2\delta).
 \end{aligned}
\]
Take $F_0=g$, $p=2$. The iterates
$a^{(0)}=0$, $a^{(n+1)}=e^{S\cdot}a_0-\mathcal T(g\circ a^{(n)})$
are holomorphic in $a_0$ with values in $C_{\sigma_{\min}}(\C^m)$. By Step~1,
\[
 \sup_{|a_0|<\delta}\|a^{(n+1)}-a^{(n)}\|_{\sigma_{\min},\C^m}\le 4^{-n}\delta,
 \qquad
 \sup_{|a_0|<\delta}\|a-a^{(n)}\|_{\sigma_{\min},\C^m}\le \tfrac43\,4^{-n}\delta .
\]
The iterates converge uniformly in $a_0$ in the weighted norm. Their limit is
therefore holomorphic. Applying the same argument with $F_0=K$ and $p=1$
shows that $K\circ a$ depends holomorphically on $a_0$ in
$C_{\sigma_{\min}}(E\times E)$, with
\[
 \|K\circ a\|_{\beta,E\times E}
 \le\sup_{t\le0}e^{(\sigma_{\min}-\beta)t}
      \sup_{|z|\le2\delta}\|DK(z)\|\,\|a\|_{\sigma_{\min},\C^m}
 \le C|a_0|,\qquad 0<\beta\le \sigma_{\min} .
\]
For real data the iterates are real, and hence so is the solution.
By \eqref{invariance},
\[
 q_t=DQ(a)\mathfrak r(a)=\mathcal V(a),\qquad
 \partial_t\mathcal V(a)=D\mathcal V(a)\mathfrak r(a)=-\mathcal G(q)
\]
in $E$ and $Y$, respectively. We decrease $\delta$ so that
$\sup_{|z|\le2\delta}\|Q(z)\|_E$ is small enough to ensure admissibility of
the real radii. Thus \eqref{strong-class} holds and $p_uK(a_0)=a_0$.

\step{Step 3. Time derivatives and time translations}
Define the holomorphic $E$-valued maps
\[
 Q_0=Q,\qquad Q_1=\mathcal V,\qquad Q_{j+1}=DQ_j\,\mathfrak r\quad(j\ge1).
\]
Since $\mathfrak r(0)=0$, all $Q_j$ vanish at zero. The chain rule
and Step~2 with $F_0=Q_j$ and $p=1$ give holomorphic dependence and
\[
 \partial_t^j q=Q_j(a),\qquad
 \|\partial_t^j q\|_{\beta,E}
 \le \sup_{|z|\le2\delta}\|DQ_j(z)\|\,\|a\|_{\sigma_{\min},\C^m}
 \le C_{\beta,j}|a_0| .
\]
The series estimate depends on $j$ only through its multiplicative constant.
The same $\delta$ therefore works for all time derivatives.

For time analyticity take a point $a_1$ on a real trajectory and
a closed complex ball of radius $d_1$ about $a_1$ in the graph
domain. Let $M_1,L_1$ bound $|\mathfrak r|,\|D\mathfrak r\|$ there.
On the disk $|\tau|\le\tau_1$ the map
\[
 z\longmapsto a_1+\int_0^\tau\mathfrak r(z(\zeta))\,\mathrm{d}\zeta
\]
takes the closed ball $\|z-a_1\|_\infty\le d_1$ of continuous
functions holomorphic in the interior into itself if
$\tau_1M_1\le d_1$. Integration along the segment gives Lipschitz
constant at most $\tau_1L_1\le1/2$ after decreasing $\tau_1$.
By uniqueness on the real axis, composition of the fixed point
with $Q$ gives the asserted time analyticity.

For real $a_0$, the solution stays in $|a|\le 2\delta$ and
\begin{equation}\label{eq:parameter-growth}
 \frac12\frac{\mathrm{d}}{\mathrm{d}t}|a|^2
 =\langle Sa+g(a),a\rangle
 \ge(\sigma_{\min}-2c\delta)|a|^2\ge\frac{3\sigma_{\min}}4 |a|^2.
\end{equation}
In particular, $|a(t)|\le|a_0|$ for $t\le0$, so each smaller
real ball is invariant under the backward flow.
Uniqueness for the reduced equation gives
\[
 K(a(t+s;a_0))=K(a(t;a(s;a_0)))\qquad(t,s\le0).
\]
The same relation holds for a forward translation as long as the
parameter stays in the graph domain.
\end{proof}

\subsection{Spatial regularity from time derivatives}
\label{sec:spatial}
In the surface chart $\mu=M(1-y^d)$ the normalized pressure
$\Pi_d(y,\varrho)$ in \eqref{normalized-pressure} is smooth for
$\varrho>0$ in the admissible range. The mass in the gravitational
force contributes the power $y^d$, while integration of the equation
for $R^3$ contributes a factor $y^2$. Accordingly we use
\begin{equation}\label{eq:index-sets}
 \mathscr S_d=\{j+\ell d:j,\ell\in\mathbb N_0\},\qquad
 \mathscr T_d=\{0\}\cup(2+\mathscr S_d),
\end{equation}
counting coincident exponents only once.

\begin{proposition}\label{prop:regularity}
Assume the pressure hypotheses of Subsection~\ref{sec:equilibrium}. Let $R$
be an admissible radius on an interval $I$ and suppose that
\[
 R-r_*\in C^\infty(I;E),\qquad R_{tt}+\mathfrak F[R]=0.
\]
For each $j\ge0$ put $R_j=\partial_t^jR$.

\begin{enumerate}
\item Each $R_j$ is smooth in the interior. At the center
$R_j/z$ has a smooth radial lift.

\item At the surface there are coefficients $c_{j,e}(t)$, independent
of the truncation order $L$, such that for $L>0$ and $b\in\mathbb N_0$,
\begin{equation}\label{eq:remainder}
 (y\partial_y)^b\left(R_j(t,y)-
       \sum_{\substack{e\in\mathscr T_d\\e<L}}c_{j,e}(t)y^e\right)
       =O(y^L).
\end{equation}
The coefficients satisfy $\partial_t c_{j,e}=c_{j+1,e}$. For fixed $j,L,b$
the estimate is uniform on compact sets of times or parameters subject to
common geometric bounds and bounds on finitely many $E$-valued time
derivatives. No convergence of the expansion in $y$ is asserted.

\item If $d$ is an integer, each $R_j$ is smooth up to the surface
from the gas side and $\partial_yR_j(t,0)=0$.
\end{enumerate}
\end{proposition}
\begin{proof}
\step{Step 1. Inverting the pressure law}
As in \eqref{normalized-pressure}, write $\rho_R=y^{d-2}\varrho$
with $\varrho=dM/(4\pi R^2\ell)$ and $\ell=-R_y/y$. The geometric
bounds give $0<c\le R,\ell,\varrho\le C$.
Integrating the equation from $y=0$, where $P=0$, gives
\begin{equation}\label{eq:pressure-integral}
 P(\rho_R(t,y))=\frac{dM}{4\pi}\int_0^y s^{d-1}
 \left(\frac{R_{tt}(t,s)}{R(t,s)^2}
       +\frac{GM(1-s^d)}{R(t,s)^4}\right)\,\mathrm{d}s.
\end{equation}
With $B=R_{tt}/R^2+GM(1-y^d)/R^4$ and $J_d$ from
\eqref{eq:average}, the normalized pressure in \eqref{normalized-pressure}
satisfies
\begin{equation}\label{eq:pressure-inverse}
 \Pi_d(y,\varrho)=\frac{dM}{4\pi}J_dB,
 \qquad
 \partial_{\varrho}\Pi_d(y,\varrho)
       =\varrho^{\frac{2}{d-2}}F(y\varrho^{\frac{1}{d-2}})\ge c_1>0.
\end{equation}
The inverse $\Psi_d$ with respect to $\varrho$ is smooth on a fixed
neighborhood of the compact range under consideration. Thus
\begin{equation}\label{eq:radius-volterra}
 \varrho=\Psi_d\left(y,\frac{dM}{4\pi}J_dB\right),\qquad
 R^3=R_{\rm surf}(t)^3-\frac{3dM}{4\pi}y^2J_2\left(\frac1{\varrho}\right),
\end{equation}
where we used $3R^2 R_y=-3dMy/(4\pi\varrho)$ in the second identity. Writing
the equation for $R^3$ eliminates the factor $R^{-2}$ and allows us to gain
one derivative from each average in \eqref{eq:radius-volterra}.

\step{Step 2. Products, compositions and averages at the surface}
Write $\mathcal D=y\partial_y$ and fix a surface neighborhood
$0\le y\le\ell_0$. For $b\in\mathbb N_0$ and
$\nu\ge2+\eta$, let $\mathcal A^{b,\nu}$ consist of the functions
\[
 f(y)=\sum_{\substack{e\in\mathscr S_d\\e<\nu}}f_ey^e+w(y),
 \qquad
 \|f\|_{b,\nu}:=\sum_{e<\nu}|f_e|
      +\sum_{i=0}^b\sup_{0<y\le\ell_0}y^{-\nu}|\mathcal D^iw(y)|<\infty.
\]
Here $w\in C^b((0,\ell_0])$ and $f(0)=f_0$. Uniqueness follows by subtracting
two expansions and dividing by the lowest power at which the coefficients
differ. Writing $f=P_f+w_f$ and $g=P_g+w_g$, we have
\[
 \begin{aligned}
 (fg)_e&=\sum_{u+v=e} f_u g_v\quad(e<\nu),\\
 w_{fg}&=w_f g+P_fw_g+
     \sum_{\substack{u,v<\nu\\u+v\ge\nu}} f_u g_v y^{u+v}.
 \end{aligned}
\]
Since $\mathcal D^i(w_fg)=\sum_{h=0}^i\binom ih
\mathcal D^hw_f\,\mathcal D^{i-h}g$ and
$y^{-\nu}|\mathcal D^iy^{u+v}|=(u+v)^iy^{u+v-\nu}$, we have
\[
 \|fg\|_{b,\nu}\le C_{b,\nu,d,\ell_0}\|f\|_{b,\nu}\|g\|_{b,\nu}.
\]
Let $G$ be smooth near the range of $(y,f(y))$ and put $p=(0,f(0))$ and
$\xi=(y,f(y)-f(0))$. The least positive exponent is one, so
$\sum_{i=0}^b|\mathcal D^i\xi|\le C(1+\|f\|_{b,\nu})y$. Take $N+1>\nu$. After
decreasing $\ell_0$, the segments $p+[0,1]\xi$ lie in a compact subset $H$ of
the domain of $G$. The Taylor remainder satisfies
\[
 \begin{aligned}
 W_N(y)&=\frac1{N!}\int_0^1(1-\theta)^N
  D^{N+1}G(p+\theta\xi)[\xi^{N+1}]\,\mathrm{d}\theta,\\
 \sum_{i=0}^b|\mathcal D^iW_N(y)|
 &\le C\|G\|_{C^{N+1+b}(H)}
       \sum_{h=0}^b\left(\sum_{i=0}^b|\mathcal D^i\xi|\right)^{N+1+h}
 \le C' y^{N+1}.
 \end{aligned}
\]
Here $h$ counts the additional factors obtained by differentiating
$D^{N+1}G$. Applying the product bound to the Taylor polynomial gives
$G(y,f)\in\mathcal A^{b,\nu}$. The bounds are uniform for bounded
$\|f\|_{b,\nu}$ and a fixed compact range. The same proof applies to
vector-valued $f$.

The average $J_m$ preserves the exponents and gains one conormal
derivative. Indeed, $J_m(y^e)=y^e/(m+e)$, and differentiating
$J_mw=y^{-m}\int_0^y s^{m-1}w(s)\,\mathrm{d}s$ gives
\begin{equation}\label{eq:volterra-gain}
 \mathcal D J_mw=w-mJ_mw,\qquad
 J_m:\mathcal A^{b,\nu}\longrightarrow\mathcal A^{b+1,\nu}.
\end{equation}
To verify the mapping property, commute $\mathcal D$ through $J_m$
in its integral over $[0,1]$. For $0\le i\le b$,
\[
 \sup_y y^{-\nu}|\mathcal D^iJ_mw|
 \le\frac1{m+\nu}\sup_y y^{-\nu}|\mathcal D^iw|.
\]
Applying $\mathcal D^b$ to the first identity in \eqref{eq:volterra-gain}
gives $\mathcal D^{b+1}J_mw=\mathcal D^bw-mJ_m\mathcal D^bw$, so the
last derivative requires only $b$ derivatives of $w$.

\step{Step 3. Increasing the order of the expansion}
If $f\in C^{2,\eta}$ and $f'(0)=0$, then
\[
 \begin{aligned}
 w(y)&=f(y)-f(0)-\tfrac{1}{2}f''(0)y^2
       =\int_0^y(y-s)(f''(s)-f''(0))\,\mathrm{d}s,\\
 \sum_{i=0}^2|\mathcal D^iw(y)|&\le C[f'']_\eta y^{2+\eta}.
 \end{aligned}
\]
Thus each $R_j$ has an expansion to order $2+\eta$, with bounds for the
remainder and its first two conormal derivatives. For $R_0=R$ we also use
Lemma~\ref{lem:equilibrium}.

Fix the target time derivative $R_j$, the order $L$ and the number
$b$ of conormal derivatives. Choose $N\ge0$ with $2+2N\ge b$ and
$2+2N+\eta\ge L$. If $N=0$, the initial expansions suffice.
Otherwise start with $(p,k)=(j+2N,2)$ and apply
\eqref{eq:radius-volterra} $N$ times. Each step replaces $(p,k)$
by $(p-2,k+2)$, so $p\ge j+2$ before the last step.

Suppose that $p,k\ge2$ and $R_0,\ldots,R_p$ have expansions with
exponents in $\mathscr T_d$ and remainders of order $O(y^\nu)$
through $k$ conormal derivatives, where $\nu=k+\eta$.
We differentiate the identities in
\eqref{eq:radius-volterra} with respect to time in $h^\eta$. The geometric
lower bounds justify division in this space. For a smooth function
$G$ of two arguments and possibly vector-valued $f$, differentiating
in the second argument gives, for $i\ge1$,
\[
 \partial_t^i G(y,f(t))
 =\sum_{\ell=1}^i\frac1{\ell!}
   \sum_{\substack{i_1+\cdots+i_\ell=i\\i_1,\ldots,i_\ell\ge1}}
   \frac{i!}{i_1!\cdots i_\ell!}
   D_2^\ell G(y,f(t))
       [\partial_t^{i_1}f,\ldots,\partial_t^{i_\ell}f].
\]
In $B$ the time-independent argument $y^d$ belongs to $\mathcal A^{k,\nu}$.
It contributes a monomial for $d<\nu$ and belongs to the remainder
for $d\ge\nu$, since $\mathcal D^j y^d=d^j y^d$.
For $0\le i\le p-2$, $\partial_t^iB$ involves only $R_0,\ldots,R_{i+2}$.
Applying the composition estimate and \eqref{eq:volterra-gain}
successively gives
\[
 \begin{aligned}
 \partial_t^i B &\in\mathcal A^{k,\nu},
 &J_d\partial_t^i B&\in\mathcal A^{k+1,\nu},\\
 \partial_t^i\varrho,\ \partial_t^i(\varrho^{-1})
 &\in\mathcal A^{k+1,\nu},
 &J_2\partial_t^i(\varrho^{-1})&\in\mathcal A^{k+2,\nu}.
 \end{aligned}
\]
Thus $\partial_t^i(R^3-R_{\rm surf}(t)^3)\in y^2\mathcal A^{k+2,\nu}$.
To pass back to $R$, use
\[
 R-R_{\rm surf}(t)=(R^3-R_{\rm surf}(t)^3)
 \int_0^1\frac{\mathrm{d}\theta}
 {3\bigl(R_{\rm surf}(t)^3+\theta(R^3-R_{\rm surf}(t)^3)\bigr)^{\frac{2}{3}}}.
\]
The integral and its first $p-2$ time derivatives belong to $\mathcal
A^{k+2,\nu}$ by the composition estimate. It follows that
$R_i-\partial_t^iR_{\rm surf}(t)\in y^2\mathcal A^{k+2,\nu}$ for all
$0\le i\le p-2$. Since $\mathcal D^h(y^2w)=y^2(\mathcal D+2)^hw$,
the nonconstant exponents belong to $2+\mathscr S_d$ and the
remainder is $O(y^{k+2+\eta})$ through $k+2$ conormal derivatives.

After $N$ iterations we have $p=j$ and $k=2+2N$. This proves
\eqref{eq:remainder} for $R_j$, since each discarded monomial $y^e$
with $e\ge L$ contributes $e^b y^e=O(y^L)$ after $b$ conormal
derivatives.

The coefficients are continuous in $t$ by the coefficient formulas
for products, compositions and averages. Integrating the expansion
of $R_{j+1}$ on a compact time interval gives
\[
 \sum_{e<L}\left(c_{j,e}(t)-c_{j,e}(t_0)
       -\int_{t_0}^t c_{j+1,e}(\tau)\,\mathrm{d}\tau\right)y^e
 =O(y^L).
\]
Uniqueness gives $\partial_t c_{j,e}=c_{j+1,e}$. It also shows that the
coefficients are independent of $L$.

\step{Step 4. Regularity at the center and in the interior}
At the center put $\mu=Mz^3$, $R=zA$ and $B=A+zA_z$.
By \eqref{eq:center-force},
\[
 D_5 A=\frac{1}{a_c(A,B)}\left(A_{tt}+\frac{GM}{A^2}\right)
       -\frac{2A_z^2}{A}.
\]
Put $A_j=\partial_t^jA$ and denote by $F_j$ the $j$th time derivative of the
right-hand side. Each $A_j$ has an even $C^{2,\eta}$ extension since
$(A_j)_z(t,0)=0$. Both $B$ and $A_z^2$ are even. Integrating
$(z^4(A_j)_z)_z=z^4F_j$ gives
\begin{equation}\label{eq:center-gain}
 \frac{(A_j)_z}{z}=J_5F_j,\qquad (A_j)_{zz}=F_j-4J_5F_j,
 \qquad \partial_z^iJ_5F_j=J_{5+i}\partial_z^iF_j .
\end{equation}
For $b,p\ge2$, suppose that $\max_{i\le p}\|A_i\|_{C^{b,\eta}}\le C_0$. Apply
the chain rule of Step~3 with $f=(A,B,A_z,A_{tt})$. For $0\le i\le j\le p-2$,
\[
 \|\partial_t^if\|_{C^{b-1,\eta}}
 \le C\big(\|A_i\|_{C^{b,\eta}}+\|A_{i+2}\|_{C^{b-1,\eta}}\big).
\]
With the positive lower bounds on $A,B,a_c$, we obtain
\[
 \begin{aligned}
 \|F_j\|_{C^{b-1,\eta}}
 &\le C\left(1+\sum_{k=1}^j
   \sum_{\substack{i_1+\cdots+i_k=j\\i_h\ge1}}
       \prod_{h=1}^k\|\partial_t^{i_h}f\|_{C^{b-1,\eta}}\right)
   \le C(C_0),\\
 \|A_j\|_{C^{b+1,\eta}}
 &\le C\big(\|A_j\|_{C^1}+\|F_j\|_{C^{b-1,\eta}}\big).
 \end{aligned}
\]
The last estimate follows from \eqref{eq:center-gain} and
$\|J_m w\|_\infty\le m^{-1}\|w\|_\infty$,
$[J_mw]_\eta\le(m+\eta)^{-1}[w]_\eta$.

On a compact subinterval of $(0,M)$ the equation for $R$ and
\eqref{eq:interior-force} give
\[
 R_{\mu\mu}=\frac{R_\mu^2}{P'(\rho_R)}
          \left(R_{tt}+\frac{G\mu}{R^2}\right)-\frac{2R_\mu^2}R .
\]
There $R,R_\mu,P'(\rho_R)$ have positive lower bounds. The chain
rule of Step~3 with $f=(R,R_\mu,R_{tt})$ gives
$\|\partial_\mu^2R_j\|_{C^{b-1,\eta}}\le C(C_0)$ under
$\max_{i\le p}\|R_i\|_{C^{b,\eta}}\le C_0$, $j\le p-2$.
Let $f_j=\partial_t^j f$, with $f=A$ at the center and $f=R$ in
the interior. To compare two nearby times, apply
\[
 G(f)-G(\widetilde f)
 =\int_0^1 DG(\widetilde f+\theta(f-\widetilde f))
                   [f-\widetilde f]\,\mathrm{d}\theta
\]
to each coefficient of the differentiated equations.
The preceding estimates for the center and the interior yield,
for nearby times,
\[
 \|f_j(t)-f_j(t')\|_{C^{b+1,\eta}}
 \le C(C_0)\sum_{i=0}^{j+2}\|f_i(t)-f_i(t')\|_{C^{b,\eta}} .
\]
For a fixed integer $k\ge2$ start with $p=j+2(k-2)$ and $b=2$.
We obtain continuity of $f_j$ in
$C^{k,\eta}$ after $k-2$ iterations. The identity $f_j(t)-f_j(t')=\int_{t'}^t
f_{j+1}(\tau)\,\mathrm{d}\tau$ now holds in each of these spaces.

Finally, for the even profile $A_j$ write
$A_j(z)=\sum_{h=0}^Na_h z^{2h}+w_N(z)$. Taylor's formula gives
$|\partial_z^iw_N(z)|\le C_i|z|^{2N+2-i}$ for $i\le2N+2$. Hence
\[
 |\partial_X^\alpha w_N(|X|)|
 \le C_\alpha\sum_{i=0}^{|\alpha|}
       |X|^{i-|\alpha|}|\partial_z^iw_N(|X|)|
 \le C_\alpha |X|^{2N+2-|\alpha|}\quad (0<|X|,\ |\alpha|\le2N+1).
\]
This proves smoothness of the radial lift.

\step{Step 5. Integer values of $d$}
If $d$ is an integer, all exponents at the surface are integers.
For a remainder $w_L$ in \eqref{eq:remainder},
\[
 \partial_y^iw_L
 =y^{-i}\prod_{h=0}^{i-1}(y\partial_y-h)w_L=O(y^{L-i}).
\]
Taking $L>i$ extends each derivative continuously to the endpoint.
Every nonconstant exponent is at least two, so $\partial_yR_j(t,0)=0$.
\end{proof}

\begin{corollary}\label{cor:even}
For a power law, only exponents in $\{0\}\cup\{2+2i+\ell d:i,\ell\in\mathbb
N_0\}$ occur in \eqref{eq:remainder}. If $d$ is an even integer, in
particular if $d=10$, each $R_j$ extends to a smooth even function across
$y=0$.
\end{corollary}
\begin{proof}
For $P(\rho)=\kappa\rho^{d/(d-2)}$ we have
\[
 \varrho^{-1}=\left(\frac{4\pi\kappa}{dM J_d B}\right)^{(d-2)/d},
 \qquad R^3-R_{\rm surf}(t)^3=-\frac{3dM}{4\pi}y^2J_2(\varrho^{-1}).
\]
The initial Taylor polynomials involve only the powers $0$ and $2$. If the
exponents of $R_j$ belong to $2\mathbb N_0+d\mathbb N_0$, so do those of the
time derivatives of $B$ and $\varrho^{-1}$, since $J_my^e=y^e/(m+e)$. The
second identity shifts the exponents by two at each induction step. For even
$d$ and odd $i$, taking $L>i$ in the differentiated remainder estimate gives
$\partial_y^iR_j(t,0)=0$.
\end{proof}

\step{The first noninteger and odd powers}
For $d\notin\mathbb N$ the loss of smoothness in the normalized
pressure occurs already at equilibrium. All powers in $r_*$ below
$d+2$ are integers. Thus the coefficient of $y^d$ in
$B=GM(1-y^d)/r_*^4$ is $-GM/R_b^4$. By \eqref{eq:pressure-inverse}
and $J_dy^d=y^d/(2d)$, the corresponding coefficient in
$\Pi_d(y,\varrho_*)$ is $-GM^2/(8\pi R_b^4)$.
For a general pressure law, odd powers can occur even when $d$ is an integer.
Let the subscript $b$ denote evaluation at $y=0$. Since $J_dB$ has no linear
term, \eqref{normalized-pressure} and \eqref{eq:pressure-inverse} imply
\[
 \begin{aligned}
 0&=\frac{d-2}{d+1}F'(0)\varrho_b^{\frac{d+1}{d-2}}
       +F(0)\varrho_b^{\frac{2}{d-2}}\varrho_y(t,0),\\
 \frac{\varrho_y(t,0)}{\varrho_b}
 &=-\frac{\ell_y(t,0)}{\ell_b}=\frac{3c_{0,3}}{\ell_b}.
 \end{aligned}
\]
Thus
\[
 c_{0,3}=-\frac{\ell_b(d-2)F'(0)}{3(d+1)F(0)}
                     \varrho_b^{\frac{1}{d-2}} .
\]

\section{Energy and approximation by two trajectories}
\label{sec:energy-characterization}

In Proposition~\ref{prop:pair} we compare a strong solution $U$
with two trajectories on the local stable and unstable manifolds.
The estimates require no a priori bound on $\|U\|_{E\times E}$.
We first derive the energy identities and prove local uniqueness.

\subsection{Conservation and expansion of the energy}
For any strong solution we have $q_t=R_t\in E$ and
$R_{tt}\in Y\subset\mathscr H$. The chain rule and
\eqref{eq:first-variation} with $k=R_t$ give, without a smallness
or spectral assumption,
\begin{equation}\label{energy-conserved}
 \frac{\mathrm{d}}{\mathrm{d}t}\mathscr E(R,R_t)
 =\langle R_t,R_{tt}+\mathfrak F[R]\rangle_{\mathscr H}=0.
\end{equation}

Write $\mathcal F(q,v)=\mathscr E(r_*+q,v)-\mathscr E(r_*,0)$.
Thus $\mathcal F(U(t))=\Delta$ is constant. For $d_{\rm def}(q)\le d_0$,
Lemma~\ref{lem:forms} and $D\mathcal P(0)=0$ give
\begin{align}
 \mathcal F(q,v)&=\tfrac12\|v\|_{\mathscr H}^2+
             \tfrac12\mathfrak q_*[q,q]+\mathcal R(q),\label{energy-expansion}\\
 \mathcal R(q)&=\int_0^1(1-\theta)
   (\mathfrak q_{r_*+\theta q}-\mathfrak q_*)[q,q]\,\mathrm{d}\theta,
       \qquad |\mathcal R(q)|\le C d_{\rm def}(q)\|q\|_V^2.\notag
\end{align}
In particular, $|\mathcal F(U)|\lesssim\|U\|_X^2$ throughout this
neighborhood, with a constant independent of $\|q\|_E$.

Since $\ker H=\{0\}$, reflecting the negative eigenvalues gives,
for $w\in V$ and $z\in\mathscr H$,
\begin{equation}\label{reflected-equivalence}
 \mathfrak q_*[w,w]+\|z\|_{\mathscr H}^2
       +2\sum_{j=1}^m\sigma_j^2|\langle w,\phi_j\rangle|^2
 \sim \|w\|_V^2+\|z\|_{\mathscr H}^2.
\end{equation}
Indeed, $H\phi_j=-\sigma_j^2\phi_j$ gives
\[
 \mathfrak q_*[w,w]+2\sum_j\sigma_j^2|\langle w,\phi_j\rangle|^2
 =\mathfrak q_*[\Pi_+w,\Pi_+w]
       +\sum_j\sigma_j^2|\langle w,\phi_j\rangle|^2.
\]
If $\lambda_+=\inf\operatorname{spec}H_+>0$ and
$w_+=\Pi_+w$, the shifted form estimate gives
\[
 c\|w_+\|_V^2\le\mathfrak q_*[w_+,w_+]
       +\Lambda\|w_+\|_{\mathscr H}^2
 \le\left(1+\frac{\Lambda}{\lambda_+}\right)
         \mathfrak q_*[w_+,w_+].
\]
Since
$\|w-w_+\|_V\lesssim|\Phi^*w|\lesssim\|w\|_{\mathscr H}$
and $\mathfrak q_*$ is bounded on $V$, this proves both inequalities.

\subsection{Comparison of two strong solutions}
The two uniqueness assertions below use the same quadratic form,
obtained by averaging the Hessian between the two displacements.
Part~\textup{(i)} gives local Cauchy uniqueness and hence invariance
under the strong flow wherever it exists. Part~\textup{(ii)} gives
uniqueness for prescribed terminal growing amplitudes if the difference
decays exponentially in the past. To deduce decay from the energy in
Subsection~\ref{sec:pair}, we will instead differentiate the first
variation along a single graph trajectory.

\begin{lemma}\label{lem:uniqueness}
Fix $0<\beta<\sigma_{\min}$. There exist $\delta_\beta,M_\beta>0$ such that
the following assertions hold for any two strong solutions $U_1,U_2$ on an
interval $I$ with $\sup_I\|U_i\|_{E\times E}<\delta_\beta$, $i=1,2$.

\begin{enumerate}
\item If $U_1(t_0)=U_2(t_0)$ for some $t_0\in I$, then $U_1=U_2$ on $I$.

\item If $I=(-\infty,0]$ and $U_1-U_2\in C_\beta(X)$, then
\begin{equation}\label{ancient-terminal-bound}
 \|U_1-U_2\|_{\beta,X}
       \le 2M_\beta|p_u(U_1(0)-U_2(0))|.
\end{equation}
\end{enumerate}
\end{lemma}
\begin{proof}
\step{The averaged quadratic form}
Write $U_i=(q_i,v_i)$. Set $w=q_1-q_2$, $z=v_1-v_2=w_t$, and
\[
 \overline{\mathfrak q}(t)=\int_0^1
       \mathfrak q_{r_*+q_2(t)+\theta w(t)}\,\mathrm{d}\theta,
 \qquad B(t)=\overline{\mathfrak q}(t)-\mathfrak q_*.
\]
For $k\in V$, the difference equation is
\[
 \langle z_t,k\rangle+\overline{\mathfrak q}(t)[w,k]=0.
\]
Indeed, integrating $D\mathcal G$ along the segment between the two
displacements proves the identity for $k\in E$, and the identity extends to
$k\in V$ by continuity. Along this segment the velocity is
$(1-\theta)v_2+\theta v_1$. Since $d_{\rm def}(f)\lesssim\|f\|_E$,
\eqref{form-difference-derivative} gives, for small $\delta_\beta$,
\begin{equation}\label{averaged-form-bound}
 \|B(t)\|_{\mathcal L(V,V^*)}
       +\|\dot B(t)\|_{\mathcal L(V,V^*)}\le C\delta_\beta.
\end{equation}
\step{Uniqueness for the Cauchy problem}
Set
\[
 \mathcal E_0=\overline{\mathfrak q}[w,w]+\Lambda\|w\|_{\mathscr H}^2
                        +\|z\|_{\mathscr H}^2,
\]
with the shift in Lemma~\ref{lem:forms}. Since $w_t=z\in V$,
testing the difference equation with $z$ gives
\[
 \begin{aligned}
 \mathcal E_0&\sim\|(w,z)\|_X^2,\\
 \mathcal E_0'&=\dot B[w,w]+2\overline{\mathfrak q}[w,z]
       +2\langle z_t,z\rangle+2\Lambda\langle w,z\rangle
       =\dot B[w,w]+2\Lambda\langle w,z\rangle.
 \end{aligned}
\]
By \eqref{averaged-form-bound}, $|\mathcal E_0'|\le C(\|w\|_V^2+\|z\|_{\mathscr
H}^2)\le C'\mathcal E_0$. Integrating in either direction from $t_0$ yields $\mathcal E_0(t)\le
e^{C'|t-t_0|}\mathcal E_0(t_0)$.

\step{The difference on the negative half-line}
When $\beta$ is small, the factor $e^{C'|t-t_0|}$ may grow faster than
$\mathcal E_0(t_0)$ decays as $t_0\to-\infty$. We keep the averaged form and replace
the shift by a correction on the negative spectral subspace. Set $w_j=\langle
w,\phi_j\rangle$ and $z_j=\langle z,\phi_j\rangle$, and define
\[
 \mathcal E(t)=\overline{\mathfrak q}(t)[w,w]+\|z\|_{\mathscr H}^2
          +2\sum_j\sigma_j^2w_j^2.
\]
Choose $c,C>0$ in \eqref{reflected-equivalence} and
\eqref{averaged-form-bound} so that
\[
 (c-C\delta_\beta)\|(w,z)\|_X^2\le \mathcal E\le C(1+\delta_\beta)\|(w,z)\|_X^2,
 \qquad |\dot B[w,w]|\le C\delta_\beta\|w\|_V^2 .
\]
For $a=p_u(w,z)$ and $p=p_s(w,z)$ we have
$w_j=a_j+p_j$, $z_j=\sigma_j(a_j-p_j)$. Taking
$2C\delta_\beta\le c\min\{1,\beta\}$ and testing with $z$ as above gives
\[
 \begin{aligned}
 \mathcal E'&=\dot B[w,w]+4\sum_j\sigma_j^2w_jz_j
    =\dot B[w,w]+4\sum_j\sigma_j^3(a_j^2-p_j^2)\\
 &\le \tfrac{2C\delta_\beta}c \mathcal E+4\max_j\sigma_j^3|a|^2
 \le\beta \mathcal E+C'|a|^2.
 \end{aligned}
\]
Since $(w,z)$ belongs to $C_\beta(X)$, we have $e^{-\beta T}\mathcal E(T)\lesssim
e^{\beta T}\to0$ as $T\to-\infty$. Integrating the differential inequality
yields
\[
 \mathcal E(t)\le C\int_{-\infty}^t e^{\beta(t-s)}|a(s)|^2\,\mathrm{d}s
       \le \frac C\beta e^{2\beta t}\|a\|_{\beta,\R^m}^2.
\]
Thus we can fix $M_\beta>0$, independent of any further
decrease in $\delta_\beta$, such that
\begin{equation}\label{eq:difference-decay}
 \|(w,z)\|_{\beta,X}\le M_\beta\|a\|_{\beta,\R^m}.
\end{equation}

\step{The growing component at time zero}
Testing the difference equation against $\phi_j$ gives
$z_j'=\sigma_j^2 w_j-B[w,\phi_j]$. Hence
\[
 a'=Sa+f,\qquad f_j=-\frac{B[w,\phi_j]}{2\sigma_j},
 \qquad |f|\le C\delta_\beta\|w\|_V.
\]
Integrating backwards from zero and using \eqref{eq:difference-decay} yields
\[
 \begin{aligned}
 a(t)&=e^{St}a(0)-\int_t^0e^{S(t-s)}f(s)\,\mathrm{d}s,\\
 \|a\|_{\beta,\R^m}
 &\le |a(0)|+\frac{C\delta_\beta}{\sigma_{\min}-\beta}
                \|(w,z)\|_{\beta,X}
 \le |a(0)|+\frac{C\delta_\beta M_\beta}{\sigma_{\min}-\beta}
                \|a\|_{\beta,\R^m}.
 \end{aligned}
\]
Taking $C\delta_\beta M_\beta\le(\sigma_{\min}-\beta)/2$ gives
$\|a\|_{\beta,\R^m}\le2|a(0)|$. Now \eqref{eq:difference-decay}
gives \eqref{ancient-terminal-bound}.
\end{proof}

\subsection{Distances to the stable and unstable
manifolds}\label{sec:pairings}
Fix $\beta=\sigma_{\min}/2$ in Lemma~\ref{lem:uniqueness}.
By Proposition~\ref{prop:trajectories} we can choose $r_g>0$ so
that $\overline B_{r_g}$ is contained in the parameter domain and
\[
 \sup_{|a|\le r_g}\|K(a)\|_{E\times E}<\tfrac12\delta_\beta .
\]
The backward flow of the reduced equation leaves every smaller real ball
invariant. Put $\mathcal W^u=K(B_{r_g})$. By \eqref{energy-conserved},
\eqref{energy-expansion} and \eqref{eq:decay}, all its points have the energy
of the star.

Time reversal $(q(t),v(t))\mapsto(q(-t),-v(-t))$ preserves the energy
and interchanges $p_u,p_s$. The stable parameterization is therefore
$K^s=(Q,-\mathcal V)$, with $p_sK^s(a)=a$ and reduced field
$\mathfrak r_s=-\mathfrak r$. Indeed,
$DQ\,\mathfrak r_s=-\mathcal V$ and
$D(-\mathcal V)\,\mathfrak r_s=-\mathcal G(Q)$.

Put $\mathcal W^s=K^s(B_{r_g})$. If $K^s(a)\in\mathcal W^u$, the
normalizations give $a=p_sK(p_uK^s(a))=O(|a|^4)$ since
$p_sK(a),p_uK^s(a)=O(|a|^2)$. Decreasing $r_g$ if necessary, we conclude that
$a=0$.

Matching a projected amplitude selects a particular graph point.
For $p_uU(t)$ or $p_sU(t)$ in $B_{r_g}$ define the corresponding
matching error by
\begin{equation}\label{eq:graph-defect}
 D_u(t)=\|U(t)-K(p_uU(t))\|_X,\qquad
 D_s(t)=\|U(t)-K^s(p_sU(t))\|_X .
\end{equation}
The matching point need not be a nearest point. For
$d_X^j(t)=\operatorname{dist}_X(U(t),\mathcal W^j)$, $j=u,s$, we have,
whenever the corresponding error is defined,
\begin{equation}\label{eq:chart-distance}
 d_X^j(t)\le D_j(t)\le C d_X^j(t).
\end{equation}
Indeed, for every $a\in B_{r_g}$, normalization gives
\[
 D_u(t)\le (1+\|p_u\|_{X\to\R^m}\sup_{B_{r_g}}\|DK\|_{\R^m\to X})
                      \|U(t)-K(a)\|_X.
\]
Take the infimum over $a$ and use time reversal for $D_s$.

The graph is also isotropic. For $a_0\in B_{r_g}$ and $h_i\in\R^m$
write $(w_i,z_i)=D_{a_0}U_{a_0}h_i$. By
Proposition~\ref{prop:trajectories} we may differentiate
\eqref{strong-class} in $a_0$ to get $w_i'=z_i$ and
$z_i'=-D\mathcal G(q)w_i$. Thus for $R=r_*+q$,
\[
 \frac{\mathrm{d}}{\mathrm{d}t}
 \big(\langle w_1,z_2\rangle-\langle z_1,w_2\rangle\big)
 =-\mathfrak q_R[w_2,w_1]+\mathfrak q_R[w_1,w_2]=0 .
\]
The tangent vectors belong to $C_{\sigma_{\min}}(E\times E)$,
so the pairing vanishes at $-\infty$ and hence at $t=0$. Thus
\begin{equation}\label{eq:isotropy}
 \langle DQ(a_0)h_1,D\mathcal V(a_0)h_2\rangle
 =\langle D\mathcal V(a_0)h_1,DQ(a_0)h_2\rangle .
\end{equation}

\subsection{Energy bounds in terms of the deformation}\label{sec:deform}

Put $r_-(t)=|\Phi^*q(t)|$, $\ell(t)=\|q(t)\|_{\mathscr H}$ and
$\Delta_+=\max\{\Delta,0\}$. Combining \eqref{energy-expansion}
with \eqref{reflected-equivalence} gives
$c\|U\|_X^2\le 2\Delta+Cr_-^2+Cd_0\|q\|_V^2$ whenever
$d_{\rm def}(q)\le d_0$. Choose $Cd_0\le c/2$. Using
$2\Delta=4\Delta_+-2|\Delta|$ and $r_-\le\ell$ we obtain
\begin{equation}\label{eq:tube-cone}
 \|U(t)\|_X^2+|\Delta|\le C(r_-(t)^2+\Delta_+),\qquad
 \ell(t)\le\|r_*\|_{\mathscr H}d_{\rm def}(q(t)).
\end{equation}

At one time the deformation gives no upper bound on the velocity.
On a time interval a second difference of $\ell^2$ controls the
missing term $\Delta_+$.

\begin{lemma}\label{lem:deformation-energy}
Assume the hypotheses of Subsection~\ref{sec:equilibrium} alone.
Let $U$ be a strong solution on $[s,T]$, $s<T$, with
$\sup_{[s,T]}d_{\rm def}(q)\le\delta\le d_0$, where $d_0$ is
as in Lemma~\ref{lem:forms}. Then
\begin{equation}\label{eq:deformation-energy}
 |\Delta|+\sup_{[s,T]}\|U(t)\|_X^2
       \le C\delta^2\big(1+(T-s)^{-2}\big).
\end{equation}
\end{lemma}
\begin{proof}
We have $\|q\|_{\mathscr H}\le\delta\|r_*\|_{\mathscr H}$ and
$|C_{r_*}q|\le2\delta$. By \eqref{complete-form} at equilibrium,
\[
 \|q\|_V^2\lesssim\mathfrak q_*[q,q]+\Lambda\|q\|_{\mathscr H}^2
 \le\int_0^M c_*^2|C_{r_*}q|^2\,\mathrm{d}\mu
      +\Lambda\|q\|_{\mathscr H}^2\lesssim\delta^2.
\]
Since $D\mathcal P(0)=0$, integrating the Hessian along $\theta q$
with weights $1-\theta$ and $1$, respectively, yields
\[
 |\mathcal P(q)-\mathcal P(0)|+|\langle\mathcal G(q),q\rangle|
 \lesssim\|q\|_V^2\lesssim\delta^2 .
\]
By \eqref{strong-class}, $q\in C^2([s,T];\mathscr H)$. Hence
$I(t)=\tfrac12\|q(t)\|_{\mathscr H}^2$ satisfies
\[
 I''=\|v\|_{\mathscr H}^2-\langle\mathcal G(q),q\rangle
 =2\Delta-2(\mathcal P(q)-\mathcal P(0))-\langle\mathcal G(q),q\rangle
 =2\Delta+O(\delta^2).
\]
Taking the second difference about $t_c=(s+T)/2$ gives
\[
 \begin{aligned}
 I(s)+I(T)-2I(t_c)
 &=\int_s^T\min\{t-s,T-t\}I''(t)\,\mathrm{d}t\\
 &=\tfrac12(T-s)^2\Delta+O\big((T-s)^2\delta^2\big).
 \end{aligned}
\]
For $L=T-s$ the triangular kernel has integral $L^2/4$.
Since the left side is $O(\delta^2)$, we have
$|\Delta|\lesssim\delta^2(1+L^{-2})$. Finally,
\[
 \tfrac12\|v(t)\|_{\mathscr H}^2
 =\Delta-[\mathcal P(q(t))-\mathcal P(0)]\le|\Delta|+C\delta^2.
\]
Together with $\|q(t)\|_V\lesssim\delta$ this proves \eqref{eq:deformation-energy}.
\end{proof}

\subsection{Approximation by two fixed trajectories}\label{sec:pair}
We need two estimates for the force. For $Q,w\in E$ with
$d_{\rm def}(Q),d_{\rm def}(Q+w)\le d_0$, put
\[
 q_\theta=Q+\theta w,\qquad
 N_Q(w)=\mathcal G(Q+w)-\mathcal G(Q)-D\mathcal G(Q)w .
\]
Taylor's formula for $D\mathcal P(q_\theta)[k]$, $k\in E$, and
\eqref{eq:tube-forms} give
\begin{equation}\label{eq:mixed}
 \langle N_Q(w),k\rangle
 =\int_0^1(1-\theta)D^3\mathcal P(q_\theta)[k,w,w]\,\mathrm{d}\theta,
 \qquad
 |\langle N_Q(w),k\rangle|\le C d_{\rm def}(k)\|w\|_V^2 .
\end{equation}
For the projection onto a negative mode, use
\[
 \langle\mathcal N(Q+w)-\mathcal N(Q),\phi_j\rangle
 =\int_0^1\!\int_0^1 D^3\mathcal P(\xi q_\theta)
      [q_\theta,w,\phi_j]\,\mathrm{d}\xi\,\mathrm{d}\theta ,
\]
which follows by integrating the Hessian first along $Q+\theta w$
and then from $0$ to $q_\theta$. By symmetry we may put either
$q_\theta$ or $\phi_j\in E$ in the first slot in \eqref{eq:tube-forms}.
Thus for $f=\Gamma(\mathcal N(Q+w)-\mathcal N(Q))$,
\begin{align}
 |f|&\le C\big(d_{\rm def}(Q)+d_{\rm def}(Q+w)\big)\|w\|_V,
       \label{eq:mismatch}\\
 |f|&\le C(\|Q\|_V+\|w\|_V)\|w\|_V .\label{eq:tube-quadratic}
\end{align}

\step{Matching the endpoint amplitudes}
For a strong solution $U$ on $[s,T]$ assume
\begin{equation}\label{eq:pair-small}
 \sup_{[s,T]} d_{\rm def}(q)+\sqrt{\Delta_+}
       \le\varepsilon\le\varepsilon_0 .
\end{equation}
For $\Delta\le0$ the second term vanishes. If $T-s\ge L_0>0$,
Lemma~\ref{lem:deformation-energy} gives
$\sqrt{\Delta_+}\le C(L_0)\sup_{[s,T]}d_{\rm def}(q)$
for sufficiently small deformation.
By \eqref{eq:tube-cone}, $\sup_{[s,T]}\|U\|_X\lesssim\varepsilon$. Choose
$\varepsilon_0$ so small that both $p_uU$ and $p_sU$ take values in
$B_{r_g/2}$ throughout the interval. Fix the stable trajectory $P^s$
by the decaying amplitudes at $s$ and the unstable trajectory $P^u$
by the growing amplitudes at $T$,
\[
 P^s(s)=K^s(p_sU(s)),\qquad P^u(T)=K(p_uU(T)).
\]
The normalizations of the graphs and \eqref{eq:graph-defect} give
\[
 \begin{aligned}
 p_s(U-P^s)(s)&=0, & D_s(s)&=\|U(s)-P^s(s)\|_X,\\
 p_u(U-P^u)(T)&=0, & D_u(T)&=\|U(T)-P^u(T)\|_X .
 \end{aligned}
\]
Subtracting both trajectories in displacement and velocity, we set
\[
 Z=U-P^s-P^u,\qquad D_Z=\sup_{s\le t\le T}\|Z(t)\|_X,\qquad
 B=D_Z^2+D_s(s)^2+D_u(T)^2 .
\]

\begin{proposition}\label{prop:pair}
Assume the hypotheses of Theorem~\ref{thm:unstable} and let $U$ satisfy
\eqref{strong-class} and \eqref{eq:pair-small}. Set $\sigma=\sigma_{\min}$,
$\lambda=e^{-\sigma(T-s)}$, $x=\|U(s)\|_X$ and $y=\|U(T)\|_X$. If
$\varepsilon_0$ is sufficiently small, the following estimates hold.

\begin{enumerate}
\item With $r_-(t)=|\Phi^*q(t)|$,
\begin{equation}\label{eq:pair}
 B+|\Delta|\lesssim \inf_{s\le t\le T}\|U(t)\|_X^2
       \lesssim \Delta_++\lambda r_-(s)r_-(T).
\end{equation}
In particular, when $\Delta\le0$, the deformation bound alone gives
\begin{equation}\label{eq:strain-product}
 |\Delta|+B
       \le C e^{-\sigma(T-s)}\|q(s)\|_{\mathscr H}\|q(T)\|_{\mathscr H}.
\end{equation}

\item For either sign of $\Delta$ we have
\begin{equation}\label{eq:pair-signed}
 cB-C\lambda xy\le\Delta\le
 C\min\big\{D_s(s)^2,D_u(T)^2,\inf_{[s,T]}\|Z(t)\|_X^2\big\}+C\lambda xy .
\end{equation}
\end{enumerate}
The constants are independent of the length of the interval, the relative
sizes of $x$ and $y$, and the strong norms of $U$.
\end{proposition}

The displacement norms in \eqref{eq:strain-product} suffice to bound
the exit times. For rigidity we retain $D_u(T)^2$ in both bounds of
\eqref{eq:pair-signed}. As the last example in Subsection~\ref{sec:exit}
shows, replacing $\lambda xy$ by $\lambda r_-(s)r_-(T)$ in the upper
bound fails even for the linearized equation.

\begin{proof}
For $s\le t\le T$ define the two exponential weights
\[
 w_u(t)=e^{-\sigma(T-t)},\qquad w_s(t)=e^{-\sigma(t-s)},\qquad
 w_u(t)w_s(t)=\lambda .
\]
By \eqref{eq:decay}, time reversal and conservation of energy,
\begin{equation}\label{eq:pair-weights}
 \|P^u(t)\|_{E\times E}\lesssim y w_u(t),\qquad
 \|P^s(t)\|_{E\times E}\lesssim x w_s(t),\qquad
 \mathcal F(P^u)=\mathcal F(P^s)=0.
\end{equation}
Thus $D_Z\lesssim\varepsilon$. Decreasing $\varepsilon_0$ if necessary,
we have $d_{\rm def}\le d_0$ on each segment joining $q$ to the
displacement of either trajectory.

\step{Step 1. Comparison with one trajectory}
We claim
\begin{equation}\label{eq:unweighted}
 \sup_{[s,T]}\|U-P^u\|_X\lesssim x,\qquad
 \sup_{[s,T]}\|U-P^s\|_X\lesssim y .
\end{equation}
Write $P=P^u=(Q,V_g)$ and $W=U-P=(w,z)$. Matching gives $p_uW(T)=0$.
The linear term in the expansion of
$\Delta=\mathcal F(U)-\mathcal F(P)$ about $P$ can nevertheless
be nonzero at $T$. Set
\[
 L=D\mathcal F(P)[W]=\langle V_g,z\rangle+\langle\mathcal G(Q),w\rangle,
 \qquad J_{\rm rel}=\Delta-L .
\]
We estimate the change in $L$ from $s$. Since
$w_t=z$, $z_t=-\mathcal G(Q+w)+\mathcal G(Q)$ and
$\partial_tV_g=-\mathcal G(Q)$, the terms
$\langle\partial_tV_g,z\rangle$ and $\langle\mathcal G(Q),w_t\rangle$
cancel. Symmetry of the Hessian gives
\[
 \begin{aligned}
 L'&=-\langle V_g,\mathcal G(Q+w)-\mathcal G(Q)\rangle
                  +D^2\mathcal P(Q)[V_g,w]\\
   &=-\langle N_Q(w),V_g\rangle,\qquad
 |L'|\lesssim y w_u\|W\|_X^2
 \end{aligned}
\]
by \eqref{eq:mixed} and \eqref{eq:pair-weights}. Of the two
velocities only $V_g$ enters this bound through its deformation
norm. Taylor's formula gives
\[
 J_{\rm rel}=\tfrac12\|z\|_{\mathscr H}^2+
 \int_0^1(1-\theta)D^2\mathcal P(Q+\theta w)[w,w]\,\mathrm{d}\theta.
\]
Set $\alpha_u=p_uW$, $\alpha_s=p_sW$. Since $\Phi^*w=\alpha_u+\alpha_s$,
\eqref{eq:tube-forms} and \eqref{reflected-equivalence} yield
\begin{equation}\label{eq:relative-bounds}
 |J_{\rm rel}|\lesssim\|W\|_X^2,\qquad
 c\|W\|_X^2\le J_{\rm rel}+C(|\alpha_u|^2+|\alpha_s|^2).
\end{equation}
By \eqref{eq:modal-ode} and \eqref{eq:mismatch},
\[
 \alpha_u'=S\alpha_u+f,\qquad \alpha_s'=-S\alpha_s-f,\qquad
 f=\Gamma(\mathcal N(q)-\mathcal N(Q)),\qquad |f|\lesssim\varepsilon\|W\|_X.
\]
With $\alpha_u(T)=0$ and $|\alpha_s(s)|\lesssim\|W(s)\|_X$ we obtain
\[
 \alpha_u(t)=-\int_t^T e^{-S(\tau-t)}f(\tau)\,\mathrm{d}\tau,\qquad
 \alpha_s(t)=e^{-S(t-s)}\alpha_s(s)-\int_s^t e^{-S(t-\tau)}f(\tau)\,\mathrm{d}\tau.
\]
Let $R_0=\sup_{[s,T]}\|W\|_X$. Since
$\|e^{-S\theta}\|\le e^{-\sigma\theta}$ for $\theta\ge0$,
\[
 \sup_{[s,T]}(|\alpha_u|+|\alpha_s|)\le |\alpha_s(s)|+
            2\sigma^{-1}\sup_{[s,T]}|f|
 \lesssim\|W(s)\|_X+\varepsilon R_0 .
\]
Integrating $J_{\rm rel}'=-L'$ from $s$ and using
$\int_s^T w_u\,\mathrm{d}t\le1/\sigma$ in \eqref{eq:relative-bounds} gives
\[
 R_0^2\le C\|W(s)\|_X^2+C(y+\varepsilon^2)R_0^2 .
\]
Since $y\lesssim\varepsilon$, we can choose $\varepsilon_0$ so that
$C(y+\varepsilon^2)\le1/2$. Thus $R_0\lesssim\|W(s)\|_X$. To estimate
$\|W(s)\|_X$ in terms of $x$, we use $P(s)=K(p_uP(s))$ and the formula for
$\alpha_u(s)$ to obtain
\[
 \|P(s)\|_X\lesssim |p_uP(s)|\le |p_uU(s)|+|\alpha_u(s)|
                                      \lesssim x+\varepsilon R_0 .
\]
Hence $R_0\le Cx+C\varepsilon R_0$. Choosing $C\varepsilon_0\le1/2$ proves
the first estimate in \eqref{eq:unweighted}. For the second, apply the first
to $(q(s+T-t),-v(s+T-t))$, whose growing amplitude at $T$ is $p_sU(s)$.

At the opposite endpoints, \eqref{eq:unweighted} and
\eqref{eq:pair-weights} give
\begin{equation}\label{eq:pair-tails}
 \|P^u(s)\|_X\lesssim\min\{x,\lambda y\},\qquad
 \|P^s(T)\|_X\lesssim\min\{y,\lambda x\}.
\end{equation}
In particular both squared norms are $O(\lambda xy)$.

\step{Step 2. Comparison at an intermediate time}
Fix $\tau\in[s,T]$. Apply the first estimate in \eqref{eq:unweighted} on
$[\tau,T]$ and the second on $[s,\tau]$. Since the matching times $T$ and $s$
are unchanged, these estimates involve the same trajectories $P^u,P^s$ as on
$[s,T]$. Thus
\begin{equation}\label{eq:split-orbits}
 \sup_{[\tau,T]}\|U-P^u\|_X+
 \sup_{[s,\tau]}\|U-P^s\|_X\lesssim\|U(\tau)\|_X.
\end{equation}
If either subinterval reduces to a point, the corresponding estimate follows
from local Lipschitz continuity of the graph map. In particular,
$\|P^u(\tau)\|_X+\|P^s(\tau)\|_X\lesssim\|U(\tau)\|_X$. Applying
\eqref{eq:decay} backwards to $P^u$ and forwards to $P^s$ from $\tau$, we
obtain
\[
 \sup_{[s,\tau]}\|P^u\|_X+\sup_{[\tau,T]}\|P^s\|_X
 \lesssim |p_uP^u(\tau)|+|p_sP^s(\tau)|\lesssim\|U(\tau)\|_X.
\]
Together with \eqref{eq:split-orbits} these bounds give
$D_Z\lesssim\|U(\tau)\|_X$. Evaluating \eqref{eq:split-orbits} at $T$ and $s$
gives the same bound for $D_u(T)$ and $D_s(s)$. By \eqref{energy-expansion},
\[
 B+|\Delta|\lesssim\|U(\tau)\|_X^2 .
\]

\step{Step 3. The product of the endpoint amplitudes}
For $\alpha_u=p_u(U-P^u)$ the terminal condition $\alpha_u(T)=0$, the formula in
Step~1 and \eqref{eq:split-orbits} give
\[
 |\alpha_u(\tau)|\le C\varepsilon\int_\tau^T
    e^{-\sigma(t-\tau)}\|U(t)-P^u(t)\|_X\,\mathrm{d}t
 \lesssim\varepsilon\|U(\tau)\|_X .
\]
Reversing time on $[s,\tau]$ gives
$|p_s(U-P^s)(\tau)|\lesssim\varepsilon\|U(\tau)\|_X$.
Adding the two modal identities and using \eqref{eq:pair-weights}
yields
\[
 r_-(\tau)\le |p_uP^u(\tau)|+|p_sP^s(\tau)|
           +C\varepsilon\|U(\tau)\|_X
 \lesssim y w_u(\tau)+x w_s(\tau)+\varepsilon\|U(\tau)\|_X.
\]
Consequently \eqref{eq:tube-cone} implies
\[
 \|U(\tau)\|_X^2
 \le C\big(\Delta_++y^2 w_u(\tau)^2+x^2 w_s(\tau)^2\big)
                +C\varepsilon^2\|U(\tau)\|_X^2 .
\]
Take $C\varepsilon_0^2\le1/2$ and use \eqref{eq:tube-cone} again at
$s,T$. Since $w_u,w_s\le1$, we find
\begin{equation}\label{eq:two-weights}
 \|U(\tau)\|_X^2\lesssim
 \Delta_++r_-(T)^2 w_u(\tau)^2+r_-(s)^2 w_s(\tau)^2 .
\end{equation}
If $w_u(\tau)r_-(T)=w_s(\tau)r_-(s)$ for some $\tau$, then each of the last two
terms equals $\lambda r_-(s)r_-(T)$ since $w_u w_s=\lambda$. Otherwise,
$r_-(s)<\lambda r_-(T)$ or $r_-(T)<\lambda r_-(s)$. Applying
\eqref{eq:tube-cone} at the endpoint with the smaller projection gives
\[
 \inf_{[s,T]}\|U\|_X^2\lesssim\Delta_++\min\{r_-(s)^2,r_-(T)^2\}
 \le\Delta_++\lambda r_-(s)r_-(T).
\]
This proves \eqref{eq:pair} even if an endpoint amplitude vanishes. Since
$r_-\le\ell$, we also obtain \eqref{eq:strain-product}.

\step{Step 4. Upper and lower bounds for the energy difference}
By \eqref{eq:pair}, $B\lesssim\Delta+\lambda xy$ for $\Delta\ge0$, whereas
$B+|\Delta|\lesssim\lambda xy$ for $\Delta<0$. This gives the lower bound in
\eqref{eq:pair-signed} for both signs. For the upper bound we integrate the
derivatives of the first variations $L_j=D\mathcal F(P^j)[U-P^j]$ from
opposite ends of the interval.

Since $D\mathcal F(0)=0$, integrating the Hessian gives
$|D\mathcal F(P)[W]|\lesssim\|P\|_X\|W\|_X$. At the opposite endpoints
\eqref{eq:pair-tails} yields
\[
 |L_u(s)|+|L_s(T)|\lesssim
 2\lambda xy+\|P^u(s)\|_X^2+\|P^s(T)\|_X^2
 \lesssim\lambda xy .
\]
Insert $U-P^u=Z+P^s$ and $U-P^s=Z+P^u$ in the derivative
identity of Step~1. Then
\[
 |L_u'|\lesssim y w_u(D_Z^2+x^2w_s^2),\qquad
 |L_s'|\lesssim x w_s(D_Z^2+y^2w_u^2).
\]
We integrate the first inequality from $s$ and the second from $T$.
Since $w_u w_s^2=\lambda w_s$, $w_s w_u^2=\lambda w_u$ and
$\int_s^T(w_u+w_s)\,\mathrm{d}t\le2/\sigma$, we obtain
\begin{equation}\label{eq:pair-linear}
 \sup_{[s,T]}(|L_u|+|L_s|)
 \lesssim\lambda xy+(x+y)(D_Z^2+\lambda xy)
 \lesssim\lambda xy+\varepsilon D_Z^2 .
\end{equation}
We now identify the energy of the remainder. Put
$P=P^u+P^s$ and $\mathfrak h=D^2\mathcal F(0)$. We claim
\begin{equation}\label{eq:pair-energy}
 \left|\Delta-\tfrac12\mathfrak h[Z(t),Z(t)]\right|
 \lesssim\lambda xy+\varepsilon D_Z^2,\qquad s\le t\le T .
\end{equation}
Indeed, $P^u$ and $P^s$ have zero excess energy. The displacements
on the rectangle $\theta P^u+\eta P^s$ and on the segment
$P+\theta Z=(1-\theta)P+\theta U$, $0\le\theta,\eta\le1$, have
deformation $O(\varepsilon)$ by \eqref{eq:pair-weights} and subadditivity.
Take $\varepsilon_0$ small enough to apply \eqref{eq:tube-forms}
on both sets. Integrating the mixed derivatives of $\mathcal F$
and $D\mathcal F$ over the rectangle gives
\[
 \begin{aligned}
 |\mathcal F(P)|&\lesssim\|P^u\|_X\|P^s\|_X\lesssim\lambda xy,\\
 |(D\mathcal F(P)-D\mathcal F(P^u)-D\mathcal F(P^s))[Z]|
 &\lesssim\|P^u\|_{E\times E}\|P^s\|_X\|Z\|_X\lesssim\lambda xyD_Z .
 \end{aligned}
\]
Here $D\mathcal F(0)=0$, and we used \eqref{eq:tube-forms} with
the displacement of $P^u$ in the first slot, then \eqref{eq:pair-weights}.
For $\{j,k\}=\{u,s\}$ we have
$D\mathcal F(P^j)[Z]=L_j-D\mathcal F(P^j)[P^k]=L_j+O(\lambda xy)$.
Taylor's formula on the segment $P+\theta Z$ therefore yields
\[
 \Delta=\mathcal F(P)+D\mathcal F(P)[Z]
                  +\tfrac12\mathfrak h[Z,Z]+O(\varepsilon D_Z^2),
\]
which proves \eqref{eq:pair-energy} by \eqref{eq:pair-linear}.

Finally, \eqref{eq:relative-bounds} at the matching times gives
$|\Delta-L_s(s)|\lesssim D_s(s)^2$ and
$|\Delta-L_u(T)|\lesssim D_u(T)^2$. Together with
\eqref{eq:pair-linear} and \eqref{eq:pair-energy}, this gives
\[
 \Delta\le C_1\min\big\{D_s(s)^2,D_u(T)^2,\|Z(t)\|_X^2\big\}
      + C_1\lambda xy+C_2\varepsilon D_Z^2 .
\]
By the lower bound, $C_2\varepsilon D_Z^2\le
(C_2\varepsilon/c)(\Delta+C\lambda xy)$. Choose
$C_2\varepsilon_0/c\le1/2$. Subtracting $(C_2\varepsilon/c)\Delta$,
dividing by $1-C_2\varepsilon/c$ and taking the infimum over $t$
gives the upper bound in \eqref{eq:pair-signed}.
\end{proof}

\subsection{Energy rigidity}\label{sec:rigidity}
We first isolate the dependence on the length of the interval.

\begin{proposition}\label{prop:window}
Let $U$ be a strong solution on $[s,T]$. Suppose that
$\sup_{[s,T]}d_{\rm def}(q)+\sqrt{\Delta_+}\le\delta\le\varepsilon_0$.
Then for $s\le t\le T$,
\begin{equation}\label{eq:window}
 cD_u(t)^2-C\delta^2e^{-\sigma_{\min}(t-s)}
 \le\Delta\le CD_u(t)^2+C\delta^2e^{-\sigma_{\min}(t-s)}.
\end{equation}
Moreover, $D_u(t)\sim\operatorname{dist}_X(U(t),\mathcal W^u)$. For $D_s(t)$
the same estimate holds with $T-t$ in place of $t-s$. The two trajectories in
Proposition~\ref{prop:pair} also satisfy
\[
 D_Z^2\le C(\Delta_++\delta^2e^{-\sigma_{\min}(T-s)}).
\]
\end{proposition}
\begin{proof}
By \eqref{eq:tube-cone}, $\sup_{[s,T]}\|U\|_X\lesssim\delta$. In
\eqref{eq:pair-signed} on $[s,t]$, the endpoint product is at most
$C\delta^2e^{-\sigma_{\min}(t-s)}$. Retaining the term $D_u(t)^2$ in both
bounds gives \eqref{eq:window}. The comparison with the distance follows from
\eqref{eq:chart-distance}, and time reversal gives the stable estimate. The
last bound follows from \eqref{eq:pair} on $[s,T]$.
\end{proof}

By \eqref{eq:strain-def} and \eqref{energy-expansion}, the same estimates
hold with adjusted constants if $\sup_{[s,T]}\|U\|_{E\times E}\le\delta$ for
sufficiently small $\delta$. When $T-s\ge L_0>0$,
Lemma~\ref{lem:deformation-energy} shows that $\sup d_{\rm def}(q)\le\delta$
suffices, with constants depending on $L_0$.

\begin{proof}[Proof of Theorem~\ref{thm:unstable}]
Take $\mathcal W^u=K(B_{r_g})$ as in Subsection~\ref{sec:pairings}.
Theorem~\ref{thm:graph} gives $DK(0)a=(\Phi a,\Phi Sa)$ and
$p_uK(a)=a$, so $K$ is an embedding. Proposition~\ref{prop:trajectories}
gives backward invariance and forward invariance while the parameter
remains in $B_{r_g}$. Local uniqueness follows from
Lemma~\ref{lem:uniqueness}\textup{(i)}. For $U(0)=K(a_0)$,
\eqref{eq:decay} and \eqref{modal-coordinates} give
\begin{equation}\label{energy-automatic-decay}
 \|U(t)\|_{E\times E}\le C|a_0|e^{\sigma_{\min}t}
       \le C'\|U(0)\|_X e^{\sigma_{\min}t},\qquad t\le0 .
\end{equation}

\step{Passage to the negative half-line}
Let $U$ be a strong solution with $\sup_{t\le0}d_{\rm def}(q(t))\le\delta\le d_0$.
Apply Lemma~\ref{lem:deformation-energy} on each unit interval to get
$\sqrt{|\Delta|}+\sup_{t\le0}\|U(t)\|_X\le C_0\delta$.
Choose $(1+C_0)\delta\le\varepsilon_0$ and
$\|p_u\|_{X\to\R^m} C_0\delta<r_g/2$.
For fixed $t\le0$, \eqref{eq:window} on $[s,t]$ now gives
\[
 cD_u(t)^2\le\Delta\le CD_u(t)^2
\]
on letting $s\to-\infty$. Indeed, $K(p_uU(t))$ is independent of
$s$ and the interaction term is bounded by
$C\delta^2e^{-\sigma_{\min}(t-s)}$. Now \eqref{eq:chart-distance}
gives \eqref{eq:ancient-distance}.

If $\Delta=0$, then $U(t)=K(a(t))$ with $a(t)=p_uU(t)$ for every
$t\le0$. The equality in $X$ holds also in $E\times E$ by injectivity
of the embedding. By \eqref{eq:modal-ode},
$a'=Sa+\Gamma\mathcal N(Q(a))=\mathfrak r(a)$, so uniqueness for the
reduced equation gives $U=U_{p_uU(0)}$. Exponential convergence
follows from \eqref{energy-automatic-decay}. Conversely, convergence
in $E\times E$ implies $\Delta=0$ by energy conservation and
\eqref{energy-expansion}, and every point on $\mathcal W^u$ has
zero excess energy by Subsection~\ref{sec:pairings}. Time reversal
gives the corresponding result on $[0,\infty)$ with $\mathcal W^s$
in place of $\mathcal W^u$.
\end{proof}

\begin{corollary}\label{prop:decay}
If a strong solution satisfies $\sup_{t\in\R}d_{\rm def}(q(t))\le\delta$
with $\delta$ as above, then
\begin{equation}\label{eq:entire-energy}
 c\|U(t)\|_X^2\le\Delta\le C\|U(t)\|_X^2,\qquad t\in\R .
\end{equation}
In particular the only such solution at the energy of the star is
the star itself.
\end{corollary}
\begin{proof}
The preceding unit interval bound holds on $\R$ and
Theorem~\ref{thm:unstable}\textup{(ii)} gives $\Delta_+=\Delta$.
At fixed $t$ take $\tau=t$ in \eqref{eq:two-weights} and let
$s\to-\infty$ and $T\to\infty$. The two endpoint terms vanish,
giving the lower bound. The upper bound follows from
\eqref{energy-expansion}.
\end{proof}

\subsection{Exit times and the size of the remainder}\label{sec:exit}
Below the stellar energy we refine Corollary~\ref{cor:low-energy-exit} by
bounding the two exit times separately in terms of the initial displacement.
Proposition~\ref{prop:directed} sharpens the displacement estimate in
one time direction. At the stellar energy the bounds involve the
distances to the two manifolds.

\begin{corollary}\label{cor:strain-escape}
Assume the hypotheses of Theorem~\ref{thm:unstable} and let $U$ be a strong
solution with $\Delta\le0$. Use the matching errors in
\eqref{eq:graph-defect} and the distances in \eqref{eq:chart-distance}.
Retain $\ell(t)=\|q(t)\|_{\mathscr H}$ from Subsection~\ref{sec:deform}
and set $\sigma=\sigma_{\min}$. There
exist $c,C,\delta_d>0$ such that for every $0<\delta\le\delta_d$ the
following assertions hold.

\begin{enumerate}
\item If $d_{\rm def}(q)\le\delta$ on $[s,T]$, then $D_u,D_s$ are defined
throughout this interval and, for $s\le t\le T$,
\[
 D_u(t)^2\le C\ell(s)\ell(t)e^{-\sigma(t-s)},\qquad
 D_s(t)^2\le C\ell(t)\ell(T)e^{-\sigma(T-t)} .
\]
In particular, at $\Delta=0$,
\begin{equation}\label{eq:strain-directed}
 d_X^u(t)\le D_u(t)\le C\delta e^{-\sigma(t-s)/2},\qquad
 d_X^s(t)\le D_s(t)\le C\delta e^{-\sigma(T-t)/2}.
\end{equation}

\item Suppose that $I$ is an open interval of existence containing zero and
$d_{\rm def}(q(0))<\delta$. Let $(-\tau_-,\tau_+)$ be the connected component
of $\{t\in I:d_{\rm def}(q(t))<\delta\}$ containing zero. If $\Delta<0$, then
\begin{equation}\label{eq:strain-lifetime}
 \tau_\pm\le\frac1\sigma\log\frac{C\delta\ell(0)}{|\Delta|},
 \qquad
 \ell(t)\ge\frac{c|\Delta|}{\ell(0)}e^{\sigma|t|}
 \quad(-\tau_-<t<\tau_+).
\end{equation}
At each endpoint belonging to $I$ we have $d_{\rm def}=\delta$.

\item Under the interval and initial smallness assumptions of
\textup{(ii)}, suppose $\Delta=0$. Each of the following bounds
holds whenever its denominator is positive.
\[
 \tau_+\le \frac2\sigma\log\frac{C\delta}{d_X^s(0)},\qquad
 \tau_-\le \frac2\sigma\log\frac{C\delta}{d_X^u(0)}.
\]
\end{enumerate}
\end{corollary}

\begin{proof}
Take $\delta_d\le\varepsilon_0$ in Proposition~\ref{prop:pair}. Apply
\eqref{eq:strain-product} on $[s,t]$ and $[t,T]$, retaining $D_u(t)^2$ and
$D_s(t)^2$, respectively. The matched graph points are those in
\eqref{eq:graph-defect} since they depend only on $U(t)$. Taking
square roots and using $\ell\le\delta\|r_*\|_{\mathscr H}$ and
\eqref{eq:chart-distance} gives \eqref{eq:strain-directed}.

If $\Delta<0$, then $\ell(0)>0$ by \eqref{eq:tube-cone}. Applying
\eqref{eq:strain-product} between $0$ and $t$ for $t\in(-\tau_-,\tau_+)$, we
obtain
\[
 |\Delta| e^{\sigma|t|}\le C\ell(0)\ell(t)
 \le C\delta\|r_*\|_{\mathscr H}\ell(0).
\]
The first inequality gives the displacement bound in
\eqref{eq:strain-lifetime}. Taking logarithms and letting $t\uparrow\tau_+$
or $t\downarrow-\tau_-$ gives the two time bounds. The endpoint assertion
follows by continuity. These estimates do not exclude a later return.

For $\Delta=0$, evaluate \eqref{eq:strain-directed} at $t=0$ and take the
same limits. The two distances at time zero are independent of the interval.
\end{proof}

At the stellar energy an initial state off both manifolds has finite
$\tau_-$ and $\tau_+$. On $\mathcal W^u$, \eqref{eq:decay} gives $d_{\rm
def}(q(t))<\delta$ throughout the past if $|a_0|\le c_0\delta$ with $c_0$
small. By \eqref{eq:parameter-growth}, for $a_0\ne0$ we have
$|a(t)|\ge|a_0|e^{3\sigma_{\min}t/4}$ for forward times in the chart.
Also $d_{\rm def}(Q(a))\gtrsim|\Phi^* Q(a)|\ge|a|/2$ since
$\Phi^*Q(a)=a+O(|a|^2)$, after decreasing $r_g$. Thus for sufficiently
small $\delta_d$ the trajectory reaches
the threshold before leaving the chart. Time reversal gives the assertion on
$\mathcal W^s$. Any strong solution through the same point agrees with the
graph trajectory on their common interval of existence. Indeed, the set of
times at which the two solutions agree is relatively closed. At any such time
both states have norm below $\delta_\beta/2$ by the choice of $r_g$. Strong
continuity and Lemma~\ref{lem:uniqueness}\textup{(i)} make this set
relatively open.

For $\Delta<0$ the bound on $\ell(t)$ allows an initial decrease when
$|\Delta|/\ell(0)^2$ is small. If $|\Delta|\sim\ell(0)^2$, both times
$\tau_\pm$ are bounded by $\sigma^{-1}\log(C\delta/\ell(0))$. The linear
solution in the slowest mode with zero initial velocity has amplitude
proportional to $\cosh(\sigma t)$ and exhibits the same logarithmic time
scale.

\step{The exponents in the linear problem}
Consider orthonormal displacement modes with eigenvalues
$-\sigma^2$ and $\nu^2$, where $\sigma=\sigma_{\min}$ and $\nu>0$.
Write their coefficients as $g+h$ and $\zeta$, with
$\dot g=\sigma g$, $\dot h=-\sigma h$, $\ddot\zeta=-\nu^2\zeta$.
Since $\dot g\dot h-\sigma^2gh=-2\sigma^2gh$, on $[s,t]$ we have
\[
 \Delta_{\rm lin}=\tfrac12(\dot\zeta^2+\nu^2\zeta^2)
          -2\sigma^2g(t)h(s)e^{-\sigma(t-s)} .
\]
Take $g(t)=h(s)=\varepsilon$ and $\Delta_{\rm lin}=0$.
The square of the distance at $t$ to the linear
unstable space is comparable to
\[
 |h(t)|^2+\dot\zeta(t)^2+\nu^2\zeta(t)^2
 =\varepsilon^2 e^{-2\sigma(t-s)}
     +4\sigma^2\varepsilon^2 e^{-\sigma(t-s)} .
\]
Indeed, on the span of the growing modes, the chosen decaying mode
and the oscillator we may use an equivalent diagonal modal norm.
Minimizing over the unstable subspace removes the growing components.
The oscillation makes the squared distance comparable to
$\varepsilon^2e^{-\sigma(t-s)}$. After
subtraction of both matched trajectories the remaining oscillation
has norm comparable to $|\varepsilon|e^{-\sigma(t-s)/2}$.

For a nonzero pure oscillation, $r_-\equiv0$ and
$\Delta_{\rm lin}>0$, which explains the term $\Delta_+$ in
\eqref{eq:pair}. To see why \eqref{eq:pair-signed} uses the full
endpoint norms, fix $s<t$ and consider the linear solution
$q(\tau)=\alpha\sinh(\sigma(\tau-s))\phi_j$ with $\sigma_j=\sigma$.
On this fixed interval,
$\sup_{[s,t]}\|(q,q_t)\|_X\le C|\alpha|e^{\sigma(t-s)}\to0$
as $\alpha\to0$. Yet $q(s)=0$ and
$\Delta_{\rm lin}=\alpha^2\sigma^2/2>0$ for $\alpha\ne0$.
The two matched trajectories sum to the solution, so $Z\equiv0$.
Replacing the endpoint product in the upper bound by $r_-(s)r_-(t)$
would therefore give $\Delta_{\rm lin}\le0$.

\subsection{Eulerian reconstruction and the physical vacuum}\label{sec:eulerian}
For a graph trajectory write $R=r_*+q$. By $R_\mu>0$ in the
interior, \eqref{intro-radius} defines the density
$\rho(t,R(t,\mu))=\rho_R(t,\mu)$, and the radial velocity is
$u_{\rm rad}(t,R(t,\mu))=R_t(t,\mu)$.

\begin{corollary}\label{cor:reconstruction}
For each $a_0\in B_{r_g}$ the following statements hold for $t\le0$.

\begin{enumerate}
\item The Eulerian fields solve \eqref{eulerian-mass} inside the gas, and
Poisson's equation holds on $\R^3$. The extensions of the density and
momentum by zero satisfy the conservation laws in the sense of distributions.

\item The free surface moves with the gas and satisfies
\[
 R_{\rm surf}'(t)=u_{\rm rad}(t,R_{\rm surf}(t)),\qquad
 0<-\partial_rP'(\rho)\big|_{r=R_{\rm surf}(t)^-}<\infty .
\]

\item Mass and energy are constant, with
\[
 4\pi\int_0^{R_{\rm surf}(t)}\rho(t,r)r^2\,\mathrm{d}r=M,\qquad
 \mathscr E(R,R_t)=\mathscr E(r_*,0).
\]
\end{enumerate}
\end{corollary}
\begin{proof}
By Proposition~\ref{prop:trajectories}, $q\in C^\infty((-\infty,0];E)$.
Thus Proposition~\ref{prop:regularity} applies to $R$. The energy
identity follows by letting $t\to-\infty$ in \eqref{energy-conserved}
and using \eqref{eq:decay} and \eqref{energy-expansion}.

\step{The center and the gravitational field}
At the center, $R=zA(t,z)$ with $A>0$ smooth and even in $z$ by
Proposition~\ref{prop:regularity}. The inverse of $z\mapsto zA(t,z)$
is smooth and odd near zero. Hence $\rho=\frac{3M}{4\pi A^2(A+zA_z)}$
is even in $r$ and $u_{\rm rad}=zA_t$ is odd there. The radial density and
the vector field $\mathbf u=u_{\rm rad}(t,r)\frac{x}{r}$ extend smoothly
across $x=0$.

Extend $\rho$ by zero past $R_{\rm surf}(t)$ and set
\[
 m(t,r)=4\pi\int_0^r\rho(t,s)s^2\,\mathrm{d}s,\qquad
 \Psi(t,r)=-G\int_r^\infty\frac{m(t,s)}{s^2}\,\mathrm{d}s.
\]
Changing variables gives $m(t,R(t,\mu))=\mu$ and $\Psi(t,r)=-\frac{GM}{r}$
for $r\ge R_{\rm surf}(t)$. In particular, $\Psi$ and $\Psi_r$ are continuous
across the boundary. At the center, $m(t,r)=O(r^3)$ gives $\Psi_r=O(r)$, so
the identity $(r^2\Psi_r)_r=4\pi G r^2\rho$ produces no point mass at the
origin.

\step{Conservation laws across the moving surface}
Changing variables and differentiating $\log \rho_R$ give
\[
 4\pi\int_0^{R(t,M)}\rho(t,r)r^2\,\mathrm{d}r=M,
 \qquad
 \frac{\partial_t\rho_R}{\rho_R}
 =-\frac{2R_t}{R}-\frac{R_{t\mu}}{R_\mu}
 =-\left(\frac{2u_{\rm rad}}{r}+\partial_r u_{\rm rad}\right)_{r=R(t,\mu)}.
\]
For the momentum equation we use
\[
 \begin{aligned}
 (\partial_t+u_{\rm rad}\partial_r)u_{\rm rad}\big|_{r=R(t,\mu)}&=R_{tt}(t,\mu),\\
 (\rho^{-1}P_r)\big|_{r=R(t,\mu)}&=4\pi R^2P_\mu,\\
 \Psi_r(t,R(t,\mu))&=\frac{G\mu}{R^2}.
 \end{aligned}
\]
Substituting into \eqref{intro-radius} yields, in the gas,
\[
 \rho_t+r^{-2}\partial_r(r^2\rho u_{\rm rad})=0,\qquad
 \partial_t u_{\rm rad}+u_{\rm rad}\partial_r u_{\rm rad}
   +\rho^{-1}P_r+\Psi_r=0,\qquad
 r^{-2}\partial_r(r^2\Psi_r)=4\pi G\rho.
\]
At the moving surface $R_{\rm surf}'=u_{\rm rad}(t,R_{\rm surf})$ and $P(\rho(t,R_{\rm
surf}))=0$. Let $\varphi$ and $\mathbf v$ be smooth scalar and vector test
functions compactly supported in $\R^3\times(-\infty,0)$. On
$D_\varepsilon(t)=\{|x|<R_{\rm surf}(t)-\varepsilon\}$ integrate the two
conservation laws by parts. The boundary has outward normal $\mathbf n=x/r$
and normal speed $R_{\rm surf}'$. Thus
\[
 \begin{aligned}
 &\int\!\!\int_{D_\varepsilon(t)}
 \Big\{\rho(\partial_t+\mathbf u\cdot\nabla)\varphi
  +\rho\mathbf u\cdot(\partial_t+\mathbf u\cdot\nabla)\mathbf v
  +P\,\operatorname{div}\mathbf v-\rho\nabla\Psi\cdot\mathbf v\Big\}
       \,\mathrm{d}x\,\mathrm{d}t\\
 &\qquad=\int\!\!\int_{\partial D_\varepsilon(t)}
 \Big\{\rho(u_{\rm rad}-R_{\rm surf}')(\varphi+\mathbf u\cdot\mathbf v)
       +P\,\mathbf n\cdot\mathbf v\Big\}\,\mathrm{d}S\,\mathrm{d}t .
 \end{aligned}
\]
By \eqref{eq:radius-volterra}, $R_{\rm surf}(t)-R\sim y^2$. Thus on
$\partial D_\varepsilon(t)$,
\[
 \rho=y^{d-2}\varrho\lesssim\varepsilon^{(d-2)/2},
 \qquad P=y^d\Pi_d(y,\varrho)\lesssim\varepsilon^{d/2}.
\]
The surface areas, $R_{\rm surf}'$, $\mathbf u$ and $\nabla\Psi$ are bounded
on the time support of the test functions. Hence the boundary integral is
$O(\varepsilon^{(d-2)/2})$. Dominated convergence in the volume integrals
proves the distributional equations for the zero extensions of density and
momentum.

\step{The normal derivative of the squared sound speed}
Near $y=0$ we have $\rho_R=y^{d-2}\varrho$ and $R_y=-y\ell$. Using the
expansion in Proposition~\ref{prop:regularity} to order four with two
conormal derivatives, we obtain
\[
 \begin{aligned}
 R&=R_{\rm surf}(t)+c_{0,2}(t)y^2+c_{0,3}(t)y^3+O(y^4),\\
 \ell&=-2c_{0,2}(t)-3c_{0,3}(t)y+O(y^2),\qquad \ell_y=O(1).
 \end{aligned}
\]
Since $\ell$ is bounded away from zero, both $\varrho=\frac{dM}{4\pi
R^2\ell}$ and $\varrho_y$ are bounded. Denoting the limit at $y=0$ by a
subscript $b$, we obtain
\[
 \begin{aligned}
 P'(\rho_R)&=y^2\varrho^{\frac{2}{d-2}}
              F\bigl(y\varrho^{\frac{1}{d-2}}\bigr),\\
 -\partial_r P'(\rho)\big|_{r=R_{\rm surf}(t)^-}
 &=\lim_{y\downarrow0}\frac{\partial_y P'(\rho_R)}{y\ell}
   =\frac{2F(0)}{\ell_b}\varrho_b^{\frac{2}{d-2}}>0.
 \end{aligned}
\]
By Lemma~\ref{lem:equilibrium}, $h(\rho_*)=\frac{d-2}{2}F(0)
y^2\varrho_*^{\frac{2}{d-2}}+O(y^3)$ at equilibrium, where the derivative of
the remainder is $O(y^2)$. Since $-h_*'(R_b)=\frac{GM}{R_b^2}$, the
equilibrium value of $-\partial_r P'(\rho)$ at the surface is
$\frac{2GM}{(d-2)R_b^2}$. Put $A=R/r_*$ and $B=R_\mu/(r_*)_\mu=\ell/\ell_*$
as in Lemma~\ref{lem:forms}. Then $\varrho/\varrho_*=1/(A^2B)$, so with
$\partial_R=R_\mu^{-1}\partial_\mu$ we obtain
\begin{equation}\label{vacuum-slope}
 -\partial_R P'(\rho_R)\big|_{R=R(t,M)}
 =\frac{2GM}{(d-2)r_*(M)^2}\,
       A_b^{-\frac{4}{d-2}}B_b^{-\frac{d}{d-2}}>0.
\end{equation}
This proves the physical vacuum condition.
\end{proof}

\section{Surface observations and the two ancient orbits}\label{sec:one-mode}
\subsection{Recovery on the unstable graph}
For a trajectory $U_{a_0}(t)=K(a(t;a_0))$ write
$X_s(t;a_0)=Q(a(t;a_0))(M)$ for the surface displacement.

\begin{proposition}\label{prop:samples}
Fix $\tau>0$. Both maps
\[
 \mathcal O_\tau(a_0)=\big(X_s(-k\tau;a_0)\big)_{k=0}^{m-1},
 \qquad
 \mathcal J(a_0)=\big(\partial_t^kX_s(0;a_0)\big)_{k=0}^{m-1}
\]
are real analytic local diffeomorphisms at zero.
For either map $\mathcal O$ and all sufficiently small $a,\widetilde a$,
\[
 |\mathcal O(a)-\mathcal O(\widetilde a)|\sim |a-\widetilde a|
 \sim\|K(a)-K(\widetilde a)\|_{E\times E}.
\]
For $\mathcal O_\tau$ the neighborhood of zero and the comparison
constants may depend on $\tau$.
\end{proposition}
\begin{proof}
Since $\varsigma(1)=1$, the trace at $M$ is continuous on $E$. By
Proposition~\ref{prop:trajectories}, $X_s(t;\cdot)$ and all its time
derivatives are analytic on a common ball for $t\le0$. Since $D\mathfrak
r(0)=S$ and $DQ(0)=\Phi$,
\[
 D_{a_0}X_s(t;0)h=(\Phi e^{St}h)(M)
       =\sum_{j=1}^m\phi_j(M)e^{\sigma_jt}h_j.
\]
The two Jacobians at zero therefore have entries
$\phi_j(M)\zeta_j^k$, $0\le k<m$, where
$\zeta_j=e^{-\tau\sigma_j}$ for $\mathcal O_\tau$ and
$\zeta_j=\sigma_j$ for $\mathcal J$. In either case the determinant is
\[
 \prod_{j=1}^m\phi_j(M)\prod_{1\le i<j\le m}(\zeta_j-\zeta_i)\ne0
\]
by Lemma~\ref{lem:trace}. The analytic inverse function theorem now applies
to both maps.

For either map let $A=D\mathcal O(0)$ and
$\eta=\|A^{-1}\|^{-1}$. On a ball where $\|D\mathcal O-A\|\le\eta/2$
and $DK$ is bounded, integration along the segment from $\widetilde a$
to $a$ gives
\[
 |\mathcal O(a)-\mathcal O(\widetilde a)-A(a-\widetilde a)|
 \le\tfrac\eta2|a-\widetilde a|,\qquad
 \|K(a)-K(\widetilde a)\|_{E\times E}\lesssim|a-\widetilde a|.
\]
Since $|Ah|\ge\eta|h|$ and $p_uK(a)=a$ with $p_u$ bounded, the
claimed comparisons follow.
\end{proof}

For $m=1$, a single measurement $\xi=X_s(0;a_0)$ gives
$a_0=\xi/\phi_1(M)+O(\xi^2)$. Thus $U(0)=K(a_0)$ satisfies
\[
 \left\|U(0)-\frac{\xi}{\phi_1(M)}(\phi_1,\sigma_1\phi_1)
 \right\|_{E\times E}\lesssim |\xi|^2.
\]

The recovery depends on the restriction to the unstable manifold. First, the
surface trace is unbounded in the energy norm. Take a smooth cutoff $\chi$
supported in $[0,1)$ and equal to one near zero. With $y=1-s$ and
$f_\ell=\varsigma\chi(y/\ell)$, \eqref{eq:V} gives
\[
 f_\ell(M)=1,\qquad
 \|f_\ell\|_V^2\lesssim
   \int_0^\ell y^{d-1}(1+\ell^{-2})\,\mathrm{d}y
   \lesssim\ell^{d-2}\longrightarrow0.
\]
Second, the same observations can arise from distinct states on the two
manifolds. For $m=1$, $K(a)$ and $K^s(a)$ have the same surface displacement
and opposite velocities. For general $m$ we first continue the stable
trajectory backwards to the earliest sampling time. Set $T=(m-1)\tau$, fix
$0<r<r_g$ and let $L=\sup_{|a|\le r}\|D\mathfrak r(a)\|$. As long as $|a|\le
r$, the stable equation $a'=-\mathfrak r(a)$ gives
\[
 |a(-s)|\le |a(0)|+L\int_0^s |a(-v)|\,\mathrm{d}v
 \le |a(0)|e^{Ls}\le r/4
 \quad(0\le s\le T,\ |a(0)|\le re^{-LT}/4).
\]
This bound ensures continuation to $-T$. The stable flow depends
analytically on $a(0)$ over this fixed interval, and its linearization
at zero is $e^{-St}$. Thus the two Jacobians on $\mathcal W^s$ have
the same Vandermonde form with nodes $e^{\tau\sigma_j}$ and
$-\sigma_j$, respectively. For either observation map the inverse
function theorem gives a common neighborhood of zero in the images
of both manifolds. Since $\mathcal W^s\cap\mathcal W^u=\{0\}$ locally,
every sufficiently small nonzero observation vector corresponds to two
distinct states, one on each manifold.

\subsection{The sign of the growing mode}
To determine the direction of motion even for shells arbitrarily close to the
center, we need a positive lower bound for $\phi/\varsigma$.

\begin{lemma}\label{lem:positive}
Suppose $n^-(H)=1$ and let $\phi$ be a real eigenfunction with
$H\phi=-\sigma^2\phi$ and $\|\phi\|_{\mathscr H}=1$. We can choose
its sign so that
\[
 \phi=\varsigma u_*,\qquad
 \min_{0\le s\le1}u_*(s)>0.
\]
\end{lemma}
\begin{proof}
Let $w=M\vartheta'\varsigma^2$ and take $a,V_0$ from
\eqref{eq:profile-operator}. Since $-\sigma^2$ is the lowest
eigenvalue, $u=\phi/\varsigma$ minimizes the Rayleigh quotient
\[
 \frac{\int_0^1 w(a|u'|^2+V_0|u|^2)\,\mathrm{d}s}
      {\int_0^1w|u|^2\,\mathrm{d}s}.
\]
The Lipschitz profile $u_*=|u|$ belongs to the form domain by the
approximation argument in Proposition~\ref{prop:linear-resolvent}. The
squared form norm of the cutoff error on a layer of width $\ell$ is
$O(\ell^3)$ at $s=0$ and $O(\ell^{d-2})$ at $s=1$. Since $|u_*'|=|u'|$ almost
everywhere, $u_*$ has the same Rayleigh quotient. Varying $u_*$ in any
direction $v$ in the form domain gives
\[
 \int_0^1w\big(a u_*'v'+(V_0+\sigma^2)u_*v\big)\,\mathrm{d}s=0.
\]
Thus $\varsigma u_*$ is an eigenfunction and $u_*\in C^{2,\eta}$ by
Proposition~\ref{prop:linear-resolvent}. At an interior zero $s_0$,
nonnegativity gives $u_*'(s_0)=0$. Uniqueness for the linear equation would
then give $u_*\equiv0$, contradicting $\|\phi\|_{\mathscr H}=1$.
Lemma~\ref{lem:trace} excludes zeros at the endpoints and gives
$\phi=\pm\varsigma u_*$ by simplicity.
\end{proof}

\subsection{The scalar amplitude and its convergent expansion}
For the rest of this section let $m=1$ and choose the positive eigenfunction
in Lemma~\ref{lem:positive}, so that $\Phi a=a\phi$. In the coordinate
$a=p_uU$ the reduced equation reads
\[
 a'=\mathfrak r(a)=\sigma a+g(a),\qquad g(a)=O(a^2).
\]

We pass from the projected amplitude $a$ to a coordinate $b=\chi(a)$
in which $b'=\sigma b$. Its initial value $c=b(0)$ will be the
coefficient of the growing mode as $t\to-\infty$. We seek $\chi$
satisfying $\chi'\mathfrak r=\sigma\chi$ and normalize it by
$\chi'(0)=1$. For $a\ne0$ near zero the equation is equivalent to
\[
 \frac{\mathrm{d}}{\mathrm{d}a}\log\frac{\chi(a)}a
   =\frac{\sigma}{\mathfrak r(a)}-\frac1a .
\]
Writing $\mathfrak r(a)=\sigma a(1+a\ell(a))$ with $\ell$ analytic, we find that
\[
 \frac{\sigma}{\mathfrak r(a)}-\frac1a
       =-\frac{\ell(a)}{1+a\ell(a)}
\]
extends holomorphically across zero. Define
\begin{equation}\label{scalar-coordinate}
 H_a(a)=\int_0^a\left(\frac{\sigma}{\mathfrak r(s)}-\frac1s\right)\,\mathrm{d}s,
 \qquad \chi(a)=ae^{H_a(a)}.
\end{equation}
Then $\chi(0)=0$, $\chi'(0)=1$, and
\[
 \chi'(a)\mathfrak r(a)=e^{H_a(a)}(1+aH_a'(a))\mathfrak r(a)
                =\sigma ae^{H_a(a)}=\sigma\chi(a).
\]
The inverse function theorem gives the coordinate $b=\chi(a)$ and
the analytic map $\widehat Q=Q\circ\chi^{-1}$.
Along a trajectory, $b(t)=ce^{\sigma t}$ and $\partial_t=\sigma b\partial_b$.
Thus $\widehat K(b)=(\widehat Q(b),\sigma b\widehat Q'(b))$ and
\eqref{eq:perturbation} becomes
\begin{equation}\label{scalar-invariance}
 \sigma^2\bigl(b^2\widehat Q''(b)+b\widehat Q'(b)\bigr)
       +H\widehat Q(b)+\mathcal N(\widehat Q(b))=0 .
\end{equation}
At $b=0$ we have $\widehat Q(0)=0$ and
$\widehat Q'(0)=Q'(0)(\chi^{-1})'(0)=\phi$.

The normalization determines $\chi$ uniquely. Indeed, if
$\widetilde\chi'\mathfrak r=\sigma\widetilde\chi$ and $\widetilde\chi'(0)=1$,
then $(\widetilde\chi/\chi)'=0$ off zero and $\widetilde\chi/\chi\to1$ as
$a\to0$.

Let $C_d\ge1$ satisfy $d_{\rm def}(q)\le C_d\|q\|_E$. Choose
$\epsilon<\min\{r_g,\delta/(C_d C_{\sigma_{\min},0})\}$ so small that
$\chi$ is invertible on $(-\epsilon,\epsilon)$. For $|a(0)|<\epsilon$,
\eqref{eq:decay} then gives the deformation bound of
Theorem~\ref{thm:unstable}\textup{(ii)} throughout the past.
Choose $b_*>0$ so that $\widehat Q$ is holomorphic for $|b|<b_*$
and $[-b_*,b_*]\subset\chi((-\epsilon,\epsilon))$.

\begin{proposition}\label{prop:series}
In the coordinate $b=\chi(a)$, the displacement has the expansion
\[
 \widehat Q(b)=\sum_{n\ge1}q_nb^n\quad\text{in }E,\qquad |b|<b_* .
\]
Here $q_1=\phi$, and \eqref{scalar-recursion} determines $q_n$ for $n\ge2$.

Fix $0<b_0<b_*$ and integers $j,L\ge0$. For $|c|\le b_0$ and $t\le0$,
\[
 \left\|\partial_t^j\left(\widehat Q(ce^{\sigma t})-
       \sum_{n=1}^Lq_nc^ne^{n\sigma t}\right)\right\|_E
 \le C_{j,L,b_0}|c|^{L+1}e^{(L+1)\sigma t}.
\]
For $L=0$ the sum is empty. The series obtained by differentiating any number
of times in $t$ converges uniformly in $E$ on this set.
\end{proposition}
\begin{proof}
On a smaller disc the series and its first two derivatives converge
absolutely, and $\sum_{n\ge1}\|q_n\|_E|b|^n<r_c$, with $r_c$ as in
\eqref{composition-majorants}. Hence we may use
\eqref{force-expansion} and collect terms of equal degree in
$Y$. Since $(b\partial_b)^2b^n=n^2b^n$, the coefficient of degree
$n\ge2$ in \eqref{scalar-invariance} satisfies
\begin{equation}\label{scalar-recursion}
 (H+n^2\sigma^2)q_n
 =-\sum_{\ell=2}^n\ \sum_{\substack{n_1+\cdots+n_\ell=n\\n_i\ge1}}
       N_\ell[q_{n_1},\ldots,q_{n_\ell}],
 \qquad q_1=\phi.
\end{equation}
For $n\ge2$ the inverse on $\operatorname{span}\{\phi\}$ is multiplication by
$\frac{1}{(n^2-1)\sigma^2}$. On the positive spectral subspace,
\eqref{positive-YE} applies with $\lambda=n^2\sigma^2$. Thus the right-hand
side, which involves only $q_1,\ldots,q_{n-1}$, determines $q_n$ in $E$. In
particular,
\[
 q_2=-(H+4\sigma^2)^{-1}N_2[\phi,\phi],\qquad
 q_3=-(H+9\sigma^2)^{-1}
              \bigl(2N_2[\phi,q_2]+N_3[\phi,\phi,\phi]\bigr).
\]

For $0<b_0<r<b_*$, set $M_r=\sup_{|b|=r}\|\widehat Q(b)\|_E$.
Cauchy's estimate gives $\|q_n\|_E\le M_r r^{-n}$.
For integers $j,L\ge0$, $|c|\le b_0$, and $t\le0$,
\begin{align*}
 \left\|\sum_{n\ge L+1}(n\sigma)^j q_n c^ne^{n\sigma t}\right\|_E
 &\le M_r\sigma^j |c|^{L+1}e^{(L+1)\sigma t}
       r^{-(L+1)}
       \sum_{n\ge L+1}n^j\left(\frac{b_0}r\right)^{n-L-1}.
\end{align*}
Since $\frac{b_0}{r}<1$, the last sum is finite for each $j$, which proves
the remainder estimate. The convergence of $\sum_{n\ge1}n^j(b_0/r)^n$ gives
uniform convergence of the series after $j$ time derivatives.
\end{proof}

\begin{proof}[Proof of Theorem~\ref{thm:one-mode}\textup{(i)}]
By \eqref{scalar-coordinate} and \eqref{scalar-invariance},
$\widehat U_c(t)=\widehat K(ce^{\sigma t})$ for $t\le0$.
Proposition~\ref{prop:series} with $L=1$ and $j=0,1$ yields
\[
 \left\|e^{-\sigma t}\widehat U_c(t)-c(\phi,\sigma\phi)\right\|_{E\times E}
 \le C_{b_0}|c|^2 e^{\sigma t}\qquad (|c|\le b_0<b_*).
\]
This proves \eqref{scalar-ancient} and gives
$\widehat U_c\in C_\sigma(E\times E)$.
\end{proof}

\subsection{The two orbits and their motion}
\begin{proof}[Proof of Theorem~\ref{thm:one-mode}\textup{(ii) and (iii)}]
For $cc'>0$, put
$\tau=\sigma^{-1}\log\frac{c'}c$. Formula \eqref{scalar-ancient} gives
\[
 \widehat U_{c'}(t)=\widehat U_c(t+\tau)
\]
on the common time interval. Conversely, $\widehat U_{c'}(t)=\widehat
U_c(t+\tau)$ implies $c'=ce^{\sigma\tau}$ by the limit in
\eqref{scalar-ancient}. Thus $cc'>0$ if $c\ne0$.

Let $U$ be a nonstationary solution in
Theorem~\ref{thm:unstable}\textup{(ii)} with $\Delta=0$. Then $U(t)=K(a(t))$
with $a(t)\to0$ as $t\to-\infty$. By uniqueness $a(t)\ne0$ at every finite
time. Choose $t_0\le0$ so that $\chi(a(t))$ is defined and $|\chi(a(t))|<b_*$
for $t\le t_0$. Thus
\[
 U(t+t_0)=\widehat K\bigl(\chi(a(t_0))e^{\sigma t}\bigr),\qquad t\le0.
\]
Hence $U$ belongs to one of the two orbits.

\step{Motion of the shells}
Let $c_0=\min u_*>0$. By analyticity in $E$ and the normalization $\widehat
Q'(0)=\phi$, we have, for real $b$ near zero,
\[
 \left\|\frac{\widehat Q(b)}{\varsigma}-bu_*\right\|_{C^0}
       \le Cb^2,
 \qquad
 \left\|\frac{\sigma b\widehat Q'(b)}{\varsigma}
                              -\sigma bu_*\right\|_{C^0}
       \le Cb^2.
\]
Decrease $b_*$ so that $C b_*<\frac{1}{2}c_0\min\{1,\sigma\}$. For
$0<|b|<b_*$ we have $b\widehat Q(b,\mu)>0$ and $\sigma b^2\widehat
Q'(b,\mu)>0$ for $0<\mu\le M$. Since $b=ce^{\sigma t}$, the displacement and
velocity thus have the sign of $c$. Moreover,
\[
 \frac{\mathrm{d}}{\mathrm{d}t}\frac{3\mu}{4\pi R^3}
       =-\frac{9\mu}{4\pi R^4}R_t.
\]
At the center write $R(t,z)=zA(t,z)$, $\mu=Mz^3$.
The density formula gives
\[
 \rho(t,0)=\frac{3M}{4\pi A(t,0)^3},\qquad
 \partial_t\rho(t,0)
       =-\frac{9M}{4\pi A(t,0)^4}A_t(t,0).
\]
The profile estimate above gives $\operatorname{sgn}A_t(t,0)
=\operatorname{sgn}c$, completing the proof.
\end{proof}

\subsection{First passage times}
Since $\widehat Q'(0)(M)=\phi(M)>0$, the surface displacement
$X_s=\widehat Q(b)(M)$ has a real analytic local inverse $b=\psi_s(X_s)$.
Thus on either orbit the three coordinates are related by
$b=\chi(a)=\psi_s(X_s)$.

\begin{corollary}\label{cor:passage}
Let $w$ be any of $b,a,X_s$ and $f$ the corresponding map to $b$,
respectively the identity, $\chi$ or $\psi_s$. For $w_0,w_e$ sufficiently
small with $w_0w_e>0$ and $|w_0|<|w_e|$, the first forward passage
time from $w_0$ to $w_e$ is
\begin{equation}\label{scalar-exit}
 T=\frac1\sigma\log\left|\frac{f(w_e)}{f(w_0)}\right|
  =\frac1\sigma\left(\log\left|\frac{w_e}{w_0}\right|
                   +H_f(w_e)-H_f(w_0)\right),
\end{equation}
where $H_f(w)=\log(f(w)/(f'(0)w))$ for $w\ne0$ and $H_f(0)=0$.
For fixed $w_e$ the correction to the logarithmic term extends
real analytically across $w_0=0$.
\end{corollary}
\begin{proof}
In each case $f(0)=0$ and $f'(0)>0$. Take an interval about zero
where $f'>0$ and $|f|<b_*$. By \eqref{scalar-ancient} and time
translation, $w(t)=f^{-1}(e^{\sigma t}f(w_0))$ is defined until the
argument reaches $f(w_e)$. On this segment $|w(t)|$ increases strictly,
which gives the first equality in \eqref{scalar-exit}. Factoring
out $f'(0)w$ gives the second. Since
$f(w)/w=\int_0^1 f'(\theta w)\,\mathrm{d}\theta$ extends analytically
with value $f'(0)>0$ at zero, $H_f$ is analytic there.
\end{proof}

For the surface displacement, $\psi_s'(0)=1/\phi(M)$ gives
\begin{equation}\label{eq:physical-exit}
 \lim_{\substack{X_0\to0\\ X_0X_e>0}}
 \left(T_X(X_0)-\frac1\sigma\log\left|\frac{X_e}{X_0}\right|\right)
 =\frac1\sigma\log\frac{\phi(M)\psi_s(X_e)}{X_e},
\end{equation}
where $T_X(X_0)$ denotes the time to reach $X_e$. For $f=\chi$
the correction is given by $H_\chi=H_a$ in \eqref{scalar-coordinate}.
If $\mathfrak r(a)=\sigma a+\mathfrak r_2a^2+O(a^3)$, then
$H_a'(0)=-\mathfrak r_2/\sigma$. The time from $a_0$ to $a_e$ is
therefore
\[
 T_a(a_0)=\frac1\sigma\log\left|\frac{a_e}{a_0}\right|
       +\frac{H_a(a_e)}\sigma
       +\frac{\mathfrak r_2}{\sigma^2}a_0+O(a_0^2).
\]

\section{Density changes along the two orbits}\label{sec:density}

To locate the zeros in Theorem~\ref{thm:density}, we differentiate
the enthalpy at fixed radius and the pressure at fixed mass. The
latter variation vanishes at the surface. Its behavior just inside
the star will determine whether the outer shells are compressed.

\subsection{Two identities along the orbits}
For the solutions in \eqref{scalar-ancient} write
$R=r_*+\widehat Q(b)$, $b'=\sigma b$, $x=R(t,\mu)$ and
$R_{\rm surf}=R(t,M)$. We take $\partial_b$ at fixed mass $\mu$.
Write $u$ for the radial velocity $u_{\rm rad}$. With
$\psi=\partial_b R$, the velocity and acceleration are
\[
 u=\sigma b\psi,\qquad W=R_{tt}=\sigma^2(b\psi+b^2\partial_b\psi).
\]
Composing with the inverse mass map, we use the same notation for the
resulting functions of $(b,x)$. In the interior,
\[
 \left.\partial_b\right|_\mu=\left.\partial_b\right|_x+\psi\partial_x .
\]
In particular, $\partial_bW$ denotes the derivative at fixed mass,
evaluated at the shell occupying $x$. Set $g_R=G\mu/x^2$ and
$c_{\rm s}^2=P'(\rho)$. The momentum and continuity equations imply
\[
 h_x=-(g_R+W),\qquad
 (\partial_t+u\partial_x)\log\rho=-\sigma b C_R\psi,\qquad
 C_R\psi=\partial_x\psi+\frac{2\psi}{x}.
\]
Hence, for $b\ne0$ and $0<x<R_{\rm surf}$,
\begin{align}
 D(b,x)&=\frac{\partial_t h(\rho(t,x))}{\sigma b}
       =(g_R+W)\psi-c_{\rm s}^2 C_R\psi,\label{density-enthalpy}\\
 L(b,x)&=-\frac{(\partial_t+u\partial_x)P(\rho(t,x))}{\sigma b}
       =\rho c_{\rm s}^2 C_R\psi.\label{density-pressure}
\end{align}
The right-hand sides also define $D$ and $L$ at $b=0$.
Since $h'(\rho)=c_{\rm s}^2/\rho$ and $P'(\rho)=c_{\rm s}^2$, the density derivatives
in Theorem~\ref{thm:density} are
\begin{equation}\label{eq:density-rates}
 \partial_t\rho=\frac{\sigma b\rho}{c_{\rm s}^2}D,\qquad
 (\partial_t+u\partial_x)\rho=-\frac{\sigma b}{c_{\rm s}^2}L,
 \qquad 0<x<R_{\rm surf}.
\end{equation}

At fixed $x$, the continuity equation gives
$\partial_t\mu(t,x)=-4\pi x^2\rho u$. The acceleration on a shell
satisfies $(\partial_t+u\partial_x)W=\sigma b\,\left.\partial_b W\right|_\mu$. Thus
\[
 \sigma b D_x=-\partial_t(g_R+W)
 =4\pi G\rho u-\sigma b\partial_bW+u W_x.
\]
At fixed mass, $L=-\partial_bP(\rho_R)$, so that
\[
 4\pi\partial_\mu L
 =\partial_b\left(\frac W{x^2}+\frac{G\mu}{x^4}\right)
 =\frac{\partial_b W}{x^2}-\frac{2W\psi}{x^3}
          -\frac{4G\mu\psi}{x^5}.
\]
Since $4\pi x^2\partial_\mu=\rho^{-1}\partial_x$ and
$\partial_b W=\sigma^2(\psi+3b\partial_b\psi+b^2\partial_b^2\psi)$,
we obtain
\begin{equation}\label{density-current-flux}
 D_x=(4\pi G\rho+W_x)\psi-\partial_bW,\qquad
 L_x=\rho\psi A,\qquad L(b,R_{\rm surf})=0,
\end{equation}
where
\begin{equation}\label{density-surface-test}
 A=\frac{1}{\psi}\left.\partial_bW\right|_\mu-\frac{2W}{x}-\frac{4G\mu}{x^3},
 \qquad \alpha(b)=A(b,R_{\rm surf}).
\end{equation}
By Lemma~\ref{lem:positive}, $\psi/\varsigma=\phi/\varsigma+O(|b|)$ is
bounded away from zero for small $|b|$. The same holds for $x/\varsigma$.
Since $W,\partial_bW\in E$ and $\mu=Mz^3$ near the center, each quotient in
$A$ extends continuously to the center.

Let $r=r_*(\mu)$ and put $\phi_e(r)=\phi(m_*(r))$. A subscript zero
denotes evaluation at $b=0$. At equilibrium $x=r$, $\psi=\phi_e(r)$,
$W=0$ and $\partial_bW=\sigma^2\phi_e(r)$. Hence, with
$C_*\phi_e=\phi_e'+2\phi_e/r$,
\[
 D_0=\frac{Gm_*(r)}{r^2}\phi_e-P'(\rho_*)C_*\phi_e,\qquad
 L_0=\rho_* P'(\rho_*)C_*\phi_e .
\]
In particular, \eqref{density-current-flux} reduces to
\begin{equation}\label{density-mode-flux}
 D_0'=(4\pi G\rho_*-\sigma^2)\phi_e,\qquad
 L_0'=\rho_*\phi_e A_0,\qquad A_0=\sigma^2-\frac{4Gm_*(r)}{r^3}.
\end{equation}
To compute the trace at the surface, put $n_0=(d-2)/2$ and
$\gamma_0=1+1/n_0$. By \eqref{intro-pressure},
$P(\rho)=F(0)\rho^{\gamma_0}(1+o(1))/\gamma_0$ as $\rho\downarrow0$, so $\rho
c_{\rm s}^2/P\to\gamma_0$. Integrating $L_x$ and $P_x=-\rho(g_R+W)$ from the surface
gives
\[
 \frac{\rho c_{\rm s}^2}{P} C_R\psi
 =-\frac{\int_x^{R_{\rm surf}}\rho\psi A\,\mathrm{d}s}
         {\int_x^{R_{\rm surf}}\rho(g_R+W)\,\mathrm{d}s}
 \ \longrightarrow\
 -\left.\frac{\psi\alpha(b)}{g_R+W}\right|_{x=R_{\rm surf}} .
\]
This quotient is the weighted average of $-\psi A/(g_R+W)$ with weight
$\rho(g_R+W)$. The weight is positive just inside the surface since
$(g_R+W)|_{x=R_{\rm surf}}=GM/R_b^2+O(|b|)$. In particular,
\begin{equation}\label{density-mode-trace}
 \alpha(0)=\frac{GM}{R_b^3}(\Theta-4),\qquad
 C_*\phi_e(R_b)=\frac{(4-\Theta)\phi(M)}{\gamma_0 R_b}.
\end{equation}

\subsection{Sign changes of the density derivatives}
\begin{proof}[Proof of Theorem~\ref{thm:density}]
We compare the profiles on the fixed interval $[0,R_b]$ by writing
$x=x(b,r)=R(t,m_*(r))$. For any $\xi\in E$ the bounds in the two
endpoint charts give
\[
 \left\|\frac{\xi}{r}\right\|_{C^0_r}
 +\left\|\partial_r\xi\right\|_{C^0_r}
 \le C\|\xi\|_E,\qquad
 \partial_r\xi=\frac{\xi_\mu}{(r_*)_\mu}.
\]
At the endpoints we interpret the ratios by continuity. The expansion of
$\widehat Q$ gives
\[
 \|\widehat Q(b)\|_E+\|\psi-\phi\|_E+\|W\|_E\le C|b|.
\]
Thus, uniformly on $[0,R_b]$,
\[
 \frac xr=1+O(|b|),\qquad x_r=1+O(|b|),\qquad
 \frac{\rho(t,x(b,r))}{\rho_*(r)}=\frac{r^2}{x^2x_r}=1+O(|b|).
\]
At $r=R_b$ we extend the density ratio by its interior limit.
In particular, $W/x=O(|b|)$ and
\[
 C_R\psi=\frac{\partial_r\psi}{x_r}
        +2\frac{\psi}{r}\frac{r}{x}=C_*\phi_e+O(|b|),\qquad
 \frac{g_R}{x}=\frac{Gm_*(r)}{r^3}\left(\frac{r}{x}\right)^3
 \ge c_1>0 .
\]
It follows that $g_R+W>0$ for $x>0$ and $|b|$ small.
Using the continuity of $P'$ on the density range, we obtain
\begin{equation}\label{density-profile-limit}
 D(b,x(b,\cdot))\longrightarrow D_0,\qquad
 L(b,x(b,\cdot))\longrightarrow L_0
 \quad\text{in }C^0([0,R_b]).
\end{equation}
By \eqref{density-current-flux} and
$\|W_x\|_\infty+\|\partial_b W-\sigma^2\phi\|_E\le C|b|$,
\[
 \sup_{0\le r\le R_b}
  |\partial_r[D(b,x(b,r))]-D_0'(r)|
 =\sup_r|x_r((4\pi G\rho+W_x)\psi-\partial_bW)-D_0'|
 \le C|b|.
\]

\step{The Eulerian derivative}
Since $C_*\phi_e(0)=3\lim_{r\downarrow0}\phi_e(r)/r>0$, we have
\[
 D_0(0)=-P'(\rho_c) C_*\phi_e(0)<0,\qquad
 D_0(R_b^-)=\frac{GM}{R_b^2}\phi(M)>0.
\]
The second value is the interior trace of the enthalpy variation at a fixed
radius. The enthalpy itself vanishes at the moving surface. At the fixed
radius $R_b$ its extension by zero satisfies
\[
 h(\rho(t,R_b))=
 \begin{cases}
  0,& b\le0,\\[2pt]
  \displaystyle\int_{R_b}^{R_{\rm surf}}(g_R+W)\,\mathrm{d}x
    =\dfrac{GM}{R_b^2}\phi(M)b+o(b),& b>0,
 \end{cases}
\]
since $R_{\rm surf}=R_b+b\phi(M)+O(b^2)$. Thus the extended enthalpy at $R_b$
has no two-sided derivative with respect to $b$ at zero.

Integrating \eqref{density-mode-flux} and using the endpoint signs, we obtain
$\int_0^{R_b}(4\pi G\rho_*-\sigma^2)\phi_e\,\mathrm{d}r>0$. Since $4\pi
G\rho_*-\sigma^2$ is strictly decreasing and negative at $R_b$, the integral
forces it to be positive at the center. Hence $D_0$ first increases and then
decreases to a positive value. It has a unique zero $r_E$, which is simple.
Choose a closed interval $I\Subset(0,R_b)$ containing $r_E$ in its interior
such that $D_0'\ge 2c_2>0$ on $I$. By decreasing $c_2$ if necessary, we may
also assume $|D_0|\ge 2c_2$ outside $I$. For small $|b|$,
\[
 \partial_r[D(b,x(b,r))]\ge c_2\quad(r\in I),\qquad
 |D(b,x(b,r))-D_0(r)|<c_2\quad(0\le r\le R_b).
\]
The endpoint signs on $I$ persist, so strict monotonicity there gives a
unique zero $x_E$. At this zero,
\[
 \partial_x\partial_t\rho(b,x_E)
 =\sigma b\,\frac{\rho}{c_{\rm s}^2 x_r}\,
   \partial_r[D(b,x(b,r))]\big|_{x(b,r)=x_E}\ne0 ,
\]
since $\partial_t\rho=\sigma b(\rho/c_{\rm s}^2)D$ and $x_r>0$.
The same identity gives the signs on both sides of $x_E$.

\step{The material derivative}
By \eqref{density-mode-flux},
\[
 A_0'(r)=\frac{16\pi G}{r}
   \left(\frac{3m_*(r)}{4\pi r^3}-\rho_*(r)\right)
 =\frac{48\pi G}{r^4}\int_0^r(\rho_*(s)-\rho_*(r))s^2\,\mathrm{d}s>0 .
\]
Also $A_0(0)=\sigma^2-16\pi G\rho_c/3<0$, since
$\sigma^2<4\pi G\rho_c$. Choose $0<r_1<R_b$ with $A_0(r_1)<0$.
The bounds above and \eqref{density-surface-test} give
\[
 \|A(b,x(b,\cdot))-A_0\|_\infty
 \le C\left(\left\|\frac{\partial_bW-\sigma^2\psi}{\varsigma}\right\|_\infty
          +\left\|\frac Wx\right\|_\infty
          +\left\|\frac{r^3}{x^3}-1\right\|_\infty\right)\le C|b|.
\]
On $[r_1,R_b]$ both $x$ and $\psi$ are bounded away from zero.
There $\|\partial_bW-\sigma^2\psi\|_{C^1_r}+\|W\|_{C^1_r}\le C|b|$.
Differentiating in $x$ gives
\begin{equation}\label{eq:surface-derivative}
 \begin{aligned}
 A_x
 &=\frac1{x_r}\partial_r\left(\frac{\partial_bW-\sigma^2\psi}{\psi}\right)
   -\frac{2W_x}{x}+\frac{2W}{x^2}
   -\frac{4Gm_*'(r)}{x_r x^3}+\frac{12Gm_*(r)}{x^4}\\
 &=A_0'(r)+O(|b|),\qquad r_1\le r\le R_b .
 \end{aligned}
\end{equation}
Consequently, for all sufficiently small $|b|$,
\[
 A<0\quad(0\le r\le r_1),\qquad
 A_x\ge\tfrac12\min_{[r_1,R_b]}A_0'>0\quad(r_1\le r\le R_b).
\]

We have $L(b,0)\to\rho_c P'(\rho_c) C_*\phi_e(0)>0$ and
\[
 L(b,x)=-\int_x^{R_{\rm surf}}(\rho\psi A)(b,\xi)\,\mathrm{d}\xi .
\]
If $\alpha(b)\le0$, then $A<0$ in the interior, so $L>0$ for $0\le x<R_{\rm
surf}$. If $\alpha(b)>0$, let $x_A$ denote the unique zero of $A$. Then $L<0$
on $[x_A,R_{\rm surf})$ and $L_x<0$ on $(0,x_A)$. Since $L(b,0)>0$, $L$ has a
unique simple zero $x_L$ in $(0,x_A)$. At that zero,
\[
 C_R\psi(b,x_L)=0,\qquad
 D(b,x_L)=(g_R+W)\psi\big|_{x=x_L}>0 .
\]
Since $D$ is positive precisely to the right of $x_E$, we have
$x_E<x_L$ on either branch whenever $x_L$ exists.
By \eqref{eq:density-rates}, $D_t\rho$ has sign
$-\operatorname{sgn}(bL)$ wherever $L\ne0$, and at an interior zero
$\partial_x(D_t\rho)=-\sigma b L_x/c_{\rm s}^2\ne0$.
This proves the criterion in terms of $\alpha(b)$ for $\Theta=4$.
For $\Theta\ne4$, continuity and \eqref{density-mode-trace} give
$\operatorname{sgn}\alpha(b)=\operatorname{sgn}(\Theta-4)$
on both branches, which proves the remaining assertions.
\end{proof}

\subsection{The surface layer at the threshold}
\begin{proposition}\label{prop:critical}
Assume the hypotheses of Theorem~\ref{thm:one-mode} and $\Theta=4$.
Let $\alpha$ be given by \eqref{density-surface-test}, put
$n_0=(d-2)/2$ and denote the coefficient of $b^2$ in $\widehat Q(b)$
by $q_2=-(H+4\sigma^2)^{-1}N_2[\phi,\phi]$.
As $b\to0$ through values with $\alpha(b)>0$, the zero $x_L$ of
the material derivative satisfies
\begin{equation}\label{density-layer-width}
 R_{\rm surf}-x_L=
 \frac{n_0+2}{n_0+1}\frac{\alpha(b)}{k}\,(1+o(1)),
 \qquad k=\frac{12GM}{R_b^4}.
\end{equation}
The function $\alpha$ is real analytic near zero, $\alpha(0)=0$, and
\begin{equation}\label{density-alpha-first}
 \alpha'(0)=\sigma^2\left(\frac{6q_2(M)}{\phi(M)}
                         +\frac{\phi(M)}{R_b}\right).
\end{equation}
\end{proposition}
\begin{proof}
Since $m_*'(R_b)=0$, we have $A_0'(R_b)=12GM/R_b^4=k$.

\step{Thickness of the layer}
Suppose $\alpha(b)>0$. Write $\ell=R_{\rm surf}-x_L$ for the layer
thickness and $\xi=R_{\rm surf}-x$ for the physical distance to the
moving surface. By
\eqref{density-profile-limit}, the strict positivity of $L_0$ on compact
subsets of $[0,R_b)$ forces the reference radius of the shell at $x_L$ to
tend to $R_b$. Thus $\ell\to0$. For $0<\xi\le\ell$ let $r$ be the
equilibrium radius of the shell now at
$x=x(b,r)=R(t,m_*(r))=R_{\rm surf}-\xi$. Uniformly in this range,
\[
 \frac{\xi}{R_b-r}=\frac{1}{R_b-r}\int_r^{R_b}x_r(b,s)\,\mathrm{d}s
 =1+O(|b|),\qquad
 A(b,R_{\rm surf}-\xi)=\alpha(b)-(k+o(1))\xi.
\]
Indeed, by \eqref{eq:surface-derivative},
\[
 \sup_{0\le \xi\le\ell}|A_x(b,R_{\rm surf}-\xi)-k|
 \le C|b|+\sup_{R_b-2\ell\le r\le R_b}|A_0'(r)-k|=o(1).
\]
By \eqref{intro-pressure}, $h(\rho)=n_0 F(0)\rho^{1/n_0}(1+o(1))$ as $\rho\downarrow0$.
Combining this with $h(\rho_*(r))=(GM/R_b^2)(R_b-r)+o(R_b-r)$ gives
\[
 \lim_{r\uparrow R_b}\frac{\rho_*(r)}{(R_b-r)^{n_0}}
 =\left(\frac{GM}{n_0 F(0)R_b^2}\right)^{n_0}.
\]
Mass conservation and the $E$-bounds for $\widehat Q$ and $\psi-\phi$
give, uniformly for $0<\xi\le\ell$,
\[
 \frac{\rho(t,x)}{\rho_*(r)}=\frac{r^2}{x^2x_r}=1+O(|b|),\qquad
 \psi(b,x)=\phi(m_*(r))+O(|b|)=\phi(M)+o(1).
\]
Since $R_b-r=\xi(1+O(|b|))$, we obtain
\[
 \rho\psi=(c_0+o(1))\xi^{n_0},\qquad
 c_0=\phi(M)\left(\frac{GM}{n_0 F(0)R_b^2}\right)^{n_0}.
\]
Integrating $L_x=\rho\psi A$ in \eqref{density-current-flux} between
the two zeros $x_L$ and $R_{\rm surf}$ gives
\[
 \begin{aligned}
 0&=\int_0^\ell (\rho\psi)(b,R_{\rm surf}-\xi)
                  A(b,R_{\rm surf}-\xi)\,\mathrm{d}\xi\\
 &=c_0\ell^{n_0+1}\left(
       \frac{\alpha(b)}{n_0+1}(1+o(1))
       -\frac{k\ell}{n_0+2}(1+o(1))\right).
 \end{aligned}
\]
This gives \eqref{density-layer-width} for any order of vanishing of
$\alpha$.

\step{The derivative of the surface value}
The trace at $\mu=M$ is continuous on $E$ and $\psi(0,M)=\phi(M)>0$. Hence
$\alpha$ is analytic. At $\mu=M$,
\[
 \psi=\phi(M)+2bq_2(M)+O(b^2),\qquad
 \frac{\partial_b W}{\psi}
   =\sigma^2\left(1+\frac{6q_2(M)}{\phi(M)}b+O(b^2)\right).
\]
Substituting in \eqref{density-surface-test} gives
\begin{align*}
 \alpha(0)&=\sigma^2-\frac{4GM}{R_b^3}=0,\\
 \alpha'(0)&=6\sigma^2\frac{q_2(M)}{\phi(M)}
      -2\sigma^2\frac{\phi(M)}{R_b}+\frac{12GM}{R_b^4}\phi(M)
 =\sigma^2\left(\frac{6q_2(M)}{\phi(M)}+\frac{\phi(M)}{R_b}\right).\qedhere
\end{align*}
\end{proof}

If $\alpha$ vanishes identically, $D_t\rho$ has no interior zero
for small $b\ne0$. Otherwise the leading Taylor term determines the
sign of $\alpha(b)$. If $\alpha'(0)\ne0$, a transition layer occurs
for small $b$ precisely when $b\alpha'(0)>0$, and its thickness is
comparable to $|b|$ by \eqref{density-layer-width}.

\section{Polytropic stars}\label{sec:polytropes}

For $P(\rho)=\kappa\rho^\gamma$, $6/5<\gamma<4/3$, we verify
the spectral hypotheses of Theorem~\ref{thm:one-mode} and estimate
the ratio $\Theta$ in Theorem~\ref{thm:density}. The same variation
of the mass enclosed by a sphere determines both the kernel and
the negative index.

\subsection{Variations of the enclosed mass}\label{sec:mass-form}
First allow any pressure law satisfying \eqref{intro-pressure}.
Write $r=r_*(\mu)$, $\rho=\rho_*(r)$, $m=m_*(r)$ and $c^2=P'(\rho)$.
For a real displacement $\xi\in E$ set
$F_\epsilon(r)=r+\epsilon\xi(r)$. Fix $0<r<R_b$. For $|\epsilon|$
sufficiently small, $F_\epsilon$ is increasing and $r$ lies in its
range. Differentiating $F_\epsilon(F_\epsilon^{-1}(r))=r$ at zero
gives $\left.\partial_\epsilon F_\epsilon^{-1}(r)\right|_{\epsilon=0}
=-\xi(r)$. Thus the variation of the mass inside the fixed sphere
of radius $r$ is
\[
 4\pi I(r):=\left.\partial_\epsilon m(F_\epsilon^{-1}(r))\right|_{\epsilon=0}
 =-m'(r)\xi(r)=-4\pi r^2\rho(r)\xi(r).
\]
Since $\xi$ is bounded and $\rho(R_b)=0$, $I$ extends continuously
to the endpoints with $I(0)=I(R_b)=0$.
Put $a=c^2/(\rho r^2)$ and $C_*\xi=\xi'+2\xi/r$. By
\eqref{eq:hydrostatic},
\[
 aI'=-c^2 C_*\xi+\frac{Gm}{r^2}\xi,\qquad
 \left(\frac{Gm}{r^2}\xi\right)'
 =4\pi G\rho\xi+\frac{Gm}{r^2}C_*\xi-\frac{4Gm}{r^3}\xi .
\]
Using $c^2\rho'=-Gm\rho/r^2$ and \eqref{complete-form}, we obtain
\begin{equation}\label{eq:mass-operator}
 (aI')'+\frac{4\pi G}{r^2}I
 =-\frac1\rho(\rho c^2 C_*\xi)'-\frac{4Gm}{r^3}\xi=H\xi .
\end{equation}
The function $aI'$ is bounded at both endpoints since $\xi/r$ and
$\xi'$ are bounded. Multiplying by $-I$ and integrating by parts gives
\begin{equation}\label{eq:mass-form}
 \frac{1}{4\pi}\mathfrak q_*[\xi,\xi]
 =\int_0^{R_b}\left(a|I'|^2-\frac{4\pi G}{r^2}|I|^2\right)\,\mathrm{d}r .
\end{equation}
For use below, the shifted form estimate of Lemma~\ref{lem:forms}
and boundedness of $m/r^3$ in \eqref{complete-form} give
\begin{equation}\label{form-norm-physical}
 \|\xi\|_V^2\sim\|\xi\|_{\mathscr H}^2+
       4\pi\int_0^{R_b}c^2\rho|C_*\xi|^2r^2\,\mathrm{d}r .
\end{equation}
Appendix~\ref{app:eulerian} identifies the density variation
$I'/r^2$ on this form domain and relates the two linearized flows.

\subsection{The negative index and the fixed-mass kernel}
We give a direct proof of the index formula for polytropes in
\cite[Section~3.6]{LinZeng2022}. The variation induced by changing
the central density solves the homogeneous equation in
\eqref{eq:mass-operator}, but has nonzero trace at the surface.

\begin{proposition}
\label{prop:polytropic-spectral}
Let $P(\rho)=\kappa\rho^\gamma$, $\kappa>0$, and
$\frac{6}{5}<\gamma<\frac{4}{3}$. For every regular Lane--Emden star the
radial displacement operator at fixed mass satisfies
\[
 n^-(H)=1,\qquad \ker H=\{0\},\qquad
 \inf\operatorname{spec}H_+>0.
\]
Here $d=2+\frac{2}{\gamma-1}\in(8,12)$ and $F\equiv\kappa\gamma$.
\end{proposition}
\begin{proof}
\step{Step 1. The Lane--Emden equation}
In this step we allow $3\le n=1/(\gamma-1)<5$ to include the
endpoint needed in Proposition~\ref{prop:critical-index}. Let
$h=h(\rho_*)=\kappa(n+1)\rho_*^{\frac1n}$ denote the equilibrium enthalpy.
With $\nu=\rho_*(0)$ and $K=4\pi G[\kappa(n+1)]^{-n}$ we have
\begin{equation}\label{eq:LE}
 (r^2h')'=-Kr^2h^n,\qquad
 h(0)=\kappa(n+1)\nu^{\frac1n},\quad h'(0)=0,\qquad
 h'=-\frac{Gm}{r^2}.
\end{equation}
Near the center the regular solution satisfies
\[
 h(r)=h(0)-K\int_0^r s\int_0^1\theta^2h(\theta s)^n
                         \,\mathrm{d}\theta\,\mathrm{d}s.
\]
On the ball $\|h-h(0)\|_{C^0([0,r_1])}\le h(0)/2$ the integral term and its
Lipschitz constant are bounded in the supremum norm by
\[
 \frac{Kr_1^2}{6}\left(\frac{3h(0)}2\right)^n,\qquad
 \frac{nKr_1^2}{6}\left(\frac{3h(0)}2\right)^{n-1},
\]
respectively. Choose $r_1$ so that the first bound is at most $h(0)/2$ and
the second at most $1/2$. The fixed point continues as long as $h>0$, since
\[
 0<-h'(r)=\frac K{r^2}\int_0^r s^2h(s)^n\,\mathrm{d}s
 \le \tfrac K3 r h(0)^n .
\]

For the radial Pohozaev functional
\[
 \mathscr P(r)=r^3\left(\frac{(h')^2}{2}+\frac{K h^{n+1}}{n+1}\right)
                 +\frac{r^2}{2}hh'
\]
the derivatives of the two summands are
$-r^2(h')^2/2+3Kr^2h^{n+1}/(n+1)$ and
$r^2(h')^2/2-Kr^2h^{n+1}/2$ by \eqref{eq:LE}. Hence
\begin{equation}\label{eq:pohozaev}
 \mathscr P'(r)=K\left(\frac3{n+1}-\frac{1}{2}\right)r^2h^{n+1}>0,
 \qquad \mathscr P(0)=0.
\end{equation}
The first zero $R_b$ must be finite. Otherwise, monotonicity and the
integrated equation would imply
\[
 -h'(r)=\frac{K}{r^2}\int_0^r s^2 h(s)^n\,\mathrm{d}s
 \ge\frac K3 r h(r)^n,\qquad
 h(r)^{1-n}\ge h(0)^{1-n}+\frac{K(n-1)}6 r^2.
\]
Hence $h(r)\lesssim r^{-2/(n-1)}$ for $r\ge1$, and
\[
 -h'(r)\lesssim r^{-2}
 \left(1+\int_1^r s^{-2/(n-1)}\,\mathrm{d}s\right)
 \lesssim \begin{cases}
 r^{-1-2/(n-1)},&n>3,\\
 r^{-2}(1+\log r),&n=3 .
 \end{cases}
\]
It follows that $\mathscr P(r)=O(r^{1-4/(n-1)})$ for $n>3$ and
$\mathscr P(r)=O(r^{-1}(1+\log r)^2)$ for $n=3$. Both tend to zero,
contradicting \eqref{eq:pohozaev}. At the first zero,
$h'(R_b)=-GM/R_b^2<0$. Consequently,
\[
 \rho_*=\left(\frac{h}{\kappa(n+1)}\right)^n,\qquad
 P'(\rho_*)=\frac hn
  =\frac{GM}{nR_b^2}(R_b-r)+O((R_b-r)^2),
\]
which gives the physical vacuum condition.

\step{Step 2. Variation of the enclosed mass}
From now on $3<n<5$. Denote the enclosed mass at central density
$\nu$ by $m_\nu$.
Replacing $h(r)$ by
$\lambda^{\frac1n}h(\lambda^{\frac{n-1}{2n}}r)$ in \eqref{eq:LE} gives the
solution with central density $\lambda\nu$. Since $m=-\frac{r^2h'}G$,
\[
 m_{\lambda\nu}(r)=\lambda^{\frac{3-n}{2n}}m_\nu(\lambda^{\frac{n-1}{2n}}r),
 \qquad M(\lambda\nu)=\lambda^{\frac{3-n}{2n}}M(\nu).
\]
In the interior, with $m=m_\nu$, put
\begin{equation}\label{eq:mass-tangent}
 J(r)=\nu\partial_\nu m_\nu(r)
     =\frac{n-1}{2n}\bigl(rm'(r)-\alpha m(r)\bigr),
 \qquad \alpha=\frac{n-3}{n-1}.
\end{equation}
Since $m'(R_b)=0$, the variation at fixed radius agrees at the surface with
the variation of the total mass,
\[
 J(R_b)=\nu M'(\nu)=\frac{3-n}{2n}M<0,\qquad
 J(r)=\frac{4\pi\nu}{3}r^3+O(r^5)\quad(r\downarrow0).
\]
At fixed $r$ we have $\nu\partial_\nu\rho=J'/(4\pi r^2)$.
Differentiating $h'=-Gm/r^2$ and using $h_\rho=c^2/\rho$ gives
\begin{equation}\label{eq:jacobi-mass}
 (aJ')'+\frac{4\pi G}{r^2}J=0 .
\end{equation}
We claim that $J$ has exactly one zero in $(0,R_b)$. Indeed,
$\mathscr P>0$ and $K h^n=\frac{Gm'}{r^2}$ give
\[
 0<\frac{2\mathscr P}{Gmh}
 =\frac{Gm}{rh}+\frac{2}{n+1}\frac{rm'}m-1.
\]
At a zero of $J$ we have $\frac{rm'}{m}=\alpha$. Using $m'=4\pi
r^2(\frac{h}{\kappa(n+1)})^n$ at such a point, we obtain
\[
 \begin{aligned}
 \frac{2n}{n-1}\frac{J'}{m'}
 &=3-\alpha-n\frac{Gm}{rh}\\
 &<3-\alpha-n\left(1-\frac{2\alpha}{n+1}\right)
 =-\frac{n(n-3)}{n+1}<0.
 \end{aligned}
\]
Thus $J$ changes sign from positive to negative at every zero, and each zero
is simple. The endpoint signs imply that there is exactly one such zero,
denoted by $r_0$.

\step{Step 3. The kernel and the negative index}
If $H\xi=0$, then $\xi\in E$ by Proposition~\ref{prop:linear-resolvent}.
By \eqref{eq:mass-operator}, $I=-r^2\rho\xi$ solves the same equation
as $J$. At the center $I=O(r^3)$ and $I'=O(r^2)$, and the same
bounds hold for $J,J'$.
Consequently
\[
 \bigl(a(I'J-IJ')\bigr)'=0,\qquad
 \lim_{r\downarrow0}a(I'J-IJ')=0.
\]
Thus $I$ is proportional to $J$ near zero and hence on $(0,R_b)$
by uniqueness for the interior equation. Since $I(R_b)=0$ whereas
$J(R_b)\ne0$, this forces $I=0$ and $\xi=0$.

We next use \eqref{eq:mass-form} to bound the index.
Suppose there are two orthonormal eigenfunctions $\xi_1,\xi_2$ with
eigenvalues $\lambda_1,\lambda_2<0$. Choose a nonzero real linear combination
$\xi=b_1\xi_1+b_2\xi_2$ satisfying the single condition $I(r_0)=0$. On either
side of $r_0$, \eqref{eq:jacobi-mass} gives the Picone identity
\[
 a|I'|^2-\frac{4\pi G}{r^2}|I|^2
 =aJ^2\left|\left(\frac IJ\right)'\right|^2
       +\left(a\frac{J'}{J}|I|^2\right)' .
\]
Since $\xi\in E$, we have $I=O(r^3)$ at zero and
$I=O((R_b-r)^n)$ at the surface. By \eqref{eq:mass-tangent},
$J'/J=O(r^{-1})$ at zero and $J'=O((R_b-r)^{n-1})$
at the surface, where $J(R_b)\ne0$. At $r_0$ the zero of $J$
is simple and $I=O(|r-r_0|)$. Hence
\[
 a\frac{J'}{J}|I|^2=
 \begin{cases}
 O(r^3),&r\downarrow0,\\
 O(|r-r_0|),&r\to r_0,\\
 O((R_b-r)^{2n}),&r\uparrow R_b.
 \end{cases}
\]
Integrating on each side of $r_0$ and passing to the endpoint limits in
\eqref{eq:mass-form}, we obtain
\[
 0>\lambda_1 b_1^2+\lambda_2 b_2^2=\mathfrak q_*[\xi,\xi]
 =4\pi\int_0^{R_b}aJ^2\left|\left(\frac IJ\right)'\right|^2
 \,\mathrm{d}r\ge0 .
\]
This contradiction proves $n^-(H)\le1$.

For the reverse inequality take $\xi=r_*\in E$. Since
$\rho_{\lambda r_*}=\lambda^{-3}\rho_*$, hydrostatic balance gives
$\mathfrak F[\lambda r_*]=(\lambda^{-2}-\lambda^{2-3\gamma})G\mu/r_*^2$.
Differentiating at $\lambda=1$ and pairing with $r_*$ gives
\[
 Hr_*=(3\gamma-4)\frac{G\mu}{r_*^2},\qquad
 \mathfrak q_*[r_*,r_*]=(3\gamma-4)\int_0^M\frac{G\mu}{r_*}\,\mathrm{d}\mu<0.
\]
Thus $n^-(H)=1$. Since the resolvent is compact and the kernel is
trivial, the positive spectrum is bounded away from zero.
\end{proof}
\subsection{A moment bound for the growth rate}\label{sec:moment}

Evaluating the Rayleigh quotient at the dilation $r_*$ gives
\[
 \sigma^2\ge-\frac{\mathfrak q_*[r_*,r_*]}{\|r_*\|_{\mathscr H}^2}
 =(4-3\gamma)\frac{\int_0^M \frac{G\mu}{r_*}\,\mathrm{d}\mu}
                         {\int_0^M r_*^2\,\mathrm{d}\mu}.
\]
We use one integral identity with three different powers of the radius to
evaluate the numerator and bound the denominator.

\begin{corollary}\label{cor:moment}
Let $P(\rho)=\kappa\rho^\gamma$, $\kappa>0$, and
$n=\frac1{\gamma-1}\in(3,5)$. For every regular Lane--Emden star,
\begin{equation}\label{eq:moment-intro}
 \frac{\int_0^M r_*^2\,\mathrm{d}\mu}{MR_b^2}<
 \frac{(6-n)(7-n)}{56},\qquad
 \Theta>\frac{168(n-3)}{n(5-n)(6-n)(7-n)}.
\end{equation}
Let $n_\dagger\in(3,4)$ be the unique solution of
\[
 42(n_\dagger-3)=n_\dagger(5-n_\dagger)(6-n_\dagger)(7-n_\dagger)
\]
and set $\gamma_\dagger=1+1/n_\dagger\simeq1.26438183$. For
$6/5<\gamma\le\gamma_\dagger$ and all sufficiently small $b>0$,
the gas is compressed near the surface on the expanding orbit.
For $\gamma=5/4$ the normalized second moment is less than $3/28$
and $\Theta>7$.
\end{corollary}
\begin{proof}
Let $m=m_*(r)$, $\mathrm{d}m=4\pi r^2\rho_*\,\mathrm{d}r$,
$h=h_*(r)$ and $n=\frac1{\gamma-1}$. Put
\[
 B_j=\int_0^{R_b}m(r)r^j\,\mathrm{d}m(r),\qquad
 I_j(s)=\int_0^s r^j\,\mathrm{d}m(r),\qquad A_g=G B_{-1}.
\]
For $j=0,1,2$, integration by parts with
$h=(n+1)\frac{P}{\rho_*}$ and
$P'(\rho_*)\rho_*'=-\frac{Gm\rho_*}{r^2}$ gives
\begin{equation}\label{moment-balance}
 \int_0^{R_b} r^j h\,\mathrm{d}m
 =4\pi(n+1)\int_0^{R_b}r^{j+2}P\,\mathrm{d}r
 =\frac{(n+1)G}{j+3} B_{j-1}.
\end{equation}
The boundary term $r^{j+3}P$ vanishes at both ends. Integrating
$-h'=\frac{Gm}{r^2}$ from the surface gives a second representation,
\begin{equation*}
 \frac{h(r)}G=m(r)\left(\frac1r-\frac1{R_b}\right)
    +\int_r^{R_b}\left(\frac1s-\frac1{R_b}\right)\mathrm{d}m(s).
\end{equation*}
Multiply by $r^j\,\mathrm{d}m(r)$ and use Tonelli's theorem to interchange
the integrals. By \eqref{moment-balance},
\begin{equation}\label{moment-representation}
 \frac{n+1}{j+3}B_{j-1}
 =B_{j-1}-\frac{B_j}{R_b}
       +\int_0^{R_b}\left(\frac1s-\frac1{R_b}\right)I_j(s)\,\mathrm{d}m(s).
\end{equation}
All integrals are finite since $m=O(r^3)$ at the center. Taking $j=0$ and
using $I_0=m$ and $B_0=\frac{M^2}{2}$, we obtain
\begin{equation*}
 \frac{n+1}{3}A_g=\int_0^{R_b}h\,\mathrm{d}m=2A_g-\frac{GM^2}{R_b},
 \qquad A_g=\frac{3GM^2}{(5-n)R_b}.
\end{equation*}

Since the equilibrium density $\rho_*$ is strictly decreasing,
\[
 \left(\frac{m(r)}{r^3}\right)'
 =-\frac{12\pi}{r^4}\int_0^r(\rho_*(s)-\rho_*(r))s^2\,\mathrm{d}s<0.
\]
Thus $m(r)>m(s)(r/s)^3$ for $0<r<s$, and for $j=1,2$ we get
\begin{equation*}
 I_j(s)=s^jm(s)-j\int_0^s r^{j-1}m(r)\,\mathrm{d}r
             <\frac{3}{j+3}s^j m(s).
\end{equation*}
Substituting this bound in \eqref{moment-representation}, we find
\[
 \frac{n+1}{j+3}B_{j-1}<
 \left(1+\frac{3}{j+3}\right)
                 \left(B_{j-1}-\frac{B_j}{R_b}\right).
\]
Rearranging and applying the resulting inequality successively for $j=1$ and
$j=2$, we obtain
\begin{equation*}
 B_j<R_b\frac{j+5-n}{j+6}B_{j-1},\qquad
 B_2<\frac{(6-n)(7-n)}{56}R_b^2 B_0.
\end{equation*}
Integrate $r^2$ against $\mathrm{d}(m^2-Mm)$ to find
\begin{equation*}
 2B_2-M I_2(R_b)=2\int_0^{R_b}r m(r)(M-m(r))\,\mathrm{d}r>0.
\end{equation*}
Using $2B_0=M^2$ we conclude that
\[
 \frac{I_2(R_b)}{MR_b^2}<\frac{2B_2}{M^2R_b^2}
 <\frac{(6-n)(7-n)}{56}.
\]
Substituting this bound and the identity for $A_g$ into the Rayleigh quotient
and using $4-3\gamma=\frac{n-3}{n}$, we find
\begin{equation*}
 \sigma^2\ge(4-3\gamma)\frac{A_g}{I_2(R_b)}
   >\frac{168(n-3)}{n(5-n)(6-n)(7-n)}\,\frac{GM}{R_b^3}.
\end{equation*}
At $n=4$ we obtain $\frac{I_2(R_b)}{MR_b^2}<\frac3{28}$ and $\Theta>7$. The
lower bound for $\Theta$ increases strictly from $0$ to $+\infty$ on $(3,5)$,
since $(n-3)/n$ increases and each of $5-n,6-n,7-n$ decreases.
This lower bound equals four at a unique $n_\dagger\in(3,4)$.
The strict inequality above gives
$\Theta>4$ even at $n=n_\dagger$, and hence throughout $[n_\dagger,5)$. The
compression assertion follows from Theorem~\ref{thm:density}.
\end{proof}

The moment of inertia about a central axis is
$I=(8\pi/3)\int_0^{R_b}\rho_*r^4\,\mathrm{d}r
=\tfrac23\int_0^M r_*^2\,\mathrm{d}\mu$.
Thus \eqref{eq:moment-intro} bounds $3I/(2MR_b^2)$, a ratio
approximated by Yip and Leung \cite{YipLeung} in their study of tidal
deformations.

\subsection{Dependence of the growth rate on the polytropic index}
To study the roots of $\Theta(n)=4$, we must compare the lowest eigenvalues
for different $n$. Both the radius of the star and the order to which the
density vanishes at the surface depend on the index.

\begin{proposition}\label{prop:critical-index}
For polytropes with $3<n<5$, the ratio $\Theta$ depends only
on $n$. It is real analytic and satisfies
\[
 \lim_{n\downarrow3}\Theta(n)=0,\qquad
 \lim_{n\uparrow5}\Theta(n)=+\infty .
\]
The set of $n$ with $\Theta(n)=4$ is nonempty, finite and
contained in $(3,n_\dagger)$.
\end{proposition}
\begin{proof}
\step{Step 1. Normalization of the equilibrium}
Set $a_n^2=\frac{h(0)}{4\pi G\rho_c}$ and write
$h(r)=h(0)\theta_n(\frac{r}{a_n})$. Then
\[
 (z^2\theta_n')'=-z^2(\theta_n)_+^n,\qquad
 \theta_n(0)=1,\qquad\theta_n'(0)=0 .
\]
The positive part continues the solution past its first zero
$Z_n=R_b/a_n$. Step~1 of the proof of
Proposition~\ref{prop:polytropic-spectral} gives $Z_n<\infty$
also for $n=3$, and
$Z_n^2\theta_n'(Z_n)=-\int_0^{Z_n}t^2\theta_n(t)^n\,\mathrm{d}t<0$.

Throughout the rest of this proof $s=r/R_b$ denotes the normalized
physical radius. Thus $1-s\sim y^2$ near the surface in the mass
chart of Subsection~\ref{sec:equilibrium}. Set
$f_n(s)=\theta_n(Z_ns)$ for $0\le s\le1$.

\step{Step 2. Fixing the first zero}
To prove analytic dependence we stop at the first zero and treat its location
as an unknown. Fix $3\le n_*<5$. In the affine space of complex $C^2[0,1]$
functions with $f(0)=1$, $f'(0)=0$, $f(1)=0$, consider
\[
 \mathcal A(f,Z,n)=f''+2f'/s+
 Z^2(1-s)^n\exp(n\log F_f),\qquad F_f=f/(1-s).
\]
Here $f'/s=\int_0^1 f''(ts)\,\mathrm{d}t$, and
$F_f(s)=-\int_0^1f'(s+t(1-s))\,\mathrm{d}t$ shows that division by $1-s$ maps
the subspace of $C^2$ functions vanishing at $1$ continuously into $C^1$. For
$f=f_{n_*}$ this quotient is positive on $[0,1]$. On a complex neighborhood
its values stay in a compact subset of the right half-plane. The local power
series for the logarithm then defines a holomorphic map into $C^1$. For
$0<\varepsilon<\operatorname{Re} n$ and $0<x\le1$,
\[
 \frac{|x^n(\log x)^j|}{j!}
 \le \varepsilon^{-j} e^{-\varepsilon|\log x|}
           \frac{(\varepsilon|\log x|)^j}{j!}
 \le\varepsilon^{-j}.
\]
Thus $n\mapsto x^n$, extended by zero at $x=0$, is holomorphic into $C[0,1]$
for $\operatorname{Re}n>0$. It follows that $\mathcal A$ is holomorphic with
values in $C[0,1]$.

At the real base point write $n=n_*$, $Z=Z_n$, $f=f_n$.
The derivative in $(f,Z)$ is
\[
 (v,z)\longmapsto\mathcal L v+2Zzf^n,\qquad
 \mathcal L v=v''+2v'/s+av,\quad a=nZ^2 f^{n-1}.
\]
Given $g\in C[0,1]$, first impose only the two conditions $v(0)=v'(0)=0$. The
equation $\mathcal Lv=g$ is then equivalent to
\[
 v=T(g-av),\qquad Tu(s)=\int_0^s(t-t^2/s)u(t)\,\mathrm{d}t.
\]
Since the Volterra kernel is bounded by one, the $j$th iterate of $v\mapsto
T(av)$ has norm at most $\|a\|_\infty^j/j!$ on $C[0,1]$. The Neumann series
gives a unique solution. Also $v'/s=\int_0^1t^2(g-av)(st)\,\mathrm{d}t$ and
$v''=g-av-2v'/s$, so $v''(0)=g(0)/3$ and $\|v\|_{C^2}\le C\|g\|_\infty$. The
same integral representation for $f''$ gives $f\in C^3$ since $f^n\in C^1$.
Differentiating the equation for $f$ with respect to $s$, we find
\[
 v_Z=sf'/Z,\qquad \mathcal Lv_Z=-2Z f^n,\qquad
 v_Z(0)=v_Z'(0)=0,\qquad v_Z(1)=f'(1)/Z\ne0.
\]
Thus $(v+zv_Z,z)$ with $z=-v(1)/v_Z(1)$ is the unique preimage of $g$
satisfying the third boundary condition. The analytic implicit function
theorem gives a branch which is real for real $n$ by uniqueness. Since $Z>0$
and $F_f>0$, the solution of the center problem first vanishes at $Z$. This
proves real analyticity of $(f_n,Z_n)$, including a local continuation at
$n=3$. In particular, $\int_0^1s^2 f_n^n\,\mathrm{d}s$ is real analytic
in $n$ and strictly positive at $n=3$ since $f_3>0$ on $[0,1)$.

\step{Step 3. The Rayleigh quotient}
Set
\[
 w_n=s^2 f_n^n,\qquad p_n=\frac{f_n}{n Z_n^2},\qquad
 V_n=-\frac4{s^3}\int_0^s w_n(t)\,\mathrm{d}t,\qquad
 C_su=u'+\frac{2u}{s}.
\]
For $\xi(r)=u(s)$, the relations $c_*^2=\frac hn$ and
$R_b=a_n Z_n$ give
\[
 \mathrm{d}m=4\pi\rho_c R_b^3 w_n\,\mathrm{d}s,\quad
 \frac{c_*^2}{R_b^2}=4\pi G\rho_c p_n,\quad
 -\frac{4Gm}{r^3}=4\pi G\rho_c V_n,\quad
 C_*\xi=\frac1{R_b}C_su .
\]
Define
\[
 \mathcal Q_n[u]=\int_0^1 w_n\big(p_n|C_su|^2+V_n|u|^2\big)\,\mathrm{d}s,
 \qquad \|u\|_n^2=\int_0^1w_n|u|^2\,\mathrm{d}s .
\]
By \eqref{complete-form} and the Rayleigh principle,
\begin{equation}\label{eq:theta-quotient}
 \lambda_n:=\inf_{0\ne u\in C_c^\infty(0,1)}
       \frac{\mathcal Q_n[u]}{\|u\|_n^2}
 =-\frac{\sigma^2}{4\pi G\rho_c},\qquad
 \Theta(n)=\frac{-\lambda_n}{\int_0^1 w_n\,\mathrm{d}s}.
\end{equation}
The change of coordinates is smooth in the interior, so the test functions in
this infimum form a core. The second equality follows from $M=4\pi\rho_c
R_b^3\int_0^1 w_n\,\mathrm{d}s$. Thus the quotient depends only on $n$.

\step{Step 4. An analytic family on a fixed form domain}
Fix $3<n_*<5$ and put $\mathscr H_*=L^2(w_*\,\mathrm{d}s)$, where a subscript
$*$ on a dimensionless coefficient denotes evaluation at $n_*$. For real $n$,
multiplication by $h_n=(w_*/w_n)^{1/2}$ is unitary from $\mathscr H_*$ onto
$L^2(w_n\,\mathrm{d}s)$ and preserves $C_c^\infty(0,1)$ bijectively. It need
not be bounded on $\mathscr H_*$ itself. With $F_n=f_n/(1-s)$ put
\[
 \begin{aligned}
 \frac{p_n}{1-s}&=\frac{F_n}{nZ_n^2},\\
 d_n&=(1-s)\frac{h_n'}{h_n}
 =\frac{n-n_*}{2}+\frac{1-s}{2}
 \left(n_*\frac{F_{n_*}'}{F_{n_*}}-n\frac{F_n'}{F_n}\right).
 \end{aligned}
\]
These coefficients and $V_n(s)=-4\int_0^1t^2 f_n(st)^n\,\mathrm{d}t$
extend holomorphically in $n$ with values in $C[0,1]$ by Step~2.

Let $\mathcal V_*$ be the completion of the core in the norm $(\mathcal
Q_*[u]+\Lambda\|u\|_*^2)^{1/2}$, with $\Lambda$ large. The embedding
$i:\mathcal V_*\to\mathscr H_*$ is compact by
Proposition~\ref{prop:linear-resolvent} and the change of variables in
Step~3. On the core define
\[
 \mathcal D_s u=\sqrt{1-s}\,C_su,\qquad
 \mathcal M_s u=\frac{u}{\sqrt{1-s}} .
\]
Since $\min F_{n_*}>0$ and $V_*$ is bounded, we have
$\|\mathcal D_s u\|_*^2+\|u\|_*^2\lesssim\|u\|_{\mathcal V_*}^2$.
To bound $\mathcal M_s u$ it suffices to work near the surface.
In the chart $y$ we have $1-s\sim y^2$ and
$|\mathrm{d}s|\sim y\,\mathrm{d}y$. Thus for fixed small $\ell>0$,
\[
 \int_{y<\ell}\frac{w_*|u|^2}{1-s}\,\mathrm{d}s
 \lesssim\int_0^\ell y^{2n_*-1}|u|^2\,\mathrm{d}y
 \lesssim\int_0^{2\ell} y^{2n_*+1}(|u_y|^2+|u|^2)\,\mathrm{d}y
 \lesssim\|u\|_{\mathcal V_*}^2 .
\]
Here we used \eqref{eq:profile-hardy} in dimension $2n_*+2$
and \eqref{form-norm-physical}. Both $\mathcal D_s$ and
$\mathcal M_s$ therefore extend to bounded
maps $\mathcal V_*\to\mathscr H_*$.

On the core $C_s(h_nu)=h_n(C_su+h_n'u/h_n)$. We polarize the form after
pulling it back for real $n$ and then extend its coefficients
holomorphically. This gives
\[
 \begin{aligned}
 B_n(u,v)=\int_0^1 w_*\bigg\{&
 \frac{F_n}{nZ_n^2}
  (\mathcal D_s u+d_n\mathcal M_s u)
  (\overline{\mathcal D_s v}+d_n\overline{\mathcal M_s v})\\
 &+(V_n+\Lambda)u\bar v\bigg\}\,\mathrm{d}s .
 \end{aligned}
\]
Here the same $d_n$ occurs in both factors. For real $n$ it is
real, so continuing the coefficients in this way preserves
holomorphic dependence on $n$. The preceding estimates imply that
$A_n:\mathcal
V_*\to\mathcal V_*^*$, $(A_nu)(v)=B_n(u,v)$, is holomorphic in operator norm.
Here $\mathcal V_*^*$ denotes the anti-dual. At $n_*$ the operator is the
Riesz isomorphism. For real $n$ near $n_*$ we have $\frac12\|u\|_{\mathcal
V_*}^2\le B_n(u,u)\le2\|u\|_{\mathcal V_*}^2$. Since multiplication by $h_n$
maps the core onto itself, completion gives the full unitary pullback of the
shifted form.

\step{Step 5. The lowest eigenvalue}
Let $(i^*f)(v)=\langle f,iv\rangle_*$. The Neumann series for $A_n^{-1}$ and
compactness of $i$ show that $K_n=iA_n^{-1}i^*$ is a holomorphic family of
compact operators near $n_*$. For real $n$ it is the pullback of the shifted
resolvent. Its largest eigenvalue at $n_*$ is $(\Lambda+\lambda_{n_*})^{-1}$,
simple and isolated by Proposition~\ref{prop:polytropic-spectral}. Take a
positively oriented small circle $\mathcal C$ enclosing this point alone and
excluding zero. The resolvent series on $\mathcal C$ converges uniformly for
nearby $n$, so
\[
 P_n=\frac1{2\pi i}\int_{\mathcal C}(z-K_n)^{-1}\,\mathrm{d}z
\]
is holomorphic. For real $n$ it is the spectral projection by the spectral
theorem for compact self-adjoint operators. Its rank is one since
$\|P_n-P_{n_*}\|<1$ makes each projection injective on the other's range. For
a unit vector $e_*$ in the range of $P_{n_*}$, the quotient $\langle
K_nP_ne_*,e_*\rangle_*/\langle P_ne_*,e_*\rangle_*$ is thus a holomorphic
function of $n$ equal to the eigenvalue for real $n$. Its reciprocal minus
$\Lambda$ remains negative and hence equals $\lambda_n$, the only negative
eigenvalue. By \eqref{eq:theta-quotient}, $\Theta$ is real analytic on
$(3,5)$.

\step{Step 6. The limits at $n=3$ and $n=5$}

We return to the physical radius $r$ and write $\mathfrak q_*$
for the form of the equilibrium at index $n$. For a real,
compactly supported displacement $\xi=rv$,
\[
 |C_*(rv)|^2-C_*r\,C_*(rv^2)
 =(3v+rv')^2-3(3v^2+2rvv')=r^2|v'|^2 .
\]
It follows from \eqref{complete-form} and the dilation identity
$Hr=(3\gamma-4)\frac{Gm}{r^2}$ that
\[
 \begin{aligned}
 \mathfrak q_*[\xi,\xi]
 &=\mathfrak q_*[r,rv^2]+\int_0^{R_b}c_*^2 r^2|v'|^2\,\mathrm{d}m\\
 &=\int_0^{R_b}\left(c_*^2 r^2|v'|^2
           +(3\gamma-4)\frac{Gm}{r^3}|\xi|^2\right)\mathrm{d}m .
 \end{aligned}
\]
Since $\frac{m}{r^3}\le\frac{4\pi\rho_c}{3}$ and $3\gamma-4<0$, taking the
infimum over displacements gives
\[
 0<\Theta(n)\le\frac{4-3\gamma}{3\int_0^1w_n\,\mathrm{d}s}
 \longrightarrow0\qquad(n\downarrow3).
\]
The denominator has a positive limit at $n=3$ by Step~2. As $n\uparrow5$, the
lower bound in \eqref{eq:moment-intro} diverges. Since $\Theta(n)>4$ for
$n_\dagger\le n<5$, continuity gives at least one root of $\Theta-4$ and
places all the roots in a compact subinterval of $(3,n_\dagger)$. Analyticity
and the limit at $3$ exclude an accumulation point there.
\end{proof}

\subsection{Scaling of the analytic curves}
Fix $\kappa,G>0$ and $\frac{6}{5}<\gamma<\frac{4}{3}$. Let $\nu_0$ be a
reference central density, with equilibrium mass $M_0$ and radius
$R_{b,0}$. For a central density $\nu>0$, set $\lambda_\rho=\frac{\nu}{\nu_0}$ and put
\[
 L=\lambda_\rho^{\frac{\gamma-2}{2}},\qquad B=\lambda_\rho^{\frac{3\gamma-4}{2}}=\lambda_\rho L^3.
\]
If $R_0(t,\mu_0)$ solves the polytropic radius equation with
mass $M_0$, define
\begin{equation}\label{poly-dynamic-scaling}
 R_\nu(t,\mu)=L R_0(\sqrt{\lambda_\rho}\,t,\frac\mu B),\qquad
 0\le\mu\le M_\nu:=BM_0.
\end{equation}
Indeed, $(R_\nu)_\mu=(L/B)(R_0)_{\mu_0}$ and
$\rho_{R_\nu}=(B/L^3)\rho_{R_0}=\lambda_\rho\rho_{R_0}$ at
$\mu_0=\mu/B$. The factors multiplying the acceleration, pressure
force and gravitational force in \eqref{intro-radius} coincide since
\[
 \lambda_\rho L=\frac{L^2\lambda_\rho^\gamma}{B}=\frac B{L^2}.
\]
Thus \eqref{poly-dynamic-scaling} maps solutions to solutions and
takes the reference star to the star of central density $\nu$, mass
$BM_0$ and radius $LR_{b,0}$.

For $q^{(\nu)}(\mu)=Lq(\mu/B)$, linearization at the reference star
and a change of variables give
\[
 H_\nu q^{(\nu)}(\mu)=\lambda_\rho L(H_0q)\left(\frac\mu B\right),\qquad
 \|q^{(\nu)}\|_{\mathscr H_\nu}^2
 =L^2 B\|q\|_{\mathscr H_0}^2,
\]
where subscripts specify the central density. Taking the normalized
positive eigenfunctions $\phi_0,\phi_\nu$ for the negative eigenvalues
$-\sigma_0^2,-\sigma_\nu^2$ gives
\begin{equation}\label{poly-rate-scaling}
 \sigma_\nu=\sqrt{\lambda_\rho}\,\sigma_0,\qquad
 \phi_\nu(\mu)=B^{-\frac{1}{2}}\phi_0(\frac\mu B).
\end{equation}
Let $\widehat Q_0,\widehat Q_\nu$ be the curves of
Theorem~\ref{thm:one-mode} with Taylor coefficients $q_{0,k},q_{\nu,k}$
and parameter radii $b_{*,0},b_{*,\nu}$. For
$|b|<\min\{b_{*,\nu},L\sqrt B\,b_{*,0}\}$ we have
\begin{equation}\label{poly-graph-scaling}
 \begin{aligned}
 \widehat Q_\nu(b,\mu)&=L\widehat Q_0\left(\frac b{L\sqrt B},\frac\mu B\right),\\
 q_{\nu,k}(\mu)&=L^{1-k}B^{-k/2}q_{0,k}(\mu/B),\qquad k\ge1 .
 \end{aligned}
\end{equation}
Indeed, $b\partial_b$ is unchanged by $b\mapsto b/(L\sqrt B)$.
Consequently the rescaled curve satisfies \eqref{scalar-invariance}
at density $\nu$, since both the acceleration and the force are
multiplied by $\lambda_\rho L$. Its derivative at zero is
$B^{-1/2}\phi_0(\mu/B)=\phi_\nu(\mu)$. Uniqueness in
\eqref{scalar-recursion} identifies its Taylor series and proves
\eqref{poly-graph-scaling}. The two orbits at any central density are
therefore obtained by scaling and time translation. In particular,
$\Theta_\nu/\Theta_0=\lambda_\rho L^3/B=1$.

For $\gamma=5/4$, for example, $d=10$ and
\[
 M_\nu/M_0=\lambda_\rho^{-1/8},\qquad
 R_{b,\nu}/R_{b,0}=\lambda_\rho^{-3/8},\qquad
 \sigma_\nu/\sigma_0=\lambda_\rho^{1/2}.
\]
By Corollary~\ref{cor:even}, the radius and its time derivatives
extend smoothly and evenly across $y=(1-\mu/M)^{1/10}=0$.
At each central density, \eqref{eq:moment-intro} gives $\Theta>7$.
Thus for all sufficiently small $b>0$ the gas near the surface
is compressed on the expanding orbit.

\subsection{Ancient solutions at critical mass}\label{sec:mass-critical}
For the global pressure law $P(\rho)=\kappa\rho^{4/3}$, $\kappa>0$,
we have $d=8$, $F\equiv4\kappa/3$ and $n=3$.
Both forces in \eqref{intro-radius} scale by $\lambda^{-2}$ under
$R\mapsto\lambda R$. Thus every dilation $\lambda r_*$, $\lambda>0$,
is an equilibrium of the same mass, with Eulerian density
$\lambda^{-3}\rho_*(r/\lambda)$.
Differentiating at $\lambda=1$ gives the perturbation
$-3\rho_*(r)-r\rho_*'(r)$ with one node studied by Chavanis
\cite[(57)--(59) and Fig.~6]{Chavanis}.
The surface threshold in Theorem~\ref{thm:density} occurs away from
critical mass. Indeed, $\Theta(n)\to0$ as $n\downarrow3$ and
all roots of $\Theta(n)=4$ lie in $(3,n_\dagger)$ by
Proposition~\ref{prop:critical-index}.

We retain the strong solution class \eqref{strong-class} and require
both stretches $R/r_*$ and $R_\mu/(r_*)_\mu$ to have a positive lower
bound $c_J$ up to the spatial endpoints on each compact time interval
$J$, including $[s,0]$ for ancient solutions. We dispense with a
uniform density bound on the whole past. On $J$ we have
\[
 \rho_R=\rho_*\left[\left(\frac R{r_*}\right)^2
                \frac{R_\mu}{(r_*)_\mu}\right]^{-1}\le c_J^{-3}\rho_*,
\]
so we may choose $Z_*(J)>Z_0(J)>\max\{1,c_J^{-1/2}\}\rho_c^{1/6}$.

The $E$ norm bounds both stretches from above on $J$.
Thus the factors $A,B$ in the center chart \eqref{eq:center-force}
and $R,\ell,\varrho$ in the surface chart \eqref{force-smooth-formula}
are bounded above and away from zero there. Together with
\eqref{eq:interior-force} these formulas give the force in $Y$.
The specific internal energy $3\kappa\rho_R^{1/3}$ and its time
derivative are $O_J(\rho_*^{1/3})$, while $\mu/R$ and its time
derivative are $O_J(\mu^{2/3})$ near the center.
For $k=R_t,R$ the boundary term $R^2kP(\rho_R)$ is $O_J(\mu)$
at the center and $O_J(y^8)$ at the surface. Consequently the first
variation \eqref{eq:first-variation} and energy conservation
\eqref{energy-conserved} hold on every such interval, with the
same energy on overlapping intervals.

\begin{proposition}\label{prop:mass-critical}
Let $r_*$ be a regular Lane--Emden star of mass $M$ for
$P(\rho)=\kappa\rho^{4/3}$. Then $H\ge0$ and
$\ker H=\operatorname{span}\{r_*\}$.
For every ancient strong solution of mass $M$ there exists
$v_-\in\mathscr H$ such that
\[
 \mathscr E(R(t),R_t(t))=\tfrac12\|v_-\|_{\mathscr H}^2,\qquad t\le0.
\]
As $t\to-\infty$,
\begin{equation}\label{eq:critical-speed}
 \|R_t(t)-v_-\|_{\mathscr H}
 +\left\|\frac{R(t)}t-v_-\right\|_{\mathscr H}
 =o(|t|^{-1/2}).
\end{equation}
Moreover, the following conditions are equivalent.
\[
 \sup_{t\le0}\|R(t)\|_{\mathscr H}<\infty,\quad
 \liminf_{t\to-\infty}\frac{\|R(t)\|_{\mathscr H}}{|t|}=0,\quad
 \mathscr E=0,\quad R=\lambda r_*\ \text{for a constant }\lambda>0 .
\]
\end{proposition}

\begin{proof}
The dilation mode precludes \eqref{reflected-equivalence}.
We use positivity of the full potential energy and a virial identity
to identify the limiting velocity. To obtain the rate in
\eqref{eq:critical-speed} we shall also need a separate bound on the
internal energy.

\step{Potential energy}
For the sharp inequality in density variables see Cheng, Cheng and Lin
\cite[Theorem~3.1, (1.14)--(1.15)]{ChengChengLin2025}.
We derive a formula in mass coordinates that will also apply after
restricting a solution to its inner shells. For now take any
$R\in C^1(0,M)$ with $R_\mu>0$, $R\sim r_*$ and $\rho_R$ bounded.
We allow positive density at $\mu=M$.
In the variable $r=r_*(\mu)$ write $P_*=P(\rho_*)$ and set
\[
 A=\frac Rr,\qquad \theta=\frac{rR_r}{R},\qquad
 R_r=A\theta,\qquad \rho_R=\frac{\rho_*}{A^3\theta}.
\]
Since $rA_r=A(\theta-1)$, we have
$\partial_r(r^3/A)=r^2(4-\theta)/A$. Hydrostatic balance
\eqref{eq:hydrostatic} and integration by parts give
\[
 \int_0^M\frac{G\mu}{R}\,\mathrm{d}\mu
 =-4\pi\int_0^{R_b}\frac{r^3}{A}P_*'(r)\,\mathrm{d}r
 =\int_0^M\frac{P_*}{\rho_* A}(4-\theta)\,\mathrm{d}\mu .
\]
To justify the endpoint limits, first integrate over compact
subintervals of $(0,R_b)$. Since $A\sim1$, $r^3P_*/A$ tends to zero
at both ends and $\mu/R=O(\mu^{2/3})$ at the center. The integral
of $P_*/(\rho_* A)$ is finite, so by monotone convergence
$\theta P_*/(\rho_* A)$ is integrable as well. Subtracting the
gravitational term from the internal energy gives
\begin{equation}\label{eq:critical-potential}
 \mathscr E(R,0)=\int_0^M\frac{P_*}{\rho_* A}
       \bigl(3\theta^{-1/3}+\theta-4\bigr)\,\mathrm{d}\mu\ge0 .
\end{equation}
The factor in parentheses has derivative $1-\theta^{-4/3}$ and
vanishes at its unique minimum $\theta=1$. Thus equality holds
precisely when $A$ is constant in space.

For real $\xi\in E$ take $R=r+s\xi$ with $|s|$ small. Then
$\theta-1=sr(\xi/r)'/(1+s\xi/r)$, where both $\xi/r$ and
$r(\xi/r)'=\xi_r-\xi/r$ are bounded. Since the second derivative of
$3\theta^{-1/3}+\theta-4$ at one is $4/3$, Lemma~\ref{lem:forms}\textup{(i)}
and differentiation under the integral give
\[
 \mathfrak q_*[\xi,\xi]
 =\left.\frac{\mathrm{d}^2}{\mathrm{d}s^2}\mathscr E(r_*+s\xi,0)\right|_{s=0}
 =\int_0^M\frac{4P_*}{3\rho_*}\,r^2
       \left|\partial_r\left(\frac{\xi}{r}\right)\right|^2\,\mathrm{d}\mu .
\]
Indeed, the differentiated integrand is bounded by $C_\xi P_*/\rho_*$.
Since $E$ is dense in $V$ by \eqref{eq:V}, we obtain $H\ge0$.
Moreover, $r_*\in E$ by Lemma~\ref{lem:equilibrium}, and differentiating
$\mathfrak F[\lambda r_*]=\lambda^{-2}\mathfrak F[r_*]=0$ at
$\lambda=1$ gives $Hr_*=0$. The kernel is one-dimensional by
Lemma~\ref{lem:trace}.

\step{The virial identity and the common limit}
For an ancient strong solution put $I(t)=\tfrac12\|R(t)\|_{\mathscr H}^2$
and $K(t)=\tfrac12\|R_t(t)\|_{\mathscr H}^2$. By \eqref{energy-conserved}
and \eqref{eq:critical-potential}, the energy
$\mathscr E=\mathscr E(R,R_t)$ is constant and $\mathscr E\ge K(t)$.
Since $R_{tt}\in\mathscr H$, we may test \eqref{intro-radius} against
$R$. Using $\partial_\mu(4\pi R^3)=3/\rho_R$ and the vanishing of
$R^3P(\rho_R)$ at both endpoints gives
\[
 I''(t)=2K(t)+3\int_0^M\frac{P(\rho_R)}{\rho_R}\,\mathrm{d}\mu
              -\int_0^M\frac{G\mu}{R}\,\mathrm{d}\mu
       =K(t)+\mathscr E .
\]
For $t<0$, completing the square gives the nonnegative quantity
\[
 J(t):=I'(t)-\frac{I(t)}t-t\mathscr E
 =|t|\left(\tfrac12\left\|R_t(t)-\frac{R(t)}t\right\|_{\mathscr H}^2
                    +\mathscr E-K(t)\right)\ge0 .
\]
The virial identity yields
\[
 J'(t)=K(t)-\frac{I'(t)}t+\frac{I(t)}{t^2}
 =\tfrac12\left\|R_t(t)-\frac{R(t)}t\right\|_{\mathscr H}^2\ge0 .
\]
It follows that $J_-=\lim_{t\to-\infty}J(t)$ exists and
$0\le J_-\le J(t)\le J(-1)$ for $t\le-1$. In particular,
\begin{equation}\label{eq:critical-defect}
 0\le\mathscr E-K(t)\le\frac{J(-1)}{|t|},\qquad
 \left\|R_t(t)-\frac{R(t)}t\right\|_{\mathscr H}^2
 \le\frac{2J(-1)}{|t|}.
\end{equation}
For $s<t\le-1$, integration of
$\partial_\tau(R/\tau)=(R_\tau-R/\tau)/\tau$ at fixed $\mu$
and Cauchy--Schwarz give
\begin{equation}\label{eq:critical-tail}
 \left|\frac{R(t,\mu)}t-\frac{R(s,\mu)}s\right|^2
 \le\frac1{|t|}\int_s^t
 \left|R_\tau(\tau,\mu)-\frac{R(\tau,\mu)}{\tau}\right|^2\,\mathrm{d}\tau .
\end{equation}
Integrating in $\mu$ bounds the squared distance in $\mathscr H$
by $2(J(t)-J(s))/|t|$. Hence $R(t)/t$ is Cauchy in $\mathscr H$
as $t\to-\infty$. Denoting its limit by $v_-$ and letting
$s\to-\infty$, we obtain
\[
 \left\|\frac{R(t)}t-v_-\right\|_{\mathscr H}^2
 \le\frac{2(J(t)-J_-)}{|t|}=o(|t|^{-1}).
\]
In particular, \eqref{eq:critical-defect} and the triangle inequality give
\[
 \|R_t(t)-v_-\|_{\mathscr H}
 +\|R(t)/t-v_-\|_{\mathscr H}
 \le 3\sqrt{2J(-1)}\,|t|^{-1/2},\qquad t\le-1 .
\]
Passing to the limit in \eqref{eq:critical-defect} gives
\[
 \mathscr E=\lim_{t\to-\infty}K(t)
 =\tfrac12\|v_-\|_{\mathscr H}^2=\lim_{t\to-\infty}\frac{I(t)}{t^2}.
\]
Thus $\liminf_{t\to-\infty}|t|^{-1}\|R(t)\|_{\mathscr H}=0$ implies
$\mathscr E=0$. Then $K(t)=0$ at all times and equality
in \eqref{eq:critical-potential} gives $R=\lambda r_*$ with $\lambda$
constant. Conversely every $\lambda>0$ gives a static solution
with bounded second moment, since $\rho_{\lambda r_*}=\lambda^{-3}\rho_*$
and $\mathfrak F[\lambda r_*]=0$. This proves the equivalences and
\eqref{eq:critical-speed} in the static case.

\step{A bound on the internal energy}
Suppose henceforth that the solution is nonstationary. For $s\ge1$ put
$Q(s)=R(-s)/s$. Then $Q(s)\to-v_-\ne0$ in $\mathscr H$.
We claim that for all sufficiently large $s$,
\begin{equation}\label{eq:scaled-shells}
 Q(s,\mu_2)^3-Q(s,\mu_1)^3\ge c(\mu_2-\mu_1)^4,\qquad
 0\le\mu_1<\mu_2\le M .
\end{equation}
The constant may depend on the solution.

For $0<b\le M$ write
\[
 \mathscr U_b(Q)=3\kappa\int_0^b\rho_Q^{1/3}\,\mathrm{d}\mu,\qquad
 \mathscr W_b(Q)=\int_0^b\frac{G\mu}{Q}\,\mathrm{d}\mu,\qquad
 \rho_Q=(4\pi Q^2Q_\mu)^{-1}.
\]
Both terms are homogeneous of degree $-1$ in the radius. Thus
\eqref{eq:critical-defect} gives only the bound on their difference
\[
 0\le\mathscr U_M(Q)-\mathscr W_M(Q)
 =\mathscr E(Q,0)=s(\mathscr E-K(-s))\le J(-1).
\]
Choose $a\in(0,M)$ such that $\|v_-\|_{L^2(0,a)}>0$. Since $Q$ is
increasing in $\mu$, for large $s$ we have
\[
 Q(s,a)\ge a^{-1/2}\|Q(s)\|_{L^2(0,a)}
 \ge (2\sqrt a)^{-1}\|v_-\|_{L^2(0,a)}.
\]
For the inner shells set $\alpha=a/M$ and $\widetilde Q(\mu)=Q(s,\alpha\mu)$.
At fixed $s$, $\widetilde Q\sim r_*$ since $Q(s)\sim r_*$ and
$r_*(\alpha\mu)/r_*(\mu)$ tends to $\alpha^{1/3}$ at the center
and to $r_*(a)/R_b>0$ at the surface. Also
$\rho_{\widetilde Q}(\mu)=\alpha^{-1}\rho_Q(s,\alpha\mu)$ is bounded.
Applying \eqref{eq:critical-potential} to $\widetilde Q$ gives
\[
 0\le\mathscr E(\widetilde Q,0)
 =\alpha^{-4/3}\mathscr U_a(Q)-\alpha^{-2}\mathscr W_a(Q).
\]
Hence $\mathscr W_a(Q)\le\alpha^{2/3}\mathscr U_M(Q)$, and
\[
 (1-\alpha^{2/3})\mathscr U_M(Q)
 \le \mathscr E(Q,0)+\mathscr W_M(Q)-\mathscr W_a(Q)
 \le J(-1)+\frac{G(M^2-a^2)}{2Q(s,a)}\le C .
\]
Thus $\mathscr U_M(Q)$ is uniformly bounded. To prove
\eqref{eq:scaled-shells} apply H\"older's inequality to
$1=\rho_Q^{1/4}\rho_Q^{-1/4}$, obtaining
\[
 (\mu_2-\mu_1)^4
 \le \left(\int_{\mu_1}^{\mu_2}\rho_Q^{1/3}\,\mathrm{d}\mu\right)^3
      \int_{\mu_1}^{\mu_2}\frac{\mathrm{d}\mu}{\rho_Q}
 \le \left(\frac{\mathscr U_M(Q)}{3\kappa}\right)^3
      \frac{4\pi}{3}\big(Q(s,\mu_2)^3-Q(s,\mu_1)^3\big).
\]

\step{The velocity error}
Write $j(s)=J(-s)$ and use $\|\cdot\|$ for the norm in $\mathscr H$
in the rest of the proof. Since $R_t(-s)=-Q-sQ_s$ and
$\mathfrak F[sQ]=s^{-2}\mathfrak F[Q]$, we have
\begin{equation}\label{eq:scaled-virial}
 (s^2Q_s)_s=-s^{-1}\mathfrak F[Q],\qquad
 j(s)=\mathscr E(Q,0)+\tfrac12s^3\|Q_s\|^2,\qquad
 j'(s)=-\tfrac12s^2\|Q_s\|^2 .
\end{equation}
We will show that $\mathscr E(Q(s),0)\to J_-$ by comparing the
potential energy at the right endpoint of $[S,2S]$ with its average
with respect to $\mathrm{d}s/s$. It will follow that $s^3\|Q_s\|^2\to0$.

By positivity of the potential and \eqref{eq:scaled-virial},
\[
 s^{3/2}\|Q_s\|\le\sqrt{2j(1)},\qquad
 \int_S^{2S}s^2\|Q_s\|^2\,\mathrm{d}s=2(j(S)-j(2S))=o(1).
\]
Fix $B=Q(2S)$. By Cauchy--Schwarz,
\[
 \sup_{S\le s\le2S}\|Q(s)-B\|^2
 \le\int_S^{2S}s^{-2}\,\mathrm{d}s
     \int_S^{2S}s^2\|Q_s\|^2\,\mathrm{d}s=o(S^{-1}).
\]
The estimate on $Q-B$ alone does not control its pairing with
$G\mu/Q^2$ uniformly near the center. We therefore test the
equation against the truncated difference
\[
 h=\max\{Q-B,-Q\},\qquad |h|\le\min\{Q,|Q-B|\}.
\]
The truncation replaces $Q-B$ by $-Q$ only where $B>2Q$. For fixed $B$ the scalar
map $u\mapsto\max\{u-B,-u\}$ is $1$-Lipschitz. Applied at each
mass label, it gives $|h_s|\le |Q_s|$ almost everywhere and
$h\in W^{1,2}([S,2S];\mathscr H)$. Since $h(2S)=0$, integration
by parts in time gives
\begin{equation}\label{eq:scaled-test}
 \int_S^{2S}\langle\mathfrak F[Q],h\rangle\frac{\mathrm{d}s}{s}
 =S^2\langle Q_s(S),h(S)\rangle+
   \int_S^{2S}s^2\langle Q_s,h_s\rangle\,\mathrm{d}s=o(1).
\end{equation}
Indeed, the endpoint term is $O(\sqrt S\|Q(S)-B\|)=o(1)$, and
the integral is bounded in absolute value by
$\int_S^{2S}s^2\|Q_s\|^2\,\mathrm{d}s=2(j(S)-j(2S))=o(1)$.

The integrand $f(a,b)=3\kappa(4\pi a^2b)^{-1/3}$ of
$\mathscr U_M(Q)=\int_0^M f(Q,Q_\mu)\,\mathrm{d}\mu$ is convex on $(0,\infty)^2$ since $\log f$ is convex there. We claim
\[
 \nabla f(Q,Q_\mu)\cdot(h,h_\mu)\ge f(Q,Q_\mu)-f(B,B_\mu)
 \quad\text{almost everywhere}.
\]
Where $h=Q-B$ this is the tangent inequality. Where $h=-Q$ the
left side equals $f(Q,Q_\mu)$ by homogeneity. On the coincidence set
the spatial derivatives of the two functions agree almost everywhere.
Since $f_a(Q,Q_\mu)=-8\pi QQ_\mu P(\rho_Q)$ and
$f_b(Q,Q_\mu)=-4\pi Q^2P(\rho_Q)$, we obtain
\[
 \begin{aligned}
 \langle 4\pi Q^2\partial_\mu P(\rho_Q),h\rangle
 &=-\int_0^M P(\rho_Q)\partial_\mu(4\pi Q^2h)\,\mathrm{d}\mu\\
 &=\int_0^M\nabla f(Q,Q_\mu)\cdot(h,h_\mu)\,\mathrm{d}\mu
 \ge\mathscr U_M(Q)-\mathscr U_M(B).
 \end{aligned}
\]
For this integration by parts, first restrict to a compact subinterval
of $(0,M)$, where $h$ is Lipschitz. The boundary term is bounded by
$4\pi Q^3P(\rho_Q)$, which vanishes at both ends. For fixed $S$ the
stretch bounds give $|h_\mu|\le Q_\mu+B_\mu\le C_S Q_\mu$. Thus the
integrand is bounded by $C_S P(\rho_Q)/\rho_Q\in L^1$. We use $C_S$
only to pass to the spatial endpoints.

By \eqref{eq:scaled-shells}, $Q,B\ge c\mu^{4/3}$ for large $S$.
Using $|h|\le Q$ on $(0,\eta)$ and $|h|\le |Q-B|$ on $[\eta,M]$,
we find
\[
 \left|\int_0^M\frac{G\mu h}{Q^2}\,\mathrm{d}\mu\right|
 +|\mathscr W_M(Q)-\mathscr W_M(B)|
 \le C\int_0^\eta\mu^{-1/3}\,\mathrm{d}\mu+C_\eta\|Q-B\|.
\]
Letting $S\to\infty$ and then $\eta\downarrow0$ yields
$\langle\mathfrak F[Q],h\rangle\ge\mathscr E(Q,0)-\mathscr E(B,0)-o(1)$
uniformly on $[S,2S]$. Consequently \eqref{eq:scaled-test} gives
\[
 \int_S^{2S}\mathscr E(Q(s),0)\,\frac{\mathrm{d}s}{s}
 \le(\log 2)\mathscr E(B,0)+o(1).
\]
By \eqref{eq:scaled-virial}, $\mathscr E(Q(s),0)=j(s)+sj'(s)$.
Thus the left side equals
$\int_S^{2S}j(s)\,\mathrm{d}s/s+j(2S)-j(S)\to J_-\log 2$.
Since $\mathscr E(B,0)\le j(2S)\to J_-$, we obtain
$\mathscr E(Q(2S),0)\to J_-$. Taking $S=s/2$ gives
$s^3\|Q_s(s)\|^2=2(j(s)-\mathscr E(Q(s),0))\to0$.
Together with the position estimate this yields
\[
 \|R_t(-s)-v_-\|\le s\|Q_s(s)\|+\|Q(s)+v_-\|=o(s^{-1/2}).\qedhere
\]
\end{proof}

In particular, a uniform bound on $d_{\rm def}(R-r_*)$ in the past
forces a static dilation, since
$\|R-r_*\|_{\mathscr H}\le d_{\rm def}(R-r_*)\|r_*\|_{\mathscr H}$.

\begin{corollary}\label{cor:critical-shells}
Let $R$ be a nonstationary ancient strong solution as in
Proposition~\ref{prop:mass-critical}. Then $-v_-$ has a representative
$z$ such that $R(t,\mu)/|t|\to z(\mu)$ as $t\to-\infty$ for almost
every $\mu\in(0,M)$. With $z(0)=0$ we have
\[
 z(\mu_2)^3-z(\mu_1)^3\ge c(\mu_2-\mu_1)^4,\qquad
 0\le\mu_1<\mu_2<M,
\]
where $c>0$ may depend on the solution. Thus $-z$ is a strictly
decreasing, negative representative of $v_-$ on $(0,M)$.
The position ratio converges at every interior continuity point of $z$.
\end{corollary}
\begin{proof}
Integrating the identity for $J'$ and applying Fubini gives
\[
 \int_0^M\!\int_{-\infty}^{-1}
 \left|R_t(t,\mu)-\frac{R(t,\mu)}t\right|^2\,\mathrm{d}t\,\mathrm{d}\mu
 =2\big(J(-1)-J_-\big)<\infty.
\]
On the full measure set $D$ where the inner integral is finite,
\eqref{eq:critical-tail} shows that $R(t,\mu)/|t|$ is Cauchy as
$t\to-\infty$. By \eqref{eq:critical-speed} its limit $z$ represents $-v_-$.
For $\mu_1<\mu_2$ in $D\cup\{0\}$ the asserted separation follows
by letting $s\to\infty$ in \eqref{eq:scaled-shells}. For
$\mu\in(0,M)\setminus D$ define $z(\mu)$ by its left limit along $D$.
Monotonicity gives existence and any larger point of $D$ gives a
finite upper bound. Approximation from the left, keeping zero fixed,
preserves the inequality. At an interior continuity point of $z$,
bound $R(t,\mu)/|t|$
between its values at $\mu^-<\mu<\mu^+$ in $D$. Letting
$t\to-\infty$ and then $\mu^\pm\to\mu$ proves the last assertion.
\end{proof}
For a time-dependent dilation $R(t,\mu)=a(t)r_*(\mu)$,
\eqref{intro-radius} reduces to $a''=0$ while $a>0$
(see also Had\v zi\'c and Jang \cite[Proposition~2.7(2)]{HadzicJang2018}).
Take $a(t)=1+\beta t$. If $\beta<0$, then $a(t)\ge1$ for
$t\le0$, so the solution is ancient with $v_-=\beta r_*$
and $R(t)/t-v_-=r_*/t$ for $t<0$. If $\beta>0$, the maximal past
interval of positive scales is $(-1/\beta,0]$. For either sign,
\[
 \Delta=\tfrac12\beta^2\|r_*\|_{\mathscr H}^2>0,\qquad
 d_{\rm def}(R(t)-r_*)=2|\beta t| .
\]
For sufficiently small $\delta>0$ the deformation first reaches
$\delta$ in positive time at $t=\delta/(2|\beta|)$.

\appendix
\section{The radial linearization in Eulerian variables}\label{app:eulerian}

\subsection{The density variation at fixed mass}
We relate the displacement form of Subsection~\ref{sec:mass-form}
to the Eulerian density and velocity formulation. We use
$r,\rho,m,c^2$ as there and put $n=(d-2)/2>1$. By
Subsection~\ref{sec:equilibrium} and $c^2\rho'=-Gm\rho/r^2$,
\[
 \rho\sim x^n,\qquad c^2\sim x,\qquad |\rho'|\lesssim x^{n-1},
 \qquad x=R_b-r\downarrow0 .
\]
Define the real radial density space and its zero-mass subspace by
\[
 X_\rho=L^2\left((0,R_b),\frac{c^2}{\rho}\,4\pi r^2\,\mathrm{d}r\right),
 \qquad X_\rho^0=\left\{f\in X_\rho:
                4\pi\int_0^{R_b}fr^2\,\mathrm{d}r=0\right\}.
\]
The mass functional is continuous, since
$\int_0^{R_b}(\rho/c^2)r^2\,\mathrm{d}r<\infty$.
Differentiating the mass variation $4\pi I$ with respect to $r$
gives the Eulerian density variation
\begin{equation}\label{density-transform}
 T\xi=\frac{I'}{r^2}=-\frac1{r^2}(r^2\rho\xi)'
       =-\rho C_*\xi-\rho'\xi .
\end{equation}
This is a linear assertion. For example, for $\lambda>1$ the dilated
density $\lambda^{-3}\rho(r/\lambda)$ is positive at $R_b$ and
does not belong to $X_\rho$ if $n\ge2$, since the weight there is
comparable to $x^{1-n}$.

For $f\in X_\rho$ we extend $f$ by zero outside the star and
denote its Newtonian potential by $\psi_f$. Thus
\[
 \Delta\psi_f=4\pi Gf\quad\text{on }\R^3,\qquad
 \lim_{r\to\infty}\psi_f(r)=0 .
\]

\begin{lemma}\label{lem:spectral-bridge}
Under the equilibrium and pressure assumptions of
Subsection~\ref{sec:equilibrium}, $T$ extends to an isomorphism
from $V$ onto $X_\rho^0$. Its inverse is given by
\begin{equation}\label{density-inverse}
 (T^{-1}f)(r)=-\frac{1}{r^2\rho(r)}\int_0^r s^2f(s)\,\mathrm{d}s .
\end{equation}
In particular, $\|T\xi\|_{X_\rho}\sim\|\xi\|_V$ with constants
depending only on the equilibrium and the choice of charts and weight.
\end{lemma}
\begin{proof}
For $q\in C_c^\infty(0,R_b)$,
$\psi_{Tq}'=4\pi G I/r^2=-4\pi G\rho q$ by Newton's formula.
Since $(c^2/\rho)Tq=aI'$, \eqref{eq:mass-operator} reads
\begin{equation}\label{force-conjugacy}
 Hq=\partial_r\left(\frac{c^2}{\rho}Tq+\psi_{Tq}\right).
\end{equation}
Pairing with $k\in C_c^\infty(0,R_b)$ and integrating by parts gives $\langle
Hq,k\rangle=4\pi\int_0^{R_b}
(\frac{c^2}{\rho}Tq+\psi_{Tq})(Tk)r^2\,\mathrm{d}r$. Since $4\pi
G\,Tk=\Delta\psi_{Tk}$ and both density variations have zero mass, the
exterior fields vanish. A second integration by parts gives
\begin{align}
 \mathfrak q_*[q,k]
 &=4\pi\int_0^{R_b}\frac{c^2}{\rho}(Tq)(Tk)r^2\,\mathrm{d}r
 -\frac1{4\pi G}\int_{\mathbb R^3}
              \nabla\psi_{Tq}\cdot\nabla\psi_{Tk}\,\mathrm{d}x
       \label{density-form-identity}\\
  &=\int_0^M\left(c^2C_*qC_*k-\frac{4Gm}{r^3}qk\right)\,\mathrm{d}\mu.
  \notag
\end{align}
For $k=q$ we have
\[
 \frac1{4\pi G}\|\nabla\psi_{Tq}\|_{L^2(\R^3)}^2
 =4\pi G\int_0^M\rho |q|^2\,\mathrm{d}\mu .
\]
Consequently
\begin{equation}\label{eq:density-norm}
 \|Tq\|_{X_\rho}^2
 =\mathfrak q_*[q,q]+4\pi G\int_0^M\rho|q|^2\,\mathrm{d}\mu
 \le C\|q\|_V^2 .
\end{equation}
As $\int_0^{R_b}r^2Tq\,\mathrm{d}r=-[r^2\rho q]_0^{R_b}=0$,
$T$ extends by density to a bounded map $V\to X_\rho^0$.

By the shifted form estimate, the reverse inequality in
\eqref{eq:density-norm} reduces to a bound for $\|q\|_{\mathscr H}$. For
$f\in X_\rho^0$ put $I(r)=\int_0^r
s^2f(s)\,\mathrm{d}s=-\int_r^{R_b}s^2f(s)\,\mathrm{d}s$. Applying
Cauchy--Schwarz at the nearer endpoint gives
\[
 |I(r)|^2
 \le\frac{\|f\|_{X_\rho}^2}{4\pi}
   \min\left\{\int_0^r\frac{\rho s^2}{c^2}\,\mathrm{d}s,
              \int_r^{R_b}\frac{\rho s^2}{c^2}\,\mathrm{d}s\right\}
 \le C\|f\|_{X_\rho}^2
 \begin{cases}
  r^3,&r\le R_b/2,\\
  (R_b-r)^n,&r\ge R_b/2 .
 \end{cases}
\]
Here $\rho/c^2=O(1)$ at the center and $O((R_b-r)^{n-1})$
at the surface. Taking $f=Tq$, so $I=-r^2\rho q$, we get
\[
 \begin{aligned}
 \|q\|_{\mathscr H}^2
 &=4\pi\int_0^{R_b}\frac{|I|^2}{r^2\rho}\,\mathrm{d}r
 \le C\|Tq\|_{X_\rho}^2
 \left(\int_0^{R_b/2}r\,\mathrm{d}r+\int_{R_b/2}^{R_b}\mathrm{d}r\right),\\
 \|q\|_V^2&\le C\big(\mathfrak q_*[q,q]+\Lambda\|q\|_{\mathscr H}^2\big)
 \le C'\|Tq\|_{X_\rho}^2 .
 \end{aligned}
\]
By density the estimate holds on $V$, so $T$ is injective and has closed
range. For $f\in C_c^\infty(0,R_b)$ of zero mass, $-I/(r^2\rho)$ is supported
in the interior and belongs to $V$, and its image is $f$. To see that these
functions are dense in $X_\rho^0$, take any $f\in X_\rho^0$ and choose
$g_j\in C_c^\infty(0,R_b)$ tending to $f$ in $X_\rho$. Fix $\chi\in
C_c^\infty(0,R_b)$ with $\int r^2\chi\,\mathrm{d}r=1$. Then
\[
 g_j-\chi\int_0^{R_b}r^2g_j\,\mathrm{d}r\longrightarrow f
 \quad\text{in }X_\rho
\]
by continuity of the mass functional. This proves surjectivity.
The bound for $I$ gives uniform convergence of the primitives
and hence \eqref{density-inverse} on compact interior intervals.
\end{proof}

\step{The form domain}
For arbitrary $f\in X_\rho$, the bound $|I(r)|^2=|\int_0^r
s^2f(s)\,\mathrm{d}s|^2\le C r^3\|f\|_{X_\rho}^2$ follows by Cauchy--Schwarz.
Newton's formula yields
\[
 \|\nabla\psi_f\|_{L^2(\R^3)}^2
 =4\pi(4\pi G)^2\left(
  \int_0^{R_b}\frac{|I(r)|^2}{r^2}\,\mathrm{d}r
              +\frac{|I(R_b)|^2}{R_b}\right)\le C\|f\|_{X_\rho}^2 .
\]
Thus \eqref{density-form-identity} holds for all $q,k\in V$.

We next identify $V$ with the distributional domain of $T$,
\[
 V=\{\xi\in\mathscr H:T\xi\in X_\rho\}.
\]
One inclusion follows from Lemma~\ref{lem:spectral-bridge}. Conversely,
suppose $\xi$ belongs to the space on the right. The flux $r^2\rho\xi$ has
derivative $-r^2T\xi\in L^1(0,R_b)$ and hence finite traces at both
endpoints. Since
\[
 \int_0^{R_b}\frac{|r^2\rho\xi|^2}{r^2\rho}\,\mathrm{d}r<\infty,
 \qquad
 \frac{1}{r^2\rho}\sim
 \begin{cases}
  r^{-2}&\text{at the center},\\
  (R_b-r)^{-n}&\text{at the surface},
 \end{cases}
\]
both traces vanish. Thus $T\xi\in X_\rho^0$ and
\eqref{density-inverse} gives $\xi=T^{-1}(T\xi)\in V$.

\subsection{The Eulerian generator}
Since $h_\rho=c^2/\rho$, the linearization of \eqref{eulerian-mass}
on $X_\rho^0\times\mathscr H$ is
\begin{equation}\label{eulerian-generator}
 \begin{aligned}
 \mathcal L_{\rm E}(f,v)
 &=\left(Tv,-\partial_r\left(\frac{c^2}{\rho}f+\psi_f\right)\right),\\
 D(\mathcal L_{\rm E})
 &=\left\{(f,v)\in X_\rho^0\times V:
   \partial_r\left(\frac{c^2}{\rho}f+\psi_f\right)\in\mathscr H\right\}.
 \end{aligned}
\end{equation}
The derivative is taken in distributions on $(0,R_b)$.

\begin{proposition}\label{prop:generator}
The map $(q,v)\mapsto(Tq,v)$ carries $D(H)\times V$ onto
$D(\mathcal L_{\rm E})$ and satisfies
\[
 \mathcal L_{\rm E}(Tq,v)=(Tv,-Hq).
\]
It conjugates the wave group on $V\times\mathscr H$ to the strongly
continuous group generated by $\mathcal L_{\rm E}$ on
$X_\rho^0\times\mathscr H$.
\end{proposition}
\begin{proof}
\step{The domain of the generator}
Let $q\in V$. For $k\in C_c^\infty(0,R_b)$, Newton's formula
and \eqref{density-form-identity} give
\[
 \mathfrak q_*[q,k]
 =-4\pi\int_0^{R_b}\left(\frac{c^2}{\rho}Tq+\psi_{Tq}\right)
                              (r^2\rho k)'\,\mathrm{d}r.
\]
The right-hand side pairs the distribution in \eqref{force-conjugacy} with
$k$ against the mass measure. If the distribution is represented by
$g\in\mathscr H$, density gives $\mathfrak q_*[q,k]=\langle g,k\rangle$ for
all $k\in V$. Conversely, if $q\in D(H)$, the same identity holds on the core
with $g=Hq$. Consequently, for $q\in V$,
\[
 q\in D(H)\quad\Longleftrightarrow\quad
 \partial_r\left(\frac{c^2}{\rho}Tq+\psi_{Tq}\right)\in\mathscr H .
\]
Since $T$ maps $V$ onto $X_\rho^0$, the change of variables
$(q,v)\mapsto(Tq,v)$ takes $D(H)\times V$ onto the domain in
\eqref{eulerian-generator}, with $\mathcal L_{\rm E}(Tq,v)=(Tv,-Hq)$.

\step{The wave group}
Let $He_j=\lambda_je_j$ in an orthonormal basis and let $P_N$
project each component onto the first $N$ modes. The modal equations
$q_j'=v_j$, $v_j'=-\lambda_jq_j$ conserve
$\lambda_j|q_j|^2+|v_j|^2$. On the positive spectrum their sum is
equivalent to the squared energy norm by the shifted form estimate, since the positive
eigenvalues are bounded away from zero by compactness of the resolvent
(Proposition~\ref{prop:linear-resolvent}\textup{(i)}).
On the finite-dimensional nonpositive spectral subspace the matrix
exponential is bounded on compact time intervals. Consequently
the modal flow $\mathscr U(t)$ on finite sums extends by density to
a strongly continuous group on $X$, with
$\sup_{|t|\le T}\|\mathscr U(t)\|_{X\to X}<\infty$.
For $(q,v)\in D(H)\times V$,
\[
 \mathscr U(t)P_N(q,v)-P_N(q,v)=
 \int_0^t \mathscr U(s)P_N(v,-Hq)\,\mathrm{d}s .
\]
Both projected vectors converge in $X$. The uniform bound permits passage to
the limit under the integral. Differentiation at zero then gives $(v,-Hq)$.
Conversely, if the derivative at zero is $(f,g)\in X$, projection onto any
normalized eigenfunction $e_j$ of eigenvalue $\lambda_j$ gives
\[
 \langle f,e_j\rangle=\langle v,e_j\rangle,\qquad
 \langle g,e_j\rangle=-\lambda_j\langle q,e_j\rangle .
\]
Thus $v=f\in V$ and $\sum_j\lambda_j^2|\langle q,e_j\rangle|^2
=\|g\|_{\mathscr H}^2<\infty$, so $q\in D(H)$. Conjugating $\mathscr U(t)$ by
the bounded isomorphism of Lemma~\ref{lem:spectral-bridge} now gives the
asserted group.
\end{proof}

\begin{corollary}\label{cor:mode-count}
For $\lambda>0$ and $\xi\in D(H)$,
\[
 H\xi=-\lambda^2\xi
 \quad\Longleftrightarrow\quad
 \mathcal L_{\rm E}(T\xi,\lambda\xi)=\lambda(T\xi,\lambda\xi).
\]
The eigenvalues of $\mathcal L_{\rm E}$ in the open right
half-plane are real and semisimple. Their total multiplicity is
$n^-(H)$. The count is unchanged if $X_\rho^0$ is replaced by
$X_\rho$ in \eqref{eulerian-generator}.
\end{corollary}
\begin{proof}
After complexification, the wave generator has compact resolvent.
Indeed, $D(H)\hookrightarrow V\hookrightarrow\mathscr H$ are compact
by the spectral representation of the shifted form, since
$(\lambda_j+\Lambda)/(1+\lambda_j^2)$ and
$(\lambda_j+\Lambda)^{-1}$ tend to zero. For large real $z$ the
resolvent takes $(f,g)\in X$ to
\[
 q=(z^2+H)^{-1}(g+zf),\qquad v=zq-f,\qquad
 \|q\|_{D(H)}+\|v\|_V\le C_z\|(f,g)\|_X .
\]
Conjugation preserves compactness of the resolvent. If $\mathcal L_{\rm
E}(f,v)=\lambda(f,v)$ and $\operatorname{Re}\lambda>0$, then
$\xi=\lambda^{-1}v\in V$ and $f=T\xi$. Proposition~\ref{prop:generator} gives
$\xi\in D(H)$ and $H\xi=-\lambda^2\xi$. Conversely, every nonzero $\xi$
satisfying this equation gives the eigenvector $(T\xi,\lambda\xi)$. By
Proposition~\ref{prop:linear-resolvent}, $\xi\in E$. Thus $\xi=O(r)$ at the
center, $\xi=\xi_b+O(R_b-r)$ at the surface, and $\xi'$ is bounded. The
formula $T\xi=-\rho C_*\xi-\rho'\xi$ gives $T\xi=O(1)$ at the center and
$T\xi=O(x^{n-1})$ at the surface.

Since $-\lambda^2$ is real and $\operatorname{Re}\lambda>0$, we have
$\lambda>0$. In the modal decomposition each block with
$\lambda_j<0$ has the two distinct eigenvalues
$\pm\sqrt{-\lambda_j}$, and the remaining blocks have no eigenvalue
in the open right half-plane. Projecting a generalized eigenvector
onto each block therefore proves semisimplicity and the count.

\step{Perturbations of nonzero total mass}
Replace $X_\rho^0$ by $X_\rho$ in both the phase space and
the domain in \eqref{eulerian-generator}.
Choose $f_1\in C_c^\infty((0,R_b))$ with
$4\pi\int_0^{R_b}r^2 f_1(r)\,\mathrm{d}r=1$.
Write $f=f_0+\beta f_1$, $\beta=\int f\,\mathrm{d}x$. In the
variables $((f_0,v),\beta)$ the extended operator is
\[
 \begin{pmatrix}\mathcal L_{\rm E}&
          \binom{0}{-\partial_r(c^2 f_1/\rho+\psi_{f_1})}\\
           0&0\end{pmatrix}
 \quad\text{on }D(\mathcal L_{\rm E})\times\C .
\]
The operator in the additional column is bounded since $f_1$ is supported
away from the endpoints and $\psi_{f_1}'$ is bounded. The last row vanishes
since $\int Tv\,\mathrm{d}x=0$. For a Jordan chain at $\lambda\ne0$ the last
component satisfies $-\lambda\beta_j=\beta_{j-1}$ with $\beta_{-1}=0$. Hence
every $\beta_j$ vanishes and the multiplicities are unchanged.
\end{proof}

\section{Comparison of exit estimates}\label{app:comparison}
\subsection{The common hypotheses}
We compare Corollary~\ref{cor:strain-escape} with Lin and Wu
\cite[Theorem~4.1]{LinWu2026}. For this comparison alone we set $G=1$
and impose both sets of pressure and stellar hypotheses. The common range in
\eqref{intro-pressure} and \cite[(1.4)--(1.5)]{LinWu2026} is
$6/5<\gamma_0=1+2/(d-2)<2$, or $4<d<12$.
Write $\rho_c$ for their central density parameter $\mu$, reserving
$\mu$ for mass. In their time variable the momentum is
$\rho_*v\,\mathbf e_r$ and the displacement satisfies
\[
 \|X(t)-\mathrm{id}\|_{Y_{\rho_c}}^2
 =4\pi\int_0^{R_b}|q(t,m_*(r))|^2\rho_*(r)r^2\,\mathrm{d}r
 =\|q(t)\|_{\mathscr H}^2=\ell(t)^2 .
\]
The radial displacement gradient has eigenvalues $\partial_r q,q/r,q/r$
and $\|q\|_\infty\le R_b\|q/r_*\|_\infty$. Thus the deformation
thresholds agree up to fixed factors. The internal energy density
in \cite[(1.6)]{LinWu2026} is $\rho e(\rho)$, since both functions have
second derivative $P'(\rho)/\rho$ and both vanish together with
their first derivatives at vacuum. Including the exterior field gives
$-(8\pi)^{-1}\int_{\R^3}|\nabla\Psi|^2\,\mathrm{d}x
=-\int_0^M\mu/R\,\mathrm{d}\mu$, so $H_0=\Delta$.

By Appendix~\ref{app:eulerian} the radial form domain is $V$ in
our variables, and \eqref{density-form-identity} identifies the
closed form in \cite[Lemmas~6.3--6.4]{LinWu2026}.
Under $n^u(\rho_c)>0$ and $M'(\rho_c)\ne0$ their Lemma~6.3
gives \eqref{eq:spectral}, with $\sqrt{\mu_1}=\sigma_{\min}=:\sigma$.
On a compact interval of small deformation the stretch bounds and
\eqref{strong-class} imply (S1) of \cite{LinWu2026}.
For (S2), $q_t=v$ and the momentum equation extends to tests $k\in V$
by density, since \eqref{eq:tube-forms} gives
\[
 |\langle\mathcal G(q),k\rangle|
 =\left|\int_0^1 D^2\mathcal P(\theta q)[q,k]\,\mathrm{d}\theta\right|
 \lesssim\|q\|_V\|k\|_V .
\]
Conservation \eqref{energy-conserved} gives (S3). The two stretches
and their Jacobian stay bounded above and away from zero. Together
with the mass change of variables and \eqref{eq:first-variation},
this gives (S4).

\subsection{The direction and rate of growth}
Suppose $\Delta<0$. Without any sign condition on the initial
velocity, \cite[Theorem~4.1]{LinWu2026} bounds the forward exit
time by $h(\delta)\sigma^{-1}\log(D\delta/|\Delta|)$ if the
logarithm is positive and the solution exists up to this time.
The choice $h(\delta)=(1-\alpha(\delta))^{-1/2}>1$ tends to one by
\cite[(6.15), (6.21)--(6.22)]{LinWu2026}. For
$\chi_0=\langle\Pi_-q(0),\Pi_-v(0)\rangle\ge0$, their estimate
\cite[(4.7)]{LinWu2026} gives
\[
 \ell(t)^2\ge C_\delta|\Delta|\big(e^{at}-1-at\big),\qquad
 a=2\sigma/h(\delta),
\]
as long as the deformation remains small for $0\le u\le t$.
Our bound \eqref{eq:strain-lifetime} holds for either sign of
$\chi_0$, but its squared prefactor $|\Delta|^2/\ell(0)^2$
can be much smaller than $|\Delta|$.

The origin of the loss in the rate can be seen from the negative
spectral projection. In mass coordinates its length is $r_-=|\Phi^*q|$.
By \cite[(6.8), (6.11), (6.14), (6.18)]{LinWu2026},
$|\Delta|\lesssim r_-^2$ and, since $(r_-')^2\le|(\Phi^*q)'|^2$,
\[
 r_-r_-''=\tfrac12(r_-^2)''-(r_-')^2
 \ge(\mu_1-C\omega(\delta))r_-^2\quad\text{a.e.},\qquad
 \omega(\delta)\to0 .
\]
The energy bound implies $r_->0$, and (S2) gives local absolute
continuity of $r_-'$.
Returning to the hypotheses of Theorem~\ref{thm:unstable}, we
bound the error by $Cr_-^3$. A quadratic correction then
recovers the exact rate $\sigma=\sigma_{\min}$.
\begin{proposition}\label{prop:directed}
Assume the hypotheses of Theorem~\ref{thm:unstable} and set
$\sigma=\sigma_{\min}$. There exist $c,C,\delta_0>0$ such that
the following hold for every strong solution $U$ with $\Delta<0$
and every $0<\delta\le\delta_0$.
\begin{enumerate}
\item If $d_{\rm def}(q)\le\delta$ on $[s,T]$, then
\begin{equation}\label{eq:deficit-B}
 |\Delta|\le C r_-(s)r_-(T)e^{-\sigma(T-s)} .
\end{equation}
\item Assume $d_{\rm def}(q(0))<\delta$ and use the intervals $I$
and $(-\tau_-,\tau_+)$ of Corollary~\ref{cor:strain-escape}\textup{(ii)}.
Set $\chi_0=\langle\Pi_-q(0),\Pi_-v(0)\rangle$.
If $\chi_0\ge0$, then for $0\le t<\tau_+$,
\begin{align}
 \ell(t)^2&\ge r_-(t)^2\ge\tfrac14 r_-(0)^2\cosh^2(\sigma t)
 \ge c|\Delta|\cosh^2(\sigma t),\label{eq:directed-B}\\
 \tau_+&\le\sigma^{-1}\operatorname{arcosh}
       \frac{2\delta\|r_*\|_{\mathscr H}}{r_-(0)}
 \le\sigma^{-1}\log\frac{C\delta}{\sqrt{|\Delta|}}.
 \label{eq:directed-time}
\end{align}
If $\chi_0\le0$, the same bounds hold with $\ell(-t),r_-(-t)$
and $\tau_-$ in place of $\ell(t),r_-(t)$ and $\tau_+$.
Both directions apply when $\chi_0=0$.
\end{enumerate}
\end{proposition}

\begin{proof}
Put $\xi=\Phi^*q$. Throughout the interval of small deformation,
\eqref{eq:tube-cone} gives
\[
 \|U\|_X^2+|\Delta|\lesssim r_-^2,\qquad
 0<r_-\le\ell\le\delta\|r_*\|_{\mathscr H}.
\]
Thus $r_-=|\xi|$ is $C^2$ by \eqref{strong-class}. Projecting the
equation and using \eqref{eq:tube-quadratic} with $Q=0$ gives
\[
 \xi''=S^2\xi-\Phi^*\mathcal N(q),\qquad
 |\Phi^*\mathcal N(q)|=2|S\Gamma\mathcal N(q)|
 \lesssim\|q\|_V^2\lesssim r_-^2 .
\]
Since $|\xi'|^2\ge(r_-')^2$,
\[
 r_-r_-''=|\xi'|^2-(r_-')^2+\xi\cdot\xi''
 \ge\sigma^2r_-^2-C_0r_-^3 .
\]
Choose $k$ so that $k\sigma^2>C_0$. Then take $\delta_0$ so small that $kr_-\le1$
and $2kC_0r_-\le k\sigma^2-C_0$. For $w=r_-+kr_-^2$ we have
$r_-\le w\le2r_-$ and
\[
 g:=w''-\sigma^2 w\ge 2k(r_-')^2+
 r_-^2(k\sigma^2-C_0-2kC_0r_-)\ge0 .
\]
If $\varepsilon=\pm1$ and $\varepsilon w'(a)\ge0$, then for $h\ge0$
with the segment from $a$ to $a+\varepsilon h$ in the interval,
\[
 \begin{aligned}
 w(a+\varepsilon h)&=w(a)\cosh(\sigma h)
       +\varepsilon w'(a)\frac{\sinh(\sigma h)}{\sigma}\\
 &\quad+\int_0^h \frac{\sinh(\sigma(h-u))}{\sigma}
                  g(a+\varepsilon u)\,\mathrm{d}u
 \ge w(a)\cosh(\sigma h).
 \end{aligned}
\]
Take $a$ to be a minimum point of $w$ on $[s,T]$. The derivative
condition holds towards each endpoint distinct from $a$.
Multiplying the two bounds gives
\[
 4r_-(s)r_-(T)\ge w(s)w(T)
 \ge w(a)^2\cosh(\sigma(a-s))\cosh(\sigma(T-a))
 \ge\tfrac14 w(a)^2 e^{\sigma(T-s)} .
\]
Since $|\Delta|\lesssim r_-(a)^2$, this proves \eqref{eq:deficit-B}.
For the estimates of Lin and Wu one can apply the same integral
formula to $r_-$ with $\sigma$ replaced by
$(\mu_1-C\omega(\delta))^{1/2}>0$. Local absolute continuity of
$r_-'$ suffices, since the resulting source is nonnegative almost
everywhere.

For part~\textup{(ii)} take $a=0$. As $r_-'(0)=\chi_0/r_-(0)$,
$\chi_0\ge0$ gives $2r_-(t)\ge w(t)\ge r_-(0)\cosh(\sigma t)$.
This proves \eqref{eq:directed-B}. Using $r_-(t)\le\delta\|r_*\|_{\mathscr H}$
and $\operatorname{arcosh} x\le\log(2x)$ for $x\ge1$ gives
\eqref{eq:directed-time} on taking the supremum over $t<\tau_+$.
Time reversal changes the sign of $\chi_0$.
\end{proof}

The role of the sign is already visible on a unit slow mode
with linear amplitude $Ae^{\sigma t}+Be^{-\sigma t}$, $0<A<B$.
Here $\chi_0<0$ and $\Delta_{\rm lin}=-2\sigma^2AB$.
At $t=(2\sigma)^{-1}\log(B/A)$ the squared amplitude is $4AB$,
whereas $|\Delta_{\rm lin}|\cosh^2(\sigma t)=\sigma^2(A+B)^2/2$.
Their ratio tends to zero as $A/B\to0$.

The proof of \eqref{eq:deficit-B} uses no invariant manifolds.
It recovers only the energy deficit in \eqref{intro-pair}.
At $\Delta=0$ the comparison with the two fixed trajectories still
controls all three errors.

\end{document}